\documentclass[12pt]{article}
\usepackage[utf8]{inputenc}
\usepackage[english]{babel}
\usepackage[svgnames]{xcolor}
\usepackage{indentfirst}
\usepackage[colorlinks, linkcolor=blue]{hyperref}
\usepackage{listings} 
\usepackage{amsmath}
\usepackage{amssymb}
\usepackage{amsthm} 
\usepackage{amsbsy}
\usepackage{graphicx,geometry}
\usepackage{subfig}
\usepackage{bm}
\usepackage[title]{appendix}
\usepackage{mathabx}
\usepackage{arcs}
\usepackage{float}
\usepackage{wrapfig}
\usepackage{lpic}
\usepackage{centernot}
\usepackage{calc}

\renewcommand{\Im}{\mathrm{Im}}
\renewcommand{\Re}{\mathrm{Re}}

\newcommand{\diag}{\mathrm{diag}}
\DeclareMathAlphabet{\mymathbb}{U}{BOONDOX-ds}{m}{n}

\newcommand{\sign}{\mathop{\rm sign}\nolimits}

\DeclareSymbolFont{myletters}{OML}{ztmcm}{m}{it}
\DeclareMathSymbol{\uplambda}{\mathord}{myletters}{"15}

\newcommand{\divisible}{\mathop{\raisebox{-2pt}{\vdots}}}

\DeclareMathOperator{\arccot}{arccot}
\DeclareMathOperator{\dist}{dist}

\usepackage{mathtools}
\newcommand{\notdivisible}{\mathrel{\ooalign{\raisebox{-2pt}{$\vdots$}\cr\hidewidth$/$\hidewidth\cr}}}

\newtheorem{theorem}{Theorem}
\newtheorem{lemma}{Lemma}
\newtheorem{proposition}{Proposition}

\theoremstyle{definition}
\newtheorem{definition}{Definition}
\newtheorem{remark}{Remark}

\newenvironment{enbibliography}{\vspace{-0.5cm}\begin{thebibliography}}{\end{thebibliography}}

\begin{document} 
\title{Spectral asymptotics for a class \\ of integro-differential equations arising in the
theory of fractional-Green Gaussian processes}
\author{Pavel~Chigansky\footnote{Department of Statistics and Data Science, 
The Hebrew University of Jerusalem, 
Mount Scopus, Israel.}, 
\setcounter{footnote}{6}
Marina~Kleptsyna\footnote{Le Laboratoire Manceau de Math\'{e}matiques, 
Le Mans Universit\'{e}, 
France.}, \\ 
\setcounter{footnote}{3}
Alexander~I.~Nazarov\footnote{
St. Petersburg Department
of Steklov Mathematical Institute
of Russian Academy of Sciences, Russia.}, 
\setcounter{footnote}{3}
Nikita~Rastegaev\footnotemark
}
\date{}
\maketitle

\hfill {\it Dedicated to the memory of Professor Andrei Shkalikov}

\abstract{
\footnotesize
We study spectral problems for integro-differential equations arising in the problem of $L_2$-small ball probabilities of the fractional-Green Gaussian processes similar to $m$ times integrated fractional Brownian motion. We generalize the method suggested in \emph{Chigansky, Kleptsyna, 2018}, and obtain the two-term eigenvalue asymptotics for such equations. }

\tableofcontents
\clearpage

\section{Introduction}

We consider a generalized eigenproblem for integro-differential equations
\begin{equation}\label{main_eq}
\left(\mathbb{K}_\alpha\psi\right)(x) = \lambda (-1)^{\ell} \psi^{(2\ell)}(x), \qquad x\in[0,1],
\end{equation}
subject to boundary conditions
\begin{equation}\label{boundary_conditions}
(Q_{0,j}(\partial/\partial x)\psi)(0) + (Q_{1,j}(-\partial/\partial x)\psi)(1) = 0, \quad j = 0, \ldots, 2\ell-1.
\end{equation}
Here $\alpha \in (0,2)$, the integro-differential operator $\mathbb{K}_\alpha$ is given by
\begin{equation}\label{integral_operator}
\left(\mathbb{K}_\alpha\psi\right)(x) = (1-\alpha/2) \,\dfrac{d}{dx} \int\limits_0^1 |x-y|^{1-\alpha} \sign(x-y) \psi(y) dy,
\end{equation}
whereas $Q_{0,j}$ and $Q_{1,j}$ are polynomials of degree less than $2\ell$. 

We are interested in two-term asymptotics of the eigenvalues of the problem\footnote{We always assume that the problem \eqref{main_eq}--\eqref{integral_operator} is self-adjoint and enumerate its eigenvalues
in descending order according to their multiplicities.} \eqref{main_eq}--\eqref{integral_operator}. This problem arises, in particular, in the spectral analysis of Gaussian processes which is intensively developed in the last three decades. We address the reader to the recent survey \cite{NazPet}, where an extensive bibliography can also be found.

For $\alpha=1$ the problem under consideration is just conventional eigenproblem for ordinary differential operator (ODO). The investigation of this problem, as well as eigenproblems for more general ODOs, was started more than 100 years ago, and now the two-term eigenvalue asymptotics (and also the eigenfunction asymptotics) is well-known in this case, see, e.g., \cite[Ch. II, \S 4]{Naimark} and \cite[Ch. XIX]{DunSwa}. 

In the general case the problem \eqref{main_eq}--\eqref{integral_operator} can be, in principle, reduced to the eigenproblem for an integral operator. For such operators, the one-term spectral asymptotics is well-studied, see, e.g., \cite{BS70} and \cite[Appendix 7]{BS74}. However, the two-term asymptotics problem is much more delicate.

A crucial step was made in the paper \cite{ChiganskyKleptsyna}. The authors considered the eigenproblem
for the covariance operator of the fractional Brownian motion on $[0, 1]$. The problem was transformed into the second-order problem
\begin{equation}\label{main_eq_ell_1}
\left(\mathbb{K}_\alpha\psi\right)(x) = -\lambda \psi''(x), \qquad x\in[0,1],
\end{equation}
with boundary conditions $\psi'(0)=\psi(1)=0$. By the Laplace transform
\[
\widehat{\psi}(z) = \int\limits_0^1 \psi(y) \exp(-zy)\,dy
\]
the problem \eqref{main_eq_ell_1} was reduced to the Riemann--Hilbert problem which, in turn,
was solved asymptotically using the ideas of \cite{Ukai}, \cite{Pal}, \cite{Pal1} (see some additional references in \cite{ChiganskyKleptsyna}). In this way the two-term asymptotics of the eigenvalues
with the remainder estimate and the eigenfunction asymptotics was obtained. In later papers \cite{ChiKlM1}, \cite{ChiKlM2},  \cite{ChiKlM3} similar results were obtained for the problem \eqref{main_eq_ell_1} with some other boundary conditions. In \cite{Naz20} a slightly more general point of view was provided and the eigenproblem \eqref{main_eq_ell_1} with general self-adjoint boundary conditions was considered. This provided a unified approach that encompassed the previous results.
\medskip

We generalize the previous results for the problem \eqref{main_eq}--\eqref{integral_operator} of arbitrary order $2\ell$, $\ell\in \mathbb N$. We assume that the operator $(-1)^{\ell} \psi^{(2\ell)}$ with boundary conditions \eqref{boundary_conditions} is positive definite (some weaker assumptions are discussed in Remark~\ref{remark_about_nu_zero}). 
The main result, Theorem \ref{thm:mainest}, is formulated and proved for the special case of {\bf almost separated} boundary conditions, see below. However, a number of intermediate assertions are universal and hold for arbitrary Birkhoff regular boundary conditions \eqref{boundary_conditions} (see \cite[Ch. II, \S 4]{Naimark} for the definition).
The general boundary conditions, as well as more general ODOs in the right-hand side of \eqref{main_eq}, will be considered in a subsequent paper.
\medskip

Let $d_j$ denote the higher of the degrees of polynomials $Q_{0,j}$ and $Q_{1,j}$ in \eqref{boundary_conditions}, and let $\mathfrak{a}_{0,j}$ and $\mathfrak{a}_{1,j}$ denote
the coefficients of $t^{d_j}$ for $Q_{0,j}(t)$ and $Q_{1,j}(t)$, respectively (thus, $\mathfrak{a}_{0,j}$ and $\mathfrak{a}_{1,j}$ cannot vanish simultaneously). We assume that the system of boundary conditions \eqref{boundary_conditions} is normalized. This means that the quantity 
\begin{equation}\label{eq:kappa_def}
\varkappa = \sum_{j=0}^{2\ell-1} d_j
\end{equation}
is minimal among all the systems of boundary conditions that can be obtained from \eqref{boundary_conditions} by nonsingular linear transformations; see \cite[Ch. II, \S 4]{Naimark}, and also \cite{Shkalikov} in the case of a more general setting. 

We recall that the system of boundary conditions \eqref{boundary_conditions} is called 
\begin{itemize}
    \item {\bf almost separated}  (or separated in principal order) if in $\ell$ boundary conditions, (without loss of generality) for $j=0,\dots, \ell-1$ one has $\mathfrak{a}_{0,j}\ne 0$, $\mathfrak{a}_{1,j}=0$, whereas for $j=\ell,\dots, 2\ell-1$ one has $\mathfrak{a}_{0,j}= 0$, $\mathfrak{a}_{1,j}\ne 0$; 

\item {\bf separated} if 
$$
Q_{1,j}(t)\equiv0, \quad j=0,\dots, \ell-1; \qquad Q_{0,j}(t) \equiv0, \quad j=\ell,\dots, 2\ell-1.
$$
\end{itemize}

Now we can formulate our main result.

\begin{theorem}
\label{thm:mainest}
Let the operator $(-1)^{\ell} \psi^{(2\ell)}$ supplemented by (almost) separated
boundary conditions \eqref{boundary_conditions} be positive definite. Then the eigenvalues of the problem \eqref{main_eq}--\eqref{integral_operator} enumerated in non-increasing order in accordance with their multiplicities have the following asymptotics as $m\to\infty$:
\begin{multline*}
\lambda_{m} = \sin \frac{\pi\alpha}{2}\, \Gamma(3-\alpha)\times{}\\
{}\times\left( \pi \left[ m + \dfrac{\ell-1}{2} + \dfrac{\alpha-1}{4} - \dfrac{\varkappa - \ell(\ell-1)}{2\ell+1-\alpha}\right] + O(m^{-1}) \right)^{\alpha - 2\ell - 1},
\end{multline*}
where $\varkappa$ is given by \eqref{eq:kappa_def} and the remainder $O(m^{-1})$ is uniformly bounded with respect to $\alpha\in[\alpha_0, 2-\alpha_0]$ for any $\alpha_0\in(0,1)$.
\end{theorem}

This paper has the following structure. In Section~\ref{sec:alpha_below_1} we consider the case \mbox{$0<\alpha<1$}. In subsection~\ref{sec:transformation_alpha_below_1} we transform problem \eqref{main_eq} into an equivalent system of linear algebraic equations (see Theorem~\ref{thm1}). Subsection~\ref{sec:linear_system_for_below_1} is devoted to the case of $\ell$ odd, while subsection~\ref{sec:linear_system_for_below_1_even} considers even $\ell$. In both cases, we solve an appropriate approximation of this system to obtain the eigenvalue asymptotics up to an integer shift in Theorems~\ref{thm:main} and \ref{thm:main_even} respectively. Together with the shift analysis of Theorem~\ref{thm_k_alpha_constant}, this yields the statement of Theorem~\ref{thm:mainest} for $\alpha<1$.

In Section~\ref{sec:alpha_above_1} we deal with the case \mbox{$1<\alpha<2$}. The scheme is very similar, but essential changes are necessary in most key points of the proof. The result is Theorem~\ref{thm1_alpha_gt_1}, which is analogous to Theorem~\ref{thm1}, as well as Theorem~\ref{thm:main_even_1} for even $\ell$, which corresponds to Theorem~\ref{thm:main_even}. Theorem~\ref{thm:main} for odd $\ell$ and Theorem~\ref{thm_k_alpha_constant} hold with mild changes. This completes the proof of Theorem~\ref{thm:mainest} in all cases.

In Appendices we collect auxiliary facts and estimates. In Appendix~\ref{app_X_c}, we analyze the solution of the special Riemann--Hilbert problem. In Appendix~\ref{app_A}, we formulate Newton's identities and apply them to explicitly evaluate the coefficients of the approximative linear systems described above. In Appendix~\ref{appLemma1}, we obtain the estimates necessary for the solvability of the key integral equations \eqref{tilda_S_D_equations} and analyze their solutions with polynomial asymptotics.
\bigskip
 
We use the following notation.
\begin{itemize}
    \item $[a]:= a+O(\nu^{-1})$ is the conventional Birkhoff symbol.
    \item For a matrix $A$, $\{A\}$ is the Birkhoff symbol applied element-wise.
    \item For a function $F$ analytic in $\mathbb{C}\setminus\mathbb{R}$, $F^\pm (t)$ stand for the limits at the real line from above and below respectively.
    \item $M^{n\times k}$ is the space of $(n\times k)$-matrices.
    \item $\arg$ is the complex argument, restricted to $[-\pi, \pi]$.
\end{itemize}

\section{Analysis of the problem \eqref{main_eq} for $\alpha < 1$}
\label{sec:alpha_below_1}

First, we consider in detail the case $\alpha < 1$. In this case the equation \eqref{main_eq} reads as follows:
\begin{equation}\label{main_eq_below_1}
(1-\alpha/2) (1-\alpha) \int\limits_0^1 |x-y|^{-\alpha} \psi(y) dy = \lambda (-1)^{\ell} \psi^{(2\ell)}(x).
\end{equation}

\subsection{Transformation of the problem}
\label{sec:transformation_alpha_below_1}
Following the pioneering work \cite[Sec.~5.1]{ChiganskyKleptsyna} we define
\begin{equation}\label{eq:u_u0_def}
u(x,t) = \int\limits_0^1 e^{-t |x-y|} \psi(y) dy, \qquad
u_0(x) = \int\limits_0^\infty t^{\alpha-1} u(x,t) dt.
\end{equation}
Then \eqref{main_eq_below_1} becomes
\[
u_0(x) = \xi_\alpha \psi^{(2\ell)}(x), \qquad \xi_\alpha = \dfrac{\lambda (-1)^{\ell}}{(1-\alpha/2) (1-\alpha)} \Gamma(\alpha).
\]
The Laplace transform gives
\begin{equation}\label{u0_laplace_1}
\widehat{u}_0(z) = \xi_\alpha \{ z^{2\ell}\widehat{\psi}(z) +
e^{-z} \sum\limits_{k=0}^{2\ell-1} \psi^{(2\ell-1-k)}(1)z^k -
\sum\limits_{k=0}^{2\ell-1} \psi^{(2\ell-1-k)}(0) z^{k}\}.
\end{equation}
On the other hand, differentiating $u(x,t)$ twice with respect to $x$ gives the equation
\begin{equation}
\label{eq:uttag}
u''(x,t) = t^2 u(x,t) -2t \psi(x)
\end{equation}
subject to the boundary conditions
\begin{equation}
\label{eq:bnccnd}
\begin{aligned}
& u'(0,t)= \phantom{+} tu(0,t) \\
& u'(1,t) = -t u(1,t).
\end{aligned}
\end{equation}
Let us compute the Laplace transform of both sides of \eqref{eq:uttag}. To this end, we have
\begin{align*}
\widehat {u''}(z,t) & :=
\int\limits_0^1 e^{-zx}u''(x,t)dx \\
& =
e^{-z}u'(1,t)-u'(0,t) +z \Big(e^{-z} u(1,t)-u(0,t)+z \widehat u(z,t)\Big)\\
& =e^{-z}\Big(u'(1,t) +z    u(1,t)\Big) -\Big(u'(0,t) +z u(0,t)\Big)+z^2 \widehat u(z,t).
\end{align*}
After plugging in the boundary conditions \eqref{eq:bnccnd}, this becomes
$$
\widehat {u''}(z,t)  = e^{-z} (z -t )u(1,t) - (z+t)u(0,t)+z^2 \widehat u(z,t),
$$
which, along with \eqref{eq:uttag}, gives
\begin{equation}
\label{eq:laplace_u_formula}
(t^2 - z^2) \widehat{u}(z,t) = 2t \widehat{\psi}(z) - u(0,t)(z+t) - e^{-z} u(1, t)(t-z), 
\end{equation}
so for $z \not\in \mathbb{R}$ from \eqref{eq:u_u0_def} we have
\begin{equation}\label{u0_laplace_2}
\widehat{u}_0(z) = \int\limits_0^\infty t^{\alpha-1} \widehat{u}(z,t) dt = \widehat{\psi}(z) \mu(z) -\Psi_0(z) - e^{-z} \Psi_1(-z), 
\end{equation}
where
\begin{equation}\label{eq:mu_def}
\mu(z) = 2\int\limits_0^\infty \dfrac{t^\alpha}{t^2 - z^2} dt =
\dfrac{\pi}{\cos \frac{\pi}{2}\alpha } z^{\alpha -1} e^{\pm \frac{1-\alpha}{2}\pi i}, \quad \mathrm{Im}(z) \gtrless 0,
\end{equation}
\begin{equation}\label{eq:Psi_def}
\Psi_j(z) = \int\limits_0^\infty \dfrac{t^{\alpha-1} u(j, t)}{t-z} dt, \qquad j=0,1.
\end{equation}
Thus, from \eqref{u0_laplace_1} and \eqref{u0_laplace_2} we obtain
\begin{equation}\label{psi_laplace}
\xi_\alpha z^{2\ell} \widehat{\psi}(z) = 
\dfrac{\Phi_0(z) + e^{-z} \Phi_1(-z)}{\Lambda(z)},
\end{equation}
where
\begin{align}
&\Phi_0(z) = -\Psi_0(z) + \xi_\alpha \sum\limits_{k=0}^{2\ell-1} \psi^{(2\ell-1-k)}(0) z^{k}, \label{Phi_0_def} \\
&\Phi_1(z) = -\Psi_1(z) - \xi_\alpha \sum\limits_{k=0}^{2\ell-1} \psi^{(2\ell-1-k)}(1)(-z)^k, \label{Phi_1_def} \\
&\Lambda(z) = 1 - \dfrac{z^{-2\ell}}{\xi_\alpha} \mu(z) = \begin{cases}
1 - \left(\dfrac{z}{i\nu} \right)^{\alpha - 2\ell - 1}, &\mathrm{Im}(z) > 0,  \\
1 - \left(\dfrac{zi}{\nu} \right)^{\alpha - 2\ell - 1}, &\mathrm{Im}(z) < 0, \\
\end{cases} \label{Lambda} \\
&\nu = \left(\dfrac{(1-\alpha/2)(1-\alpha) \pi}{\lambda \Gamma(\alpha) \cos\frac{\pi}{2}\alpha}\right)^{\frac{1}{2\ell + 1 - \alpha}} \in \mathbb{R}_+. \label{nu}
\end{align}
The function $\Lambda$ is defined in $\mathbb{C}\setminus \mathbb{R}$ and has the following zeroes:
\begin{equation}\label{Lambda_zeroes}
z_k = \pm \nu \mathcal{S}_k, \quad |k| \leqslant \mathfrak{n} := \left\lfloor \tfrac{2\ell + 1 -\alpha}{4}\right\rfloor,\end{equation}
where 
\begin{equation}\label{eq:varphi_def}
\mathcal{S}_k = \exp\left( i\left(\dfrac{\pi}{2} - 2 k \varphi\right)  \right), \quad \varphi = \dfrac{\pi}{2\ell+1-\alpha}.
\end{equation}
The number of zeroes 
depends on the parity of $\ell$: for odd $\ell$ there are $2\ell$ zeroes, while for even $\ell$ 
there are $2(\ell+1)$ zeroes. 

\begin{remark}
\label{remark_roots_imaginary_part}
Note that for $\ell$ even, $k=\frac{\ell}{2}$ is admissible, and the argument of the corresponding root $\mathcal{S}_{\frac{\ell}{2}}$ tends to zero as $\alpha\to 1-0$. This necessitates the consideration of subtle estimates in Lemma~\ref{lemma_h_0} in Appendix~\ref{appLemma1_below_1}.
\end{remark}

Since $\widehat{\psi}$ is an entire function, $z_k$ must be zeroes of the numerator in the right-hand side of \eqref{psi_laplace}:
\begin{equation}\label{eq:numerator_zeroes}
\Phi_0(z_k) + e^{-z_k} \Phi_1(-z_k) = 0, \quad |k| \leqslant \mathfrak{n}.
\end{equation}
The function $\Lambda$ also has limits on the real axis
\begin{equation}\label{Lambda_plus_def}
\Lambda^\pm(t) := \lim_{z\to t\pm i0}\Lambda(z) = 
1 - (-1)^\ell \left| \dfrac{t}{\nu} \right|^{\alpha-2\ell-1} \begin{cases}
 e^{\pm i\pi \frac{1-\alpha}{2}}, & t>0, \\
 e^{\mp i\pi \frac{1-\alpha}{2}}, & t<0.
\end{cases}
\end{equation}
The following relations are clearly true:
\begin{equation}\label{lambda_conj}
\Lambda^-(t) = \overline{\Lambda^+}(t) = \Lambda^+(-t).
\end{equation}
We introduce the function 
\begin{equation}\label{theta_def}
\theta(t) = \arg \Lambda^+(t) = -\theta(-t)
\end{equation}
and notice that
\begin{equation}\label{theta_0_def}
\theta_0(t) := \theta(\nu t) = (-1)^{\ell+1} \arccot \dfrac {(-1)^{\ell+1}\cos\left(\frac{\pi(1-\alpha)}{2}\right) + t^{2\ell + 1 - \alpha} }{\sin\left(\frac{\pi(1-\alpha)}{2}\right)}.
\end{equation}
Evidently, $\theta_0$ is independent of $\nu$, does not change sign and is monotone, $\theta_0(+\infty) = 0$ and
\begin{equation}\label{theta_0_plus}
\theta_0(0+) = \begin{cases}
\frac{\pi(1-\alpha)}{2}, & \ell \notdivisible 2, \\
-\frac{\pi(1+\alpha)}{2}, & \ell\divisible 2.
\end{cases}
\end{equation}

Now we look at the equation \eqref{psi_laplace} on the real line. The left-hand side is an entire function, therefore the right-hand part is entire as well and must be continuous when crossing the real line $\mathbb{R}$, thus we obtain
\[
\begin{cases}
\dfrac{1}{\Lambda^+(t)}(e^{-t}\Phi_1(-t) + \Phi_0^+(t)) =
\dfrac{1}{\Lambda^-(t)}(e^{-t}\Phi_1(-t) + \Phi_0^-(t)), & t>0, \\
\dfrac{1}{\Lambda^+(t)}(e^{-t}\Phi_1^-(-t) + \Phi_0(t)) =
\dfrac{1}{\Lambda^-(t)}(e^{-t}\Phi_1^+(-t) + \Phi_0(t)) , & t<0,
\end{cases}
\]
or equivalently, considering \eqref{lambda_conj},
\begin{equation}\label{system_with_lambdas}
\begin{cases}
\Phi_0^+(t) - \dfrac{\Lambda^+(t)}{\Lambda^-(t)}\Phi_0^-(t) = e^{-t}\Phi_1(-t)\left(\dfrac{\Lambda^+(t)}{\Lambda^-(t)} - 1\right), \\
\Phi_1^+(t) - \dfrac{\Lambda^+(t)}{\Lambda^-(t)}\Phi_1^-(t) = e^{-t}\Phi_0(-t)\left(\dfrac{\Lambda^+(t)}{\Lambda^-(t)} - 1\right),
\end{cases}
\qquad t>0.
\end{equation}
Since 
\[
\dfrac{\Lambda^+(t)}{\Lambda^-(t)} = \dfrac{\Lambda^+(t)}{\overline{\Lambda^+}(t)} = e^{2i\theta(t)},
\]
we can rewrite \eqref{system_with_lambdas} as
\begin{equation}\label{system_without_lambdas}
\begin{cases}
\Phi_0^+(t) - e^{2i\theta(t)}\Phi_0^-(t) = 2i e^{-t} \sin(\theta(t)) e^{i\theta(t)} \Phi_1(-t), \\
\Phi_1^+(t) - e^{2i\theta(t)}\Phi_1^-(t) = 2i e^{-t} \sin(\theta(t)) e^{i\theta(t)} \Phi_0(-t),
\end{cases}
\qquad t>0.
\end{equation}

We know from the definitions \eqref{Phi_0_def}, \eqref{Phi_1_def} and \eqref{eq:Psi_def} that $\Phi_{0,1}$ behave as polynomials of order no greater than $2\ell-1$ at infinity whereas they are $O(z^{\alpha-1})$ at the origin. 
To transition from the weighted Riemann--Hilbert problems to the standard ones, we define an auxiliary function with a cut at the positive semiaxis:
\begin{equation}\label{Xc_def}
X_c(z) := \exp \left( \dfrac{1}{\pi} \int\limits_0^\infty \dfrac{\theta_0(s)}{s-z} ds  \right), \qquad \dfrac{X_c^+(t)}{X_c^-(t)} = e^{2i\theta_0(t)}, \quad t > 0.
\end{equation}
It is easy to see that it has the following behavior at the origin: 
\[
X_c(z) \asymp \exp \left( -\dfrac{\theta_0(0+)}{\pi} \ln z \right) = z^{-\frac{\theta_0(0+)}{\pi}}, \quad z \to 0.
\]
Therefore, the function
\begin{equation}\label{X0_def}
X_0(z) := \begin{cases}
X_c(z), & \ell \notdivisible 2, \\
\frac{1}{z} X_c(z), & \ell\divisible 2,
\end{cases}
\end{equation}
satisfies
\begin{equation}\label{X_0_conditions}
\dfrac{X_0^+(t)}{X_0^-(t)} = e^{2i\theta_0(t)}, \quad t > 0; \qquad X_0(z) \asymp z^{\frac{\alpha - 1}{2}}, \quad z\to 0.
\end{equation}

Using \eqref{X_0_conditions} we rewrite \eqref{system_without_lambdas} as follows
\[
\begin{cases}
\dfrac{\Phi_0^+(\nu t)}{X_0^+(t)} - \dfrac{\Phi_0^-(\nu t)}{X_0^-(t)} =
2i e^{-\nu t} \sin(\theta_0(t)) e^{i\theta_0(t)} \dfrac{X_0(-t)}{X_0^+(t)}\dfrac{\Phi_1(-\nu t)}{X_0(-t)}, \\
\dfrac{\Phi_1^+(\nu t)}{X_0^+(t)} - \dfrac{\Phi_1^-(\nu t)}{X_0^-(t)} =
2i e^{-\nu t} \sin(\theta_0(t)) e^{i\theta_0(t)} \dfrac{X_0(-t)}{X_0^+(t)}\dfrac{\Phi_0(-\nu t)}{X_0(-t)}.
\end{cases}
\]
Therefore, the functions
\begin{equation}\label{S_D_definition}
S(z) = \dfrac{\Phi_0(\nu z) + \Phi_1(\nu z)}{2 X_0(z)}, \qquad D(z) = \dfrac{\Phi_0(\nu z) - \Phi_1(\nu z)}{2 X_0(z)}
\end{equation}
satisfy equations
\begin{equation}\label{eq:S_D_equations}
\begin{cases}
S^+(t) - S^-(t) = 2i e^{-\nu t} h_0(t) S(-t), \\
D^+(t) - D^-(t) = - 2i e^{-\nu t} h_0(t) D(-t),
\end{cases}
\qquad t>0,
\end{equation}
where
\begin{equation}\label{h0_definition}
\begin{split}
h_0(t) &= e^{i\theta_0(t)} \sin(\theta_0(t)) \dfrac{X_0(-t)}{X_0^+(t)} \\
{} &= \sin(\theta_0(t)) \exp \bigg( -\dfrac{1}{\pi} \int\limits_0^\infty \theta'_0(s) \ln \left| \dfrac{s+t}{s-t} \right|ds \bigg)
\end{split}
\end{equation}
(here we used \eqref{Xc_def}, \eqref{X0_def} and integration by parts).

The Sokhotski-Plemelj formula yields
\begin{equation}\label{SDeq}
\begin{aligned}
&S(z) = \dfrac{1}{\pi} \int\limits_0^\infty \dfrac{e^{-\nu s}h_0(s)}{s-z} S(-s) \, ds + P_S(z), \\
&D(z) = -\dfrac{1}{\pi} \int\limits_0^\infty \dfrac{e^{-\nu s}h_0(s)}{s-z} D(-s) \, ds + P_D(z),
\end{aligned}
\end{equation}
where $P_S$ and $P_D$ are the Laurent series. Due to the relations \eqref{S_D_definition}, \eqref{Phi_0_def}, \eqref{Phi_1_def} and \eqref{eq:Psi_def}, we have $S(z), D(z) = O(z^{\frac{\alpha-1}{2}})$ as $z\to 0$ and polynomial behavior at infinity, which means that $P_S$ and $P_D$ are polynomials of appropriate order that will be described later. 
Substituting $z = -t$, $t > 0$ we obtain the integral equations
\begin{equation}\label{tilda_S_D_equations}
\widetilde{S}(t) - \mathcal{A}[\widetilde{S}](t) = P_S(-t), \quad \widetilde{D}(t) + \mathcal{A}[\widetilde{D}](t) = P_D(-t),
\end{equation}
where $\widetilde{S}(t) = S(-t)$, $\widetilde{D}(t) = D(-t)$ and $\mathcal{A}$ is an integral operator with the kernel $A(t,s) = \frac{e^{-\nu s}h_0(s)}{\pi(s+t)}$, $s,t\in\mathbb{R_+}$.

By \cite[Lemma 5.6]{ChiganskyKleptsyna} (see Proposition~\ref{prop_lemma56}) the operator $\mathcal{A}$ is contracting on $L_2(\mathbb{R}_+)$ for $\nu$ large enough. Due to \eqref{eq:A_of_polynomials} and Lemma~\ref{lemma_h_0} it also maps arbitrary polynomials into $L_2(\mathbb{R}_+)$. Therefore, equations \eqref{tilda_S_D_equations} are uniquely solvable, and $\widetilde{S}, \widetilde{D} \in L_2(\mathbb{R}_+)$.

At the same time, looking at the behavior of functions $\Phi_{0,1}$ (see \eqref{Phi_0_def}, \eqref{Phi_1_def}) as $z\to\infty$ and taking into account \eqref{X0_def} and \eqref{X_c_asymp}, we see that
\begin{equation}\label{d_definition}
\deg P_{S,D} \leqslant d :=  \begin{cases}
2\ell-1, &\ell \notdivisible 2, \\
2\ell, &\ell\divisible 2.
\end{cases}
\end{equation}

\begin{remark}
Let us introduce the notations for the coefficients:
\[
P_S(z) = \sum\limits_{k=0}^{d} a_k z^k, \qquad P_D(z) = \sum\limits_{k=0}^{d} b_k z^k.
\]

Note from the definitions \eqref{eq:Psi_def}, \eqref{Phi_0_def}, \eqref{Phi_1_def}, \eqref{Xc_def} and \eqref{S_D_definition}, that $S$ and $D$ are real on the negative semi-axis $\mathbb{R}_-$, therefore $a_k$ and $b_k$ are real as well.

Denote by $p_{j, \nu}$, $q_{j, \nu}$ the (unique) solutions of the equations on $\mathbb{R}_+$
\begin{equation}\label{pqeq}
\begin{aligned}
    p_{j, \nu}(t) &= t^j + \mathcal{A} [p_{j, \nu}] (t), \\     q_{j, \nu}(t) &= t^j - \mathcal{A} [q_{j, \nu}] (t). \end{aligned}
\end{equation}
Due to the linearity of the equations \eqref{tilda_S_D_equations}, substituting functions defined on $\mathbb{R}_+$ into \eqref{SDeq}, we obtain
\begin{equation}\label{S_D_expansion_p_q}
\begin{split}
    S(z) &= \sum_{j=0}^{d} a_j (-1)^j p_{j, \nu}(-z), \\
    D(z) &= \sum_{j=0}^{d} b_j (-1)^j q_{j, \nu}(-z). 
\end{split}
\end{equation}
\end{remark}

At this point we are ready to state the main result of this subsection.

\begin{theorem}\label{thm1}
1. If $\psi$ is a solution of \eqref{main_eq_below_1}, then $\widehat{\psi}$ satisfies \eqref{psi_laplace}, and the functions $S$ and $D$ derived from $\widehat{\psi}$ via the definition \eqref{S_D_definition} can be represented in the form \eqref{S_D_expansion_p_q} (recall that $p_{j, \nu}, q_{j, \nu}$ are defined as solutions of \eqref{pqeq}). Moreover, 
formulae \eqref{Lambda_zeroes}--\eqref{eq:numerator_zeroes} give additional restrictions
\begin{equation}\label{Phi_at_zeroes_theorem}
X_0(\mathcal{S}_k) (S(\mathcal{S}_k) + D(\mathcal{S}_k)) + e^{-\nu \mathcal{S}_k} X_0(-\mathcal{S}_k) (S(-\mathcal{S}_k) - D(-\mathcal{S}_k)) = 0.
\end{equation}

2. Conversely, suppose the real coefficients $a_k$, $b_k$ of the polynomials $P_S(z)$, $P_D(z)$ are chosen such that the functions $S$ and $D$, defined by \eqref{S_D_expansion_p_q} (and thus solutions to the equations \eqref{tilda_S_D_equations}), satisfy the asymptotic relations
\begin{equation}\label{Phi01_asymp_thm}
\begin{aligned}
X_0(z) (S(z) + D(z)) &= \xi_\alpha \sum\limits_{k=0}^{2\ell-1} \varphi_{0, 2\ell-1-k}\nu^k z^{k} + o(1), &\quad z\to\infty, \\
X_0(z) (S(z) - D(z)) &= -\xi_\alpha \sum\limits_{k=0}^{2\ell-1} \varphi_{1, 2\ell-1-k}(-\nu)^k z^{k} + o(1), &\quad z\to\infty,
\end{aligned}
\end{equation}
for some real coefficients $\varphi_{0, j}$ and $\varphi_{1, j}$, $j=0,\ldots,2\ell-1$, and $\nu\in\mathbb{R}_+$.
Suppose further that \eqref{Phi_at_zeroes_theorem} holds for all $|k| \leqslant \mathfrak{n}$. 

Then the function $\widehat{\psi}(z)$ given by \eqref{psi_laplace} with
\begin{align}
\label{Phi01_def_via_S_D}
\begin{split}
\Phi_0(z) &= X_0(\nu^{-1}z) (S(\nu^{-1}z) + D(\nu^{-1}z)), \\
\Phi_1(z) &= X_0(\nu^{-1}z) (S(\nu^{-1}z) - D(\nu^{-1}z)),
\end{split}
\end{align}
is an entire function of $z$, and its inverse Laplace transform, $\psi(x)$, solves the equation \eqref{main_eq_below_1} (recall that $\lambda$ is related to $\nu\in\mathbb{R}_+$ via \eqref{nu}) and has the boundary values 
\begin{equation}\label{psi_boundary_values_theorem}
\psi^{(j)}(0) = \varphi_{0, j}, \quad \psi^{(j)}(1) = \varphi_{1, j}, \qquad j=0,\ldots,2\ell-1.
\end{equation}
\end{theorem}
\begin{proof}
Assertion 1 of this theorem follows immediately from the construction performed before.

For assertion 2, notice that functions $\Phi_{0, 1}(z)$, given by \eqref{Phi01_def_via_S_D}, by construction satisfy \eqref{system_without_lambdas}, and thus \eqref{system_with_lambdas}. Therefore, if we substitute \eqref{Phi01_def_via_S_D} for $\Phi_{0,1}(z)$ in \eqref{psi_laplace}, then the function $\widehat{\psi}(z)$ has no cut on the real line. Moreover, since all zeroes $z_k$ of $\Lambda(z)$ (see \eqref{Lambda_zeroes}) are zeroes of the numerator in \eqref{psi_laplace} as well (due to \eqref{Phi_at_zeroes_theorem}), the right-hand side of \eqref{psi_laplace} has no singularities (except possibly at zero). As a result, the only singularity the function $\widehat\psi$ defined this way can have is at zero.

Suppose $\widehat\psi$ is not entire and has a singularity at zero. Then this singularity is a pole (let's say, of the degree $\mathfrak{k}\geqslant 1$). From \eqref{psi_laplace} and \eqref{Lambda}, at least one of the functions $\Phi_0(z)$ and $\Phi_1(z)$ behaves as $z^{\alpha-\mathfrak{k}-1}$ as $z\to 0$. Further, using \eqref{X_0_conditions} and \eqref{S_D_definition} we obtain at least one of the relations
\[
S(z)\asymp z^{-\mathfrak{k} + \frac{\alpha-1}{2}},
\qquad D(z)\asymp z^{-\mathfrak{k} + \frac{\alpha-1}{2}}, \qquad z\to 0.
\]
But this implies that either $\widetilde S(t)$ or $\widetilde D(t)$ is not in $L_2(\mathbb{R}_+)$, a contradiction.

Finally, the relations \eqref{psi_boundary_values_theorem} follow immediately from \eqref{Phi_0_def}, \eqref{Phi_1_def}, \eqref{Phi01_asymp_thm}.
\end{proof}

\begin{remark}
From the proof of Theorem~\ref{thm1} it is clear that $S$ and $D$ have asymptotics 
\[
S(z)\asymp z^{\frac{\alpha-1}{2}},
\qquad D(z)\asymp z^{\frac{\alpha-1}{2}}, \qquad z\to 0.
\]
It would be interesting to obtain this result as a property of equations \eqref{tilda_S_D_equations} with Hankel operator $\mathcal{A}$, without using complex variable  arguments.
\end{remark}

\begin{remark}\label{remark_system_determinant}
If $\psi$ satisfies the boundary conditions \eqref{boundary_conditions}, then they apply to the coefficients $\varphi_{0, j}$, $\varphi_{1, j}$. Using the relations \eqref{Phi01_asymp_thm}, we can thus represent the boundary conditions as additional restrictions on $S$ and $D$.

Note that the relations \eqref{Phi_at_zeroes_theorem} give us either $2\ell$ (for odd $\ell$), or $2\ell+2$ (for even $\ell$) linear equations for $a_k$, $b_k$, $k=0,\ldots,d$ (the order $d$ is defined in \eqref{d_definition}).  Together with $2\ell$ boundary conditions, they form the system of $2d+2$ linear equations for $2d+2$ values $a_k$, $b_k$. Below we show that this system is homogeneous. Its matrix (see \eqref{M_a_b_equation_odd} for odd $\ell$ and \eqref{M_a_b_equation_even} for even $\ell$) is an entire function of $\nu$ (note that $\mathcal{A}$ depends on $\nu$ analytically, therefore $p_{j,\nu}$ and $q_{j,\nu}$ are entire functions of $\nu$), and positive real zeroes of its determinant correspond to the eigenvalues of the original problem \eqref{main_eq}, \eqref{boundary_conditions} via the relation \eqref{nu}.
\end{remark}

In the following subsections we find the zeroes of this determinant asymptotically as $\nu\to\infty$, separately for the cases \mbox{$\ell \notdivisible 2$} and $\ell\divisible 2$. To achieve that, we need to know the asymptotics of the function $X_0$ (or equivalently $X_c$). These asymptotics are provided in Appendix~\ref{app:X_c_asymp_below_1} (see \eqref{X_c_asymp}).

\subsection{Linear system for odd $\ell$}
\label{sec:linear_system_for_below_1}

Recall that due to \eqref{d_definition} in this case 
the orders of the polynomials $P_S$ and $P_D$ are no greater than $2\ell-1$. By \eqref{S_D_definition} and \eqref{X_c_asymp} we have
\[
\Phi_0(\nu z) = X_0(z) (S(z) + D(z)) \underset{z\to\infty}{\sim} \left( \sum_{k=0}^{2\ell-1} \beta_k z^{-k} \right) \cdot \left( \sum\limits_{k=0}^{2\ell-1} (a_k + b_k) z^k \right).
\]
Therefore, according to the definition of $\Phi_0$ (see \eqref{Phi_0_def}), $a_k$ and $b_k$ satisfy
\begin{equation}\label{a_b_odd_eq1}
\sum_{r=0}^{2\ell-1-j} \beta_r (a_{r+j} + b_{r+j}) = \xi_\alpha \nu^j \psi^{(2\ell-1-j)}(0), \qquad j=0,1,\ldots,2\ell-1.
\end{equation}
Similarly, by \eqref{S_D_definition} we have
\[
\Phi_1(\nu z) = X_0(z) (S(z) - D(z)) \underset{z\to\infty}{\sim} \left( \sum_{k=0}^{2\ell-1} \beta_k z^{-k} \right) \cdot \left( \sum\limits_{k=0}^{2\ell-1} (a_k - b_k) z^k \right),
\]
and according to \eqref{Phi_1_def} $a_k$ and $b_k$ satisfy
\begin{equation}\label{a_b_odd_eq2}
\sum_{r=0}^{2\ell-1-j} \beta_r (a_{r+j} - b_{r+j}) = -\xi_\alpha (-\nu)^j \psi^{(2\ell-1-j)}(1), \qquad j=0,1,\ldots,2\ell-1.
\end{equation}
We introduce the matrices
\begin{equation}\label{Matrices_def_odd}
\begin{split}
\mathcal{B} &= 
\begin{pmatrix}
1 & \beta_1 & \beta_2 & \ldots & \beta_{2\ell-1} \\
0 & 1 & \beta_1 & \ldots & \beta_{2\ell-2} \\
\vdots & \vdots & \vdots & \vdots & \vdots \\
0 & \ldots & \ldots & \ldots & 1
\end{pmatrix} \in M^{2\ell \times 2\ell}, \\
N &= \diag(1, \nu, \nu^2, \ldots, \nu^{2\ell-1})
\in M^{2\ell \times 2\ell}, \\
\pmb{\psi}_0 &= (\psi^{(2\ell-1)}(0), \psi^{(2\ell-2)}(0), \ldots, \psi(0))^\top, \\
\pmb{\psi}_1 &= (-\psi^{(2\ell-1)}(1), \psi^{(2\ell-2)}(1), \ldots, -\psi'(1), \psi(1))^\top, \\
a &= (a_0, a_1, \ldots, a_{2\ell-1})^\top, \quad b = (b_0, b_1, \ldots, b_{2\ell-1})^\top.
\end{split}
\end{equation}
In these notations we can rewrite \eqref{a_b_odd_eq1} and \eqref{a_b_odd_eq2} as
\begin{equation}\label{a_b_odd_matrix_eq1}
    \begin{cases}
    \mathcal{B} a + \mathcal{B} b = \xi_\alpha N \pmb{\psi}_0, \\
    \mathcal{B} a - \mathcal{B} b = \xi_\alpha N \pmb{\psi}_1.
    \end{cases}
\end{equation}

\subsubsection{Boundary conditions}
\label{sec:boundary_conditions_odd}
We rewrite the boundary conditions \eqref{boundary_conditions} for the problem \eqref{main_eq} in the matrix form
\begin{equation}\label{boundary_conditions_matrix_form}
\mathcal{Q}_0 \pmb{\psi}_0 + \mathcal{Q}_1 \pmb{\psi}_1 = 0,
\end{equation}
where matrices $\mathcal{Q}_{0,1}\in M^{2\ell \times 2\ell}$ 
contain the coefficients of $Q_{0,j}$, $Q_{1,j}$ in appropriate entries with appropriate signs.

Then \eqref{a_b_odd_matrix_eq1} and \eqref{boundary_conditions_matrix_form} give the following equation on $a$ and $b$:
\begin{equation}\label{a_b_odd_matrix_eq2_1}
\begin{bmatrix}
\mathcal{Q}_0 & \mathcal{Q}_1
\end{bmatrix}
\begin{bmatrix}
 N^{-1} & 0 \\
0 & N^{-1}
\end{bmatrix}
\begin{bmatrix}
\mathcal{B} & \mathcal{B} \\
\mathcal{B} & -\mathcal{B}
\end{bmatrix}
\begin{bmatrix}
a \\
b
\end{bmatrix} = 0.
\end{equation}

Note that $N^{-1}$ contains negative powers of $\nu$, so as $\nu\to\infty$, we can get rid of the lower order terms of $Q_{0,j}, Q_{1,j}$ in $\mathcal{Q}_{0,1}$. Specifically, if we denote 
\[
\widetilde{N} = \nu^{2\ell-1} \cdot \diag(\nu^{-d_0}, \nu^{-d_1}, \ldots, \nu^{-d_{2\ell-1}})
\]
(recall that $d_j$, $j=0,\ldots,2\ell-1$ are defined in the introduction and denote the higher of the degrees of $Q_{0,j}$ and $Q_{1,j}$), then
\[
\widetilde{N}\begin{bmatrix}
\mathcal{Q}_0 & \mathcal{Q}_1
\end{bmatrix}
\begin{bmatrix}
 N^{-1} & 0 \\
0 & N^{-1}
\end{bmatrix} = \begin{bmatrix}
\{\widetilde{\mathcal{Q}}_0\} & \{\widetilde{\mathcal{Q}}_1\}
\end{bmatrix},
\]
where the entries of $\widetilde{\mathcal{Q}}_{0,1}$ are zeroes, except for ones corresponding 
to  
$\mathfrak{a}_{0,j}$ and $\mathfrak{a}_{1,j}$.\footnote{Recall that $\mathfrak{a}_{0,j}$ and $\mathfrak{a}_{1,j}$ are the coefficients of $t^{d_j}$ for the polynomials $Q_{0,j}$ and $Q_{1,j}$, respectively, and do not vanish at the same time.} 
Recall that $\{A\}$ is the matrix Birkhoff symbol 
defined in the list of notation in the introduction.

Now we multiply \eqref{a_b_odd_matrix_eq2_1} by $\widetilde{N}$ from the left and arrive at
\begin{equation}\label{a_b_odd_matrix_eq2}
\begin{bmatrix}
\{\widetilde{\mathcal{Q}}_0\} & \{\widetilde{\mathcal{Q}}_1\}
\end{bmatrix}
\begin{bmatrix}
\mathcal{B} & \mathcal{B} \\
\mathcal{B} & -\mathcal{B}
\end{bmatrix}
\begin{bmatrix}
a \\
b
\end{bmatrix} = 0.
\end{equation}

\subsubsection{Algebraic conditions}
Note that since \mbox{$\ell \notdivisible 2$}, the zeroes $\mathcal{S}_k$ are enumerated with $k=-\mathfrak n,\ldots, \mathfrak n$, where $\mathfrak n = \frac{\ell-1}{2}$.
The relation \eqref{Phi_at_zeroes_theorem} could be rewritten as
\[
e^{\frac{\nu}{2}\mathcal{S}_k} X_0(\mathcal{S}_k) (S(\mathcal{S}_k) + D( \mathcal{S}_k)) + e^{-\frac{\nu}{2}\mathcal{S}_k} X_0(-\mathcal{S}_k) (S(- \mathcal{S}_k) - D(-\mathcal{S}_k)) = 0, 
\]
or, using the expansions \eqref{S_D_expansion_p_q},
\begin{equation}\label{S_k_equation_p_q}
\begin{split}
    &e^{\frac{\nu}{2}\mathcal{S}_k} X_0(\mathcal{S}_k) \left(\sum_{j=0}^{2\ell-1} a_j (-1)^j p_{j, \nu}( - \mathcal{S}_k) + \sum_{j=0}^{2\ell-1} b_j (-1)^j q_{j, \nu}(-\mathcal{S}_k)\right) \\
    {} + &e^{-\frac{\nu}{2}\mathcal{S}_k} X_0(-\mathcal{S}_k) \left( \sum_{j=0}^{2\ell-1} a_j (-1)^j p_{j, \nu}(\mathcal{S}_k) - \sum_{j=0}^{2\ell-1} b_j (-1)^j q_{j, \nu}(\mathcal{S}_k)\right) = 0.
\end{split}
\end{equation}

Consider $k>0$. We have $\Re (\mathcal{S}_k) > 0$, thus $e^{-\frac{\nu}{2}\mathcal{S}_k} \to 0$ as $\nu\to\infty$ and clearly admits an estimate $O(\nu^{-1})$ uniformly in $\alpha\in(0,1]$. Therefore, considering Lemma \ref{lemma_p_q_asymp} in Appendix \ref{appLemma1_below_1}, we see that for $k>0$ the equations \eqref{S_k_equation_p_q} turn into
\begin{equation}\label{S_k_equation_k_positive}
\sum_{j=0}^{2\ell-1} a_j [\mathcal{S}_k^j] + \sum_{j=0}^{2\ell-1} b_j [\mathcal{S}_k^j] = 0, \quad k= 1,\ldots, \mathfrak n.
\end{equation}
Recall that $[a] = a + O(\nu^{-1})$ is the standard Birkhoff symbol. Note also that $|\mathcal{S}_k| = 1$,
therefore all $O(\nu^{-1})$ here are uniform in $\alpha\in[\alpha_0,1)$ due to Lemma~\ref{lemma_p_q_asymp} and Lemma~\ref{lemma_X_0_ratio} in Appendix~\ref{app_X_c}.

Notice that relations \eqref{S_k_equation_k_positive} hold together with their conjugate ones. Taking into account that $a_k$ and $b_k$ are real, we can rewrite these relations as 
\begin{equation}\label{G_matrix_1}
    \{G\} a + \{G\} b = 0,
\end{equation}
where
\begin{equation}\label{eq:G_def}
G = 
\begin{pmatrix}
1 & \mathcal{S}_{1} & \mathcal{S}_{1}^2 & \ldots & \mathcal{S}_{1}^{2\ell-1} \\
1 & \mathcal{S}_{2} & \mathcal{S}_{2}^2 & \ldots & \mathcal{S}_{2}^{2\ell-1} \\
\vdots & \vdots & \vdots & \vdots & \vdots \\
1 & \mathcal{S}_{\mathfrak n} & \mathcal{S}_{\mathfrak n}^2 & \ldots & \mathcal{S}_{\mathfrak n}^{2\ell-1} \\
1 & \overline{\mathcal{S}}_{1} & \overline{\mathcal{S}}_{1}^2 & \ldots & \overline{\mathcal{S}}_{1}^{2\ell-1} \\
\vdots & \vdots & \vdots & \vdots & \vdots \\
1 & \overline{\mathcal{S}}_{\mathfrak n} & \overline{\mathcal{S}}_{\mathfrak n}^2 & \ldots & \overline{\mathcal{S}}_{\mathfrak n}^{2\ell-1} \\
\end{pmatrix} \in M^{(\ell-1) \times 2\ell}.
\end{equation}

Similarly, when $k<0$, we have $\Re (\mathcal{S}_k) < 0$, thus $e^{\frac{\nu}{2}\mathcal{S}_k} \to 0$ as $\nu\to\infty$. Therefore, we arrive at
\begin{equation*}\sum_{j=0}^{2\ell-1} a_j [(-\mathcal{S}_k)^j] - \sum_{j=0}^{2\ell-1} b_j [(-\mathcal{S}_k)^j] = 0, \quad k = -\mathfrak n, \ldots, -1,
\end{equation*}
where all $O(\nu^{-1})$ are uniform in $\alpha\in[\alpha_0,1)$. Note that $\mathcal{S}_{-k} = -\overline{\mathcal{S}}_k$, so the equations above can be rewritten as
\begin{equation*}\sum_{j=0}^{2\ell-1} a_j [\mathcal{S}_k^j] - \sum_{j=0}^{2\ell-1} b_j [\mathcal{S}_k^j] = 0, \quad k = 1,\ldots, \mathfrak n.
\end{equation*}
Together with their conjugates, these relations give us the matrix equation
\begin{equation}\label{G_matrix_2}
\{G\} a - \{G\} b = 0.
\end{equation}

Additionally, when $k=0$, the imaginary zeroes $\mathcal{S}_0 = i$, $\overline{\mathcal{S}}_0 = - i$ in the relation \eqref{S_k_equation_p_q} give us two more equations. For $\mathcal{S}_0=i$, using Lemma~\ref{lemma_p_q_asymp} in Appendix~\ref{app_X_c}, we rewrite \eqref{S_k_equation_p_q} as
\begin{equation*}\begin{split}
e^{i\frac{\nu}{2}} X_0(i) &\left(\sum_{j=0}^{2\ell-1} a_j (i^j+O(\nu^{-1})) + \sum_{j=0}^{2\ell-1} b_j (i^j+ O(\nu^{-1}))\right) \\
{} + &e^{-i\frac{\nu}{2}} \overline{X_0(i)} \left( \sum_{j=0}^{2\ell-1} a_j ((-i)^j+O(\nu^{-1})) - \sum_{j=0}^{2\ell-1} b_j ((-i)^j+O(\nu^{-1}))\right) = 0,
\end{split}
\end{equation*}
and a similar conjugated relation for $\overline{\mathcal{S}}_0=-i$. This results in
\[
\sum_{j=0}^{2\ell-1} a_j \Re \Big[e^{i(\frac{\nu}{2} +\arg X_0(i))}i^j\Big] \pm i \sum_{j=0}^{2\ell-1} b_j \Im\Big[e^{i(\frac{\nu}{2} +\arg X_0(i))} i^j\Big] = 0,
\]
which leads to
\begin{equation}\label{S0_equations}
    \begin{cases}
    \sum\limits_{j=0}^{2\ell-1} (\cos \gamma_j(\nu) + O(\nu^{-1})) a_j + i (\sin \gamma_j(\nu) + O(\nu^{-1})) b_j = 0, \\
    \sum\limits_{j=0}^{2\ell-1} (\cos \gamma_j(\nu) + O(\nu^{-1})) a_j - i (\sin \gamma_j(\nu) + O(\nu^{-1})) b_j = 0,
    \end{cases}
\end{equation}
where $O(\nu^{-1})$ are uniform in $\alpha\in[\alpha_0,1)$ and
\begin{equation}\label{gamma_j_definition}
\gamma_j(\nu) = \dfrac{\nu}{2} + \arg (X_0(i)) + j\dfrac{\pi}{2}.
\end{equation}

\subsubsection{Complete conditions}
\label{sec:complete_conditions_odd}
Denote
\[
\mathfrak{Cos}(\nu) = ( \cos \gamma_0(\nu), \cos \gamma_1(\nu), \ldots, \cos \gamma_{2\ell-1}(\nu)),
\]
\[
\mathfrak{Sin}(\nu) = ( \sin \gamma_0(\nu), \sin \gamma_1(\nu), \ldots, \sin \gamma_{2\ell-1}(\nu)),
\]
\begin{equation}\label{eq:J_def}
\mathcal{J}_\pm= (1, \pm i, -1, \mp i, \ldots, (\pm i)^{2\ell-1}).
\end{equation}
Unifying all of the conditions stated in \eqref{a_b_odd_matrix_eq2}, \eqref{G_matrix_1}, \eqref{G_matrix_2}, \eqref{S0_equations} we arrive at the following relation on $a, b$:
\[
\mathfrak{M}(\nu) \begin{bmatrix} a\\ b \end{bmatrix} = 0,
\]
where
\begin{equation}\label{M_a_b_equation_odd}
\mathfrak{M}(\nu) = \begin{bmatrix}
\{(\widetilde{\mathcal{Q}}_0 + \widetilde{\mathcal{Q}}_1) \mathcal{B}\} & \{(\widetilde{\mathcal{Q}}_0 - \widetilde{\mathcal{Q}}_1) \mathcal{B}\} \\
\{G\} & \{G\} \\
\{G\} & -\{G\} \\
\{\mathfrak{Cos}(\nu)\} & i\{\mathfrak{Sin}(\nu)\} \\
\{\mathfrak{Cos}(\nu)\} & -i\{\mathfrak{Sin}(\nu)\}
\end{bmatrix}.
\end{equation}
Taking the sum and difference of $a$ and $b$, we obtain
\[
\{\mathcal{M}(\nu)\} \begin{bmatrix}
a+b \\ a-b
\end{bmatrix} = 0,
\]
where
\[
\mathcal{M}(\nu) = \begin{bmatrix}
\widetilde{\mathcal{Q}}_0 \mathcal{B} & \widetilde{\mathcal{Q}}_1 \mathcal{B} \\
G & 0 \\
0 & G \\
e^{i\gamma_0(\nu)} \mathcal{J}_+ & e^{-i\gamma_0(\nu)} \mathcal{J}_- \\
e^{-i\gamma_0(\nu)} \mathcal{J}_- & e^{i\gamma_0(\nu)} \mathcal{J}_+
\end{bmatrix} 
\in M^{4\ell\times 4\ell}.
\]
Notice that
\begin{equation}\label{det_M_approx}
\det\mathfrak{M}(\nu) = \det \mathcal{M}(\nu) + O(\nu^{-1}), \quad \nu\to +\infty.
\end{equation}
Moreover, from the estimates derived in the previous subsection it follows that $O(\nu^{-1})$ is uniform in $\alpha\in[\alpha_0,1)$ for any $\alpha_0\in(0,1)$.

According to Theorem~\ref{thm1} and Remark~\ref{remark_system_determinant} the solutions of 
\begin{equation}\label{eq:mathfrak_M_zero}
    \det\mathfrak{M}(\nu) = 0
\end{equation} 
correspond to the eigenvalues of the original problem \eqref{main_eq}, \eqref{boundary_conditions}. As stated in Remark~\ref{remark_system_determinant}, this determinant is an entire function of $\nu$.
A standard argument based on the Rouch\'{e} theorem shows that the roots of 
\begin{equation}\label{eq:det_M_approx_zero}
\det \mathcal{M}(\nu) = 0
\end{equation}
are approximations of the solutions of \eqref{eq:mathfrak_M_zero} for large $\nu$. 
\subsubsection{Separated and almost separated boundary conditions. Preliminary asymptotics}
\label{sec:separated_boundary_conditions_asymp}
In the case of separated and almost separated boundary conditions 
we can assume without loss of generality that
\begin{equation}\label{Q_separated_assumption}
\widetilde{\mathcal{Q}}_0 = \begin{bmatrix}
B_0 \\
0
\end{bmatrix}, \quad \widetilde{\mathcal{Q}}_1 = \begin{bmatrix}
0 \\
B_1
\end{bmatrix},
\end{equation}
where $B_{0,1} \in M^{\ell\times 2\ell}$ are defined as follows:
\begin{equation}\label{eq:B0_def}
B_0 = \{b^{(0)}_{jk}\}_{j = 1,\ldots,\ell}^{k=1,\ldots,2\ell},\quad b^{(0)}_{jk} = \begin{cases}
1, &k = 2\ell - d_{j-1}, \\
0, &\text{otherwise},
\end{cases} 
\end{equation}
\[
B_1 = \{b^{(1)}_{jk}\}_{j = 1,\ldots,\ell}^{k=1,\ldots,2\ell},\quad b^{(1)}_{jk} = \begin{cases}
1, &k = 2\ell - d_{j+\ell-1}, \\
0, &\text{otherwise}.
\end{cases} 
\]

\begin{lemma}\label{lemma_odd_determinant_sum}
For the (almost) separated boundary conditions we have
\[
\det \mathcal{M}(\nu) = e^{2i\gamma_0(\nu)} \det \begin{bmatrix}
\widetilde{\mathcal{Q}}_0 \mathcal{B} & \widetilde{\mathcal{Q}}_1 \mathcal{B} \\
G_+ & 0 \\
0 & G_+ \\
\end{bmatrix} - e^{-2i\gamma_0(\nu)} \det \begin{bmatrix}
\widetilde{\mathcal{Q}}_0 \mathcal{B} & \widetilde{\mathcal{Q}}_1 \mathcal{B} \\
G_- & 0 \\
0 & G_- \\
\end{bmatrix},
\]
where
\begin{equation}\label{eq:G_pm_def}
G_\pm= \begin{bmatrix}
G \\ \mathcal{J}_\pm
\end{bmatrix}.
\end{equation}
\end{lemma}
\begin{proof}
Due to the linear properties of the determinant, we have
\begin{align*}
\det \mathcal{M}(\nu) = e^{2i\gamma_0(\nu)} \det \begin{bmatrix}
\widetilde{\mathcal{Q}}_0 \mathcal{B} & \widetilde{\mathcal{Q}}_1 \mathcal{B} \\
G & 0 \\
0 & G \\
\mathcal{J}_+ & 0 \\
0 & \mathcal{J}_+
\end{bmatrix} + e^{-2i\gamma_0(\nu)} \det \begin{bmatrix}
\widetilde{\mathcal{Q}}_0 \mathcal{B} & \widetilde{\mathcal{Q}}_1 \mathcal{B} \\
G & 0 \\
0 & G \\
0 & \mathcal{J}_- \\
\mathcal{J}_- & 0
\end{bmatrix} \\
{} + \det \begin{bmatrix}
\widetilde{\mathcal{Q}}_0 \mathcal{B} & \widetilde{\mathcal{Q}}_1 \mathcal{B} \\
G & 0 \\
0 & G \\
\mathcal{J}_+ & 0 \\
\mathcal{J}_- & 0
\end{bmatrix} + \det \begin{bmatrix}
\widetilde{\mathcal{Q}}_0 \mathcal{B} & \widetilde{\mathcal{Q}}_1 \mathcal{B} \\
G & 0 \\
0 & G \\
0 & \mathcal{J}_- \\
0 & \mathcal{J}_+
\end{bmatrix}.
\end{align*}
Note that due to \eqref{Q_separated_assumption} matrices $\widetilde{\mathcal{Q}}_0$ and $\widetilde{\mathcal{Q}}_1$ have $\ell$ zero rows.
Therefore, there are $2\ell+1$ zero rows in the matrices
\[
\begin{bmatrix}
\widetilde{\mathcal{Q}}_1 \mathcal{B} \\
0 \\
G \\
0 \\
0
\end{bmatrix} \text{ and } \begin{bmatrix}
\widetilde{\mathcal{Q}}_0 \mathcal{B} \\
G \\
0 \\
0 \\
0
\end{bmatrix},
\]
and thus the last two determinants are zero. All that is left is to shuffle some rows in the first two determinants and the statement of the lemma follows.
\end{proof}

\begin{lemma}\label{main_lemma_odd}
For the (almost) separated boundary conditions we have
\[
\det \begin{bmatrix}
\widetilde{\mathcal{Q}}_0 \mathcal{B} & \widetilde{\mathcal{Q}}_1 \mathcal{B} \\
G_\pm& 0 \\
0 & G_\pm\\
\end{bmatrix} = \Big(V(\mathfrak{S}_\pm)\Big)^2 e^{\pm i \kappa \varphi} \mathcal{D},
\]
where $\mathcal{D} = \mathcal D(\alpha)$ is a real number that also depends on $\ell$ and the boundary conditions, $\kappa = \varkappa - \ell(\ell - 1)$, $\varkappa$ is given in \eqref{eq:kappa_def}, $\varphi$ is defined in \eqref{eq:varphi_def},
\[
\mathfrak{S}_\pm= (\mathcal{S}_1, \ldots, \mathcal{S}_{\mathfrak n}, \overline{\mathcal{S}}_1, \ldots, \overline{\mathcal{S}}_{\mathfrak n},\pm i), \quad \mathfrak n=\dfrac{\ell-1}{2},
\] 
and $V$ is the Vandermonde determinant of order $\ell$:
\[
V(x_1, \ldots, x_{\ell}) = \prod\limits_{1 \leq j < k \leq \ell} (x_j - x_k).
\]
\end{lemma}
\begin{proof}
We prove this lemma for $G_+$, the proof for $G_-$ is identical. For simplicity denote in this lemma $\mathfrak{S}_+ = (x_1, \ldots, x_{\ell})$. Note first that $G_+$ is a rectangular matrix with Vandermonde structure (see \eqref{eq:G_def}, \eqref{eq:J_def} and \eqref{eq:G_pm_def}).  
We apply the transformations  standard for the Vandermonde determinants. Those transformations repeat the following steps for $j = 1, \ldots, \ell$ in order:
\begin{enumerate}
    \item Multiply the matrix from the right by
    \[
    \widetilde{R}_j = \begin{bmatrix}
    R_j & 0 \\
    0 & R_j
    \end{bmatrix}, \quad 
    R_j = \begin{pmatrix}
    1 & -x_j & 0 & \ldots & 0 \\
    0 & 1 & -x_j & \ldots & 0 \\
    \vdots & \vdots & \ddots & \ddots & \vdots \\
    0 & 0 & 0 & 1 & -x_j \\
    0 & 0 & 0 & 0 & 1 
    \end{pmatrix} \in M^{2\ell \times 2\ell}.
    \]
    As a result, the row corresponding to $x_j$ in both $G_+$ blocks now contains $1$ in the $j$-th entry and zeroes in all entries after that.
        \item For each $k = j+1, \ldots, \ell$ the row corresponding to $x_k$ could now be divided by $x_k - x_j$. These multipliers, when gathered outside the determinant, will give us the Vandermonde determinant twice (once for each block $G_+$). \end{enumerate}
As a result of these transformations we obtain the following relation:
\begin{equation*}
\det \begin{bmatrix}
\widetilde{\mathcal{Q}}_0 \mathcal{B} & \widetilde{\mathcal{Q}}_1 \mathcal{B} \\
G_+ & 0 \\
0 & G_+ \\
\end{bmatrix} = \Big(V(\mathfrak{S}_\pm)\Big)^2 
\det \begin{bmatrix}
\widetilde{\mathcal{Q}}_0 \mathcal{B} \mathcal{R} & \widetilde{\mathcal{Q}}_1 \mathcal{B} \mathcal{R} \\
\begin{array}{cc}
\mymathbb{L}_\ell & \mymathbb{0}_\ell
\end{array}
 & \begin{array}{cc}
\mymathbb{0}_\ell & \mymathbb{0}_\ell
\end{array} \\
\begin{array}{cc}
\mymathbb{0}_\ell & \mymathbb{0}_\ell
\end{array} & \begin{array}{cc}
\mymathbb{L}_\ell & \mymathbb{0}_\ell
\end{array} \\
\end{bmatrix},
\end{equation*}
where $\mymathbb{L}_\ell \in M^{\ell\times\ell}$ is a unit lower triangular matrix, $\mymathbb{0}_\ell \in M^{\ell\times\ell}$ is the zero matrix, and $\mathcal{R}$ is the product of all $R_j$:
\[
\mathcal{R} = R_1R_2\ldots R_\ell.
\]
It is easy to derive by induction that $\mathcal{R}$ is an upper-triangular Toeplitz matrix:
\[
\mathcal{R} = \begin{pmatrix}
\sigma_0 & -\sigma_1 & \sigma_2 & -\sigma_3 & \ldots & -\sigma_\ell & 0 & \ldots & 0 \\
0 & \sigma_0 & -\sigma_1 & \sigma_2 & \ldots & \sigma_{\ell-1} & -\sigma_\ell & \ldots & 0 \\
\vdots & \vdots & \vdots & \vdots & \vdots & \vdots & \vdots & \vdots & \vdots \\
0 & 0 &  0 & 0 & 0 & 0 & 0 & 0 & \sigma_0 
\end{pmatrix},
\]
where $\sigma_j = \sigma_j(x_1, \ldots, x_\ell)$ are the elementary symmetric polynomials of $x_1, \ldots, x_\ell$ of the degree $j$, i.e.
\begin{align*}
\sigma_0 &= 1, \\
\sigma_1 &= \sum\limits_{1 \leq j \leq \ell} x_j, \\
\sigma_2 &= \sum\limits_{1 \leq j < k \leq \ell} x_j x_k, \\
\sigma_3 &= \sum\limits_{1 \leq j < k < r \leq \ell} x_j x_k x_r, \\
&\ldots \\
\sigma_\ell &= \prod\limits_{1 \leq j \leq \ell} x_j.
\end{align*}
For convenience we denote $\sigma_j = 0$ for $j > \ell$. Thus, $\mathcal{B} \mathcal{R}$ is also a upper-triangular Toeplitz matrix:
\begin{equation}\label{BR_def}
\mathcal{B} \mathcal{R} = \begin{pmatrix}
H_0 & H_1 & H_2 & \ldots & H_{2\ell-1} \\
0 & H_0 & H_1 & \ldots & H_{2\ell-2} \\
\vdots & \vdots & \vdots & \vdots & \vdots \\
0 & 0 &  0 & 0 & H_0 
\end{pmatrix},
\end{equation}
where 
\begin{equation}\label{eq:H_n_convolution}
H_n = \sum_{m=0}^{n} (-1)^{n-m} \beta_{m} \sigma_{n-m}.
\end{equation}
For convenience we denote $H_n = 0$ for $n < 0$. These convolutions have the following property, which we will prove in Appendix \ref{app_A}:
\begin{lemma}\label{lemma_H_k}
For $n = 0, \ldots, 2\ell-1$ we have
\begin{equation}\label{eq:lemma3_main_eq}
H_n =  e^{in\varphi} E_n \equiv e^{in\varphi} \cdot (-1)^n \prod\limits_{m=0}^{n-1} \dfrac{\cos(m\varphi)}{\sin ((m+1)\varphi)},
\end{equation}
(recall that $\varphi$ is defined in \eqref{eq:varphi_def}).
\end{lemma}

Note that up to this point in the proof of Lemma~\ref{main_lemma_odd} we did not use the assumption that
the boundary conditions \eqref{boundary_conditions} are (almost) separated. 
Now, taking the separation into account, we use \eqref{Q_separated_assumption} and derive
\begin{align*}
\det \begin{bmatrix}
\widetilde{\mathcal{Q}}_0 \mathcal{B} \mathcal{R} & \widetilde{\mathcal{Q}}_1 \mathcal{B} \mathcal{R} \\
\begin{array}{cc}
\mymathbb{L}_\ell & \mymathbb{0}_\ell
\end{array}
 & \begin{array}{cc}
\mymathbb{0}_\ell & \mymathbb{0}_\ell
\end{array} \\
\begin{array}{cc}
\mymathbb{0}_\ell & \mymathbb{0}_\ell
\end{array} & \begin{array}{cc}
\mymathbb{L}_\ell & \mymathbb{0}_\ell
\end{array} \\
\end{bmatrix}
 &=
\det \begin{bmatrix}
B_0 \mathcal{B} \mathcal{R} & \begin{array}{cc}
\mymathbb{0}_\ell & \mymathbb{0}_\ell
\end{array} \\
\begin{array}{cc}
\mymathbb{0}_\ell & \mymathbb{0}_\ell
\end{array} & B_1 \mathcal{B} \mathcal{R} \\
\begin{array}{cc}
\mymathbb{1}_\ell & \mymathbb{0}_\ell
\end{array}
 & \begin{array}{cc}
\mymathbb{0}_\ell & \mymathbb{0}_\ell
\end{array} \\
\begin{array}{cc}
\mymathbb{0}_\ell & \mymathbb{0}_\ell
\end{array} & \begin{array}{cc}
\mymathbb{1}_\ell & \mymathbb{0}_\ell
\end{array} \\
\end{bmatrix}   \\
{} = - \det \begin{bmatrix}
B_0 \mathcal{B} \mathcal{R} & \begin{array}{cc}
\mymathbb{0}_\ell & \mymathbb{0}_\ell
\end{array} \\
\begin{array}{cc}
\mymathbb{1}_\ell & \mymathbb{0}_\ell
\end{array}
 & \begin{array}{cc}
\mymathbb{0}_\ell & \mymathbb{0}_\ell
\end{array} \\
\begin{array}{cc}
\mymathbb{0}_\ell & \mymathbb{0}_\ell
\end{array} & B_1 \mathcal{B} \mathcal{R} \\
\begin{array}{cc}
\mymathbb{0}_\ell & \mymathbb{0}_\ell
\end{array} & \begin{array}{cc}
\mymathbb{1}_\ell & \mymathbb{0}_\ell
\end{array} \\
\end{bmatrix} &=
- \det \begin{bmatrix}
B_0 \mathcal{B} \mathcal{R} \\
\begin{array}{cc}
\mymathbb{1}_\ell & \mymathbb{0}_\ell
\end{array}
\end{bmatrix} \cdot 
\det \begin{bmatrix}
B_1 \mathcal{B} \mathcal{R} \\
\begin{array}{cc}
\mymathbb{1}_\ell & \mymathbb{0}_\ell
\end{array}
\end{bmatrix} \\
{} &= -
\det \left( 
B_0 \mathcal{B}\mathcal{R} \begin{bmatrix}
\mymathbb{0}_\ell \\
\mymathbb{1}_\ell
\end{bmatrix}
\right)
\cdot
\det \left( 
B_1 \mathcal{B}\mathcal{R} \begin{bmatrix}
\mymathbb{0}_\ell \\
\mymathbb{1}_\ell
\end{bmatrix}
\right),
\end{align*}
where $\mymathbb{1}_\ell \in M^{\ell\times\ell}$ is the identity matrix. It is easy to see from \eqref{eq:B0_def} and \eqref{BR_def} that
\[
B_0 \mathcal{B}\mathcal{R} \begin{bmatrix}
\mymathbb{0}_\ell \\
\mymathbb{1}_\ell
\end{bmatrix} = \begin{pmatrix}
H_{d_0-\ell+1} & H_{d_0-\ell+2} & \ldots & H_{d_0} \\
H_{d_1-\ell+1} & H_{d_1-\ell+2} & \ldots & H_{d_1} \\
\vdots & \vdots & \vdots & \vdots \\
H_{d_{\ell-1}-\ell+1} & H_{d_{\ell-1}-\ell+2} & \ldots & H_{d_{\ell-1}} \\
\end{pmatrix}.
\]
Thus, when calculating the determinant by the Leibniz formula, we notice that due to Lemma \ref{lemma_H_k} each product in the sum has the same complex argument. Calculating the argument of the product of the diagonal elements yields
\[
\det \left( 
B_0 \mathcal{B}\mathcal{R} \begin{bmatrix}
\mymathbb{0}_\ell \\
\mymathbb{1}_\ell
\end{bmatrix}
\right) = e^{i \kappa_0\varphi} \mathcal{D}_0,
\]
where
\[
\kappa_0 = \sum\limits_{j=0}^{\ell-1} \big( d_j - \ell + 1 + j \big) = \sum\limits_{j=0}^{\ell-1} d_j - \dfrac{\ell(\ell - 1)}{2},
\]
\begin{equation}\label{tilde_BR_definition}
\mathcal{D}_0 = \det \begin{pmatrix}
E_{d_0-\ell+1} & E_{d_0-\ell+2} & \ldots & E_{d_0} \\
E_{d_1-\ell+1} & E_{d_1-\ell+2} & \ldots & E_{d_1} \\
\vdots & \vdots & \vdots & \vdots \\
E_{d_{\ell-1}-\ell+1} & E_{d_{\ell-1}-\ell+2} & \ldots & E_{d_{\ell-1}} \\
\end{pmatrix}.
\end{equation}
Similarly, we obtain
\[
\det \left( 
B_1 \mathcal{B}\mathcal{R} \begin{bmatrix}
\mymathbb{0}_\ell \\
\mymathbb{1}_\ell
\end{bmatrix}
\right) = e^{i \kappa_1\varphi} \mathcal{D}_1,
\]
where
\[
\kappa_1 = \sum\limits_{j=\ell}^{2\ell-1} d_j - \dfrac{\ell(\ell - 1)}{2}, \quad
\mathcal{D}_1 = \det \begin{pmatrix}
E_{d_\ell-\ell+1} & \ldots & E_{d_\ell} \\
\vdots  & \ddots & \vdots \\
E_{d_{2\ell-1}-\ell+1} & \ldots & E_{d_{2\ell-1}} \\
\end{pmatrix}
\]
Clearly, from \eqref{eq:kappa_def} we have $\kappa = \kappa_0 + \kappa_1$. Moreover, due to Lemma~\ref{lemma_H_k} all $E_j$ are real, therefore $\mathcal D_0$ and $\mathcal D_1$ are real as well. The statement of the lemma follows for $\mathcal{D} = - \mathcal{D}_0 \mathcal{D}_1$.
\end{proof}

\begin{lemma}\label{lemma_odd_D_nonzero}
The function $\mathcal D(\alpha)$ from Lemma \ref{main_lemma_odd} cannot have zeroes in $[0,1]$.
\end{lemma}
\begin{proof}
Recall that
\[
E_n = (-1)^n \prod\limits_{m=0}^{n-1} \dfrac{\cos(m\varphi)}{\sin ((m+1)\varphi)}.
\]
So for $j = 0,\ldots,\ell-1$ and $k=1,\ldots,\ell$ we can write
\[
E_{d_j-\ell+k} = (-1)^{d_j-\ell+k}\,\dfrac{\prod\limits_{m=1}^{d_j-\ell}\cos(m\varphi)}{\prod\limits_{m=1}^{d_j}\sin (m\varphi)} \cdot \widecheck{E}_{jk}, 
\]
where 
\[
\widecheck{E}_{jk} = \prod\limits_{m=1}^{k-1}\cos((d_j-\ell+m)\varphi)\prod\limits_{m=k}^{\ell-1}\sin((d_j-\ell+m+1)\varphi),
\]
and therefore
\begin{equation*}
\mathcal{D}_0 = (-1)^{\kappa_0}\prod\limits_{j=0}^{\ell-1} \dfrac{\prod\limits_{m=1}^{d_j-\ell}\cos(m\varphi)}{\prod\limits_{m=1}^{d_j}\sin (m\varphi)} \cdot \det \{
\widecheck{E}_{jk}
\}.
\end{equation*}

We express trigonometric functions as
\begin{align*}
\cos((d_j-\ell+m)\varphi) &= \dfrac{1}{2}\Big(e^{i(d_j-\ell+m)\varphi}+e^{-i(d_j-\ell+m)\varphi}\Big) \\
{} &= \dfrac{1}{2}e^{-i(d_j-\ell)\varphi}e^{im\varphi} \Big(e^{2i(d_j-\ell)\varphi}+e^{-2im\varphi}\Big),
\end{align*}
and similarly
\begin{equation*}
\sin((d_j-\ell+m+1)\varphi) = \dfrac{1}{2i}e^{-i(d_j-\ell)\varphi}e^{i(m+1)\varphi} \Big(e^{2i(d_j-\ell)\varphi}-e^{-2i(m+1)\varphi}\Big).
\end{equation*}
If we denote
\begin{equation*}
X_j = e^{2i(d_j-\ell)\varphi}, \quad A_m = -e^{-2im\varphi}, \quad B_m = e^{-2i(m-1)\varphi},
\end{equation*}
we can rewrite
\[
\widecheck{E}_{jk} = 2^{-\ell+1}i^{k-\ell} e^{i\varphi((\ell+1)\ell/2-k-(\ell-1)(d_j-\ell))}\breve{E}_{jk},\]
where
\[
\breve{E}_{jk} = (X_j + A_\ell)(X_j + A_{\ell-1})\ldots(X_j + A_{k+1})(X_j + B_k)(X_j + B_{k-1})\ldots(X_j+B_2).
\]
Therefore,
\begin{equation*}
\det \{
\widecheck{E}_{jk}
\} = 2^{-\ell(\ell-1)} i^{-\ell(\ell-1)/2} e^{i\varphi\widetilde\kappa_0} \det \{
\breve{E}_{jk}
\},
\end{equation*}
where $\widetilde{\kappa}_0 = -(\ell-1)\kappa_0 + \ell^3 - \ell$.

Apply Lemma 3 from \cite{Krat90} (see also the overview \cite{Krat01}) and we arrive at
\begin{multline*}
\det \{
\breve{E}_{jk}
\} = \prod\limits_{0\leqslant n<m< \ell} \Big(e^{2i(d_n-\ell)\varphi} - e^{2i(d_m-\ell)\varphi}\Big) \prod\limits_{2\leqslant n\leqslant m \leqslant \ell} \Big(e^{-2i(n-1)\varphi} + e^{-2im\varphi}\Big) \\
{} = 2^{\ell(\ell-1)} i^{\ell(\ell-1)/2} e^{-i\varphi\widetilde\kappa_0} \prod\limits_{0\leqslant n<m< \ell} \sin((d_n-d_m)\varphi) \prod\limits_{2\leqslant n\leqslant m \leqslant \ell} \cos((m-n+1)\varphi).
\end{multline*}
Combining all previous steps we arrive at
\begin{equation*}\mathcal{D}_0 = (-1)^{\kappa_0} \prod\limits_{j=0}^{\ell-1} \dfrac{\prod\limits_{m=1}^{d_j-\ell}\cos(m\varphi)}{\prod\limits_{m=1}^{d_j}\sin (m\varphi)} \prod\limits_{0\leqslant n<m< \ell}\!\!\!\! \sin((d_n-d_m)\varphi) \prod\limits_{2\leqslant n\leqslant m \leqslant \ell} \!\!\!\!\cos((m-n+1)\varphi).
\end{equation*}
Due to \eqref{eq:varphi_def}, the assumption $\alpha\in[0,1]$ implies $\varphi\in\Big[\frac{\pi}{2\ell+1}, \frac{\pi}{2\ell}\Big]$. Therefore, 
\begin{align*}
\sin(m\varphi)&\neq 0  \quad\text{ for any } m=1,\ldots,2\ell-1, \\
\cos(m\varphi)&\neq 0 \quad\text{ for any } m=1, \ldots,\ell-1.
\end{align*}
Thus $\mathcal D_0\neq 0$. Similarly, $\mathcal D_1\neq 0$, and the lemma is proven.
\end{proof}

\begin{theorem}\label{thm:main}
Let $\alpha<1$ and $\ell\notdivisible 2$. Then the eigenvalues of the problem \eqref{main_eq_below_1} supplemented by (almost) separated
boundary conditions have the following asymptotics as $m\to\infty$:
\[
\lambda_{m+k_\alpha} = \sin \frac{\pi\alpha}{2}\, \Gamma(3-\alpha) \left( \pi m - \dfrac{1-\alpha}{4}\pi - \dfrac{\varkappa - \ell(\ell-1)}{2\ell+1-\alpha}\pi + m^{-1}r_m(\alpha) \right)^{\alpha - 2\ell - 1}
\]
for some $k_\alpha\in\mathbb{Z}$, where $\varkappa$ is given by \eqref{eq:kappa_def} and $r_m(\alpha)$ are uniformly bounded in $m$ and $\alpha\in[\alpha_0, 1]$ for any $\alpha_0\in(0,1)$.
\end{theorem}
\begin{proof}
From Lemmata \ref{lemma_odd_determinant_sum}--\ref{main_lemma_odd} it follows that 
\[
\det \mathcal{M}(\nu) = \mathcal{D} \cdot\left(e^{2i\gamma_0(\nu)} \Big(V(\mathfrak{S}_+)\Big)^2 e^{ i \kappa \varphi} - e^{-2i\gamma_0(\nu)} \Big(V(\mathfrak{S}_-)\Big)^2 e^{- i \kappa \varphi} \right),
\]
where $\kappa = \varkappa - \ell(\ell - 1)$, $\varphi$ and $\gamma_0$ are defined in \eqref{eq:varphi_def} and \eqref{gamma_j_definition} respectively. Therefore, due to Lemma~\ref{lemma_odd_D_nonzero}, the roots $\widetilde{\nu}$ of the equation
\[
e^{4i\gamma_0(\widetilde{\nu})} = \left(\dfrac{V(\mathfrak{S}_-)}{V(\mathfrak{S}_+)}\right)^2 e^{-2i(\varkappa-\ell(\ell-1))\varphi}
\]
are the solutions of \eqref{eq:det_M_approx_zero}. Note that 
\begin{align*}
\dfrac{V(\mathfrak{S}_-)}{V(\mathfrak{S}_+)} = &\,\dfrac{\prod\limits_{j=1}^{\mathfrak n} (\mathcal{S}_{j} + i) \cdot \prod\limits_{j=1}^{\mathfrak n} (\overline{\mathcal{S}}_{j} + i)}{\prod\limits_{j=1}^{\mathfrak n} (\mathcal{S}_{j} - i) \cdot \prod\limits_{j=1}^{\mathfrak n} (\overline{\mathcal{S}}_{j} - i)} \\
= &\, \dfrac{\prod\limits_{j=1}^{\mathfrak n} (1 + i \mathcal{S}_{j} + i \overline{\mathcal{S}}_{j} - 1)}{\prod\limits_{j=1}^{\mathfrak n} (1 - i \mathcal{S}_{j} - i \overline{\mathcal{S}}_{j} - 1)} = (-1)^{\mathfrak n},
\end{align*}
where $\mathfrak n = \frac{\ell-1}{2}$. Thus, we have
$
2\gamma_0(\widetilde{\nu}) = -(\varkappa-\ell(\ell-1))\varphi + \pi m $
for some $m\in\mathbb{Z}$. 
Recall that (see \eqref{X0_def}, \eqref{theta_0_plus} and Lemma~\ref{arg_X_c} in Appendix~\ref{app_X_c})
\begin{equation}\label{eq:2gamma0_equals}
2\gamma_0(\widetilde{\nu}) = \widetilde{\nu} + 2 \arg (X_0(i)) = \widetilde{\nu} + \dfrac{\theta_0(0+)}{2} = \widetilde{\nu} + \dfrac{1-\alpha}{4}\pi.
\end{equation}
Therefore, the equation \eqref{eq:det_M_approx_zero} has simple roots
\begin{equation}\label{tilde_nu_def}
\widetilde{\nu}_m(\alpha) = \pi m - \dfrac{1-\alpha}{4}\pi - \dfrac{\varkappa-\ell(\ell-1)}{2\ell+1-\alpha}\pi, \quad m\in\mathbb{Z}. 
\end{equation}
By the Rouch\'{e} theorem all roots $\nu = \nu_j(\alpha)$ of the equation \eqref{eq:mathfrak_M_zero} with sufficiently large absolute values are simple and belong to $O(m^{-1})$ neighborhoods of $\widetilde{\nu}_m$ (one root in each neighborhood) and the $O(m^{-1})$ are uniform in $\alpha\in[\alpha_0, 1)$. Since only $\nu\in\mathbb{R}_+$ are of interest, this gives us
\begin{equation}\label{nu_m_k_alpha_asymp}
\nu_{m+k_\alpha}(\alpha) = \pi m - \dfrac{1-\alpha}{4}\pi - \dfrac{\varkappa-\ell(\ell-1)}{2\ell+1-\alpha}\pi + m^{-1}r_m(\alpha), \quad m\to+\infty \end{equation}
for some $k_\alpha\in\mathbb{Z}$.

For $\alpha<1$, the preceding estimates give
$|r_m(\alpha)|\leqslant R(\alpha_0)$ for all sufficiently large $m$,
uniformly in $\alpha\in[\alpha_0,1)$.

At $\alpha=1$ we have $\mathbb K_1=I$, and hence
\eqref{main_eq}--\eqref{boundary_conditions} reduces to the classical differential eigenproblem
\[
(-1)^\ell\psi^{(2\ell)}=\lambda^{-1}\psi
\]
with the same boundary conditions. Furthermore, when $\alpha=1$, the relation \eqref{nu} becomes $\lambda=\nu^{-2\ell}$. Therefore, the classical two-term
asymptotics for ordinary differential operators
(see \cite[Ch.~II, \S~4]{Naimark} and
\cite[Theorem~7.1]{NazNik}) yields \eqref{nu_m_k_alpha_asymp} also at
$\alpha=1$, with a suitable $k_1\in\mathbb Z$ and a bounded sequence
$r_m(1)$.

Enlarging $R(\alpha_0)$ if necessary, we may assume that
$|r_m(\alpha)|\leqslant R(\alpha_0)$ for all sufficiently large $m$
and all $\alpha\in[\alpha_0,1]$.

From \eqref{nu} we have
\begin{equation}\label{lambda_nu_translation}
\lambda_{m+k_\alpha} = \dfrac{(1-\alpha/2)(1-\alpha) \pi}{\Gamma(\alpha) \cos\frac{\pi}{2}\alpha} \, \nu_{m+k_\alpha}^{\alpha-2\ell-1}.
\end{equation}
Using the basic properties of the Gamma function, we transform the coefficient and arrive at the statement of the theorem.
\end{proof}

\subsubsection{Separated and almost separated boundary conditions. Shift alignment}

The uncertainty of the shift $k_\alpha$ can be eliminated using continuity of the spectrum with respect to the parameter $\alpha$ and the exact asymptotics corresponding to $\alpha=1$ (see \cite[Theorem 7.1]{NazNik}).

\begin{theorem}\label{thm_k_alpha_constant}
In the statement of Theorem~\ref{thm:main}, $k_\alpha \equiv k_1$ for all $\alpha\in(0,1]$.
\end{theorem}

The statement of this theorem follows from two auxiliary Lemmata.

\begin{lemma}\label{lemma_k_alpha_lower_bound}
Fix $\alpha_0\in(0,1)$. For each $k\in\mathbb{Z}$ there exists a radius $\rho(k) > 0$ (depending on $\alpha_0$), such that if $k_\alpha = k$, then $k_{\alpha'} \geqslant k_\alpha$ for all $\alpha, \alpha' \in[\alpha_0, 1]$ such that $|\alpha'-\alpha|<\rho(k)$.
\end{lemma}
\begin{proof}
 Suppose $\alpha, \alpha'\in[\alpha_0,1]$ are such that $k_{\alpha'} \leqslant k_\alpha$. We use \eqref{nu_m_k_alpha_asymp} to write
\begin{multline*}
\nu_{m+k_\alpha}(\alpha) - \nu_{m+k_\alpha}(\alpha') = \widetilde{\nu}_m(\alpha) - \widetilde{\nu}_m(\alpha') + \pi(k_{\alpha'}-k_\alpha) \\
{} + m^{-1}r_m(\alpha)-(m+k_\alpha-k_{\alpha'})^{-1}r_{m+k_\alpha-k_{\alpha'}}(\alpha').
\end{multline*}
We can estimate
\[
\pi |k_\alpha-k_{\alpha'}| \leqslant |\nu_{m+k_\alpha}(\alpha) - \nu_{m+k_\alpha}(\alpha')| + |\widetilde{\nu}_m(\alpha) - \widetilde{\nu}_m(\alpha')| + 2 R(\alpha_0) m^{-1},
\]
where $R(\alpha_0)$ is the upper bound of $r_m(\alpha)$ for all $m\in\mathbb{N}$, $\alpha\in[\alpha_0,1]$.

The last term on the right-hand side can be made smaller than any $\varepsilon > 0$ uniformly over
$\alpha, \alpha'\in[\alpha_0,1]$ by choosing $m$ large enough. By the formula \eqref{tilde_nu_def} the second term does not actually depend on $m$ and can be made smaller than $\varepsilon$ by choosing $\alpha'$ close enough to $\alpha$.
By Theorem 1.14 in \cite{Kato} (see also Theorem 3 in \cite{Rabin}), $\nu_{m+k_\alpha}(\alpha)$ is continuous for any fixed value of $m+k_\alpha$. Therefore it is uniformly continuous on $[\alpha_0,1]$, and the first term on the right-hand side is smaller than $\varepsilon$ for all $|\alpha-\alpha'| < \delta$ for some $\delta>0$ (independent of $\alpha$).

Therefore, fixing $\varepsilon < \pi/3$, we can find a radius $\rho(k_\alpha)$ depending only on the value $k_\alpha$ (and not on $\alpha$ itself) such that 
if $|\alpha'-\alpha| < \rho(k_\alpha)$ and $k_{\alpha'} \leqslant k_\alpha$, then $\pi|k_\alpha-k_{\alpha'}| \leqslant 3\varepsilon$, therefore $k_{\alpha'} = k_\alpha$.
\end{proof}

\begin{lemma}\label{lemma_constant_function}
Let $[a,b]$ be a segment in $\mathbb{R}$, and consider a function $f:[a,b]\to\mathbb{Z}$. Suppose that for every $k\in\mathbb{Z}$ there exists $\rho(k)>0$, such that $f(y) \geqslant f(x)$ for all $|y-x|<\rho(f(x))$. Then the function $f$ is constant on $[a,b]$.
\end{lemma}
\begin{proof}
Consider the level sets $\mathfrak E_k = \{x\in[a,b]: f(x)=k\}$. We claim that they are closed sets. Indeed, if a point $x_0$ is the limit of $x_j\in \mathfrak E_k$ as $j\to\infty$, then for sufficiently large $j$, we have $|x_j - x_0| < \min(\rho(f(x_0)), \rho(k))$. Therefore, we have both $f(x_0)\leqslant f(x_j)$ and $f(x_j) \leqslant f(x_0)$. Thus, we conclude that $f(x_0)  = f(x_j) = k$ and $x_0 \in \mathfrak E_k$.

We can present $[a,b]$ as a disjoint union of these level sets:
\[
[a,b] = \bigcup_{k\in\mathbb{Z}} \mathfrak E_k.
\]
It is well known that a segment cannot be a union of a countable number of disjoint closed sets, if more than one of them is not empty. This can be viewed as a special case of the Baire category theorem, but a simple straightforward proof also exists (see e.g. the textbook \cite{Dyachenko2005}). Therefore, only one level set is non-empty, and the function is constant.
\end{proof}

\begin{proof}[Proof of Theorem~\ref{thm_k_alpha_constant}]
Due to Lemma~\ref{lemma_k_alpha_lower_bound} we see that $k_\alpha$ as a function of $\alpha$ satisfies the statement of Lemma~\ref{lemma_constant_function}. Therefore, it is constant on the segment $[\alpha_0, 1]$ for any $\alpha_0\in(0,1)$, and thus on $(0,1]$.
\end{proof}

In the current case, from \cite[Theorem 7.1]{NazNik} we derive $k_1 = -\frac{\ell-1}{2}$, and therefore the statement of Theorem~\ref{thm:mainest} for $\alpha<1$ and $\ell\notdivisible 2$ follows from Theorems~\ref{thm:main} and \ref{thm_k_alpha_constant}.

\begin{remark}
\label{remark_about_nu_zero}
In the problem of $L_2$-small ball probabilities of Gaussian processes the problem \eqref{main_eq}--\eqref{integral_operator} can arise with merely non-negative differential operator, see examples in \cite{Naz20}. In this case zero roots arise in \eqref{eq:mathfrak_M_zero}. Since zero value $\nu_{m+k_\alpha}=0$ does not generate an eigenvalue by
the formula \eqref{lambda_nu_translation}, this forces an adjustment to the shift $k_\alpha$ by the number of zero roots.
\end{remark}

\subsection{$\ell$ is even}
\label{sec:linear_system_for_below_1_even}
Recall that due to \eqref{d_definition} in this case 
the orders of the polynomials $P_S$ and $P_D$ are no greater than $2\ell$. Note also that by 
\eqref{X0_def} in this case $X_0(z) = z^{-1}X_c(z)$. By \eqref{S_D_definition} we have
\[
\Phi_0(\nu z) = X_0(z) (S(z) + D(z)) \underset{z\to\infty}{\sim} \left( \sum_{k=0}^{2\ell-1} \beta_k z^{-k-1} \right) \cdot \left( \sum\limits_{k=0}^{2\ell} (a_k + b_k) z^k \right).
\]
Therefore, according to the definition of $\Phi_0$ (see \eqref{Phi_0_def}), $a_k$ and $b_k$ satisfy
\begin{equation}\label{a_b_even_eq1}
\sum_{r=1}^{2\ell-j} \beta_{r-1} (a_{r+j} + b_{r+j}) = \xi_\alpha \nu^j \psi^{(2\ell-1-j)}(0), \qquad j=0,1,\ldots,2\ell-1.
\end{equation}
Similarly, by \eqref{S_D_definition} we have
\[
\Phi_1(\nu z) = X_0(z) (S(z) - D(z)) \underset{z\to\infty}{\sim} \left( \sum_{k=0}^{2\ell-1} \beta_k z^{-k-1} \right) \cdot \left( \sum\limits_{k=0}^{2\ell} (a_k - b_k) z^k \right),
\]
and according to \eqref{Phi_1_def} $a_k$ and $b_k$ satisfy
\begin{equation}\label{a_b_even_eq2}
\sum_{r=1}^{2\ell-j} \beta_{r-1} (a_{r+j} - b_{r+j}) = -\xi_\alpha (-\nu)^j \psi^{(2\ell-1-j)}(1), \qquad j=0,1,\ldots,2\ell-1.
\end{equation}
We introduce the matrices
\begin{align*}
\mathcal{B}^* &= 
\begin{pmatrix}
0 & 1 & \beta_1 & \beta_2 & \ldots & \beta_{2\ell-1} \\
0 & 0 & 1 & \beta_1 & \ldots & \beta_{2\ell-2} \\
\vdots & \vdots & \vdots & \vdots & \vdots & \vdots \\
0 & 0 & \ldots & \ldots & \ldots & 1
\end{pmatrix} \in M^{2\ell \times (2\ell+1)}, \\
a^* &= (a_0, a_1, \ldots, a_{2\ell})^\top, \quad b^* = (b_0, b_1, \ldots, b_{2\ell})^\top.
\end{align*}
Similarly to \eqref{a_b_odd_matrix_eq1}, we can rewrite \eqref{a_b_even_eq1} and \eqref{a_b_even_eq2} as
\begin{equation}\label{a_b_even_matrix_eq1}
    \begin{cases}
    \mathcal{B}^* a^* + \mathcal{B}^* b^* = \xi_\alpha N \pmb{\psi}_0, \\
    \mathcal{B}^* a^* - \mathcal{B}^* b^* = \xi_\alpha N \pmb{\psi}_1,
    \end{cases}
\end{equation}
where $\pmb{\psi}_{0,1}$ and $N$ are defined in \eqref{Matrices_def_odd}.
\subsubsection{Boundary and algebraic conditions}
Similarly to subsection~\ref{sec:boundary_conditions_odd} we exclude asymptotically insignificant terms in the boundary conditions \eqref{boundary_conditions_matrix_form}, arriving at 
\begin{equation}\label{a_b_even_matrix_eq2}
\begin{bmatrix}
\{\widetilde{\mathcal{Q}}_0\} & \{\widetilde{\mathcal{Q}}_1\}
\end{bmatrix}
\begin{bmatrix}
\mathcal{B}^* & \mathcal{B}^* \\
\mathcal{B}^* & -\mathcal{B}^*
\end{bmatrix}
\begin{bmatrix}
a^* \\
b^*
\end{bmatrix} = 0.
\end{equation}

Now we consider the algebraic conditions. Note that since $\ell\divisible 2$, the zeroes $\mathcal{S}_k$ in \eqref{Lambda_zeroes}--\eqref{eq:varphi_def} are enumerated with $k=-\mathfrak n,\ldots, \mathfrak n$, where $\mathfrak n = \frac{\ell}{2}$.
Using the expansions \eqref{S_D_expansion_p_q}, relation \eqref{Phi_at_zeroes_theorem} could be rewritten as
\begin{equation}\label{S_k_equation_p_q_even}
\begin{split}
    &e^{\frac{\nu}{2}\mathcal{S}_k} X_0(\mathcal{S}_k) \left(\sum_{j=0}^{2\ell} a_j (-1)^j p_{j, \nu}( - \mathcal{S}_k) + \sum_{j=0}^{2\ell} b_j (-1)^j q_{j, \nu}(-\mathcal{S}_k)\right) \\
    {} + &e^{-\frac{\nu}{2}\mathcal{S}_k} X_0(-\mathcal{S}_k) \left( \sum_{j=0}^{2\ell} a_j (-1)^j p_{j, \nu}(\mathcal{S}_k) - \sum_{j=0}^{2\ell} b_j (-1)^j q_{j, \nu}(\mathcal{S}_k)\right) = 0.
\end{split}
\end{equation}
Through identical application of Lemma~\ref{lemma_p_q_asymp} and Lemma~\ref{lemma_X_0_ratio} in Appendix~\ref{app_X_c}, we arrive at the approximations 
\begin{equation}\label{G_equation_even}
\begin{split}
    \{G^*\} a^* + \{G^*\} b^* &= 0, \\
    \{G^*\} a^* - \{G^*\} b^* &= 0,
\end{split}
\end{equation}
as well as
\begin{equation}\label{S0_equations_even}
    \begin{cases}
    \sum\limits_{j=0}^{2\ell} (\cos \gamma_j(\nu) + O(\nu^{-1})) a_j + i (\sin \gamma_j(\nu) + O(\nu^{-1})) b_j = 0, \\
    \sum\limits_{j=0}^{2\ell} (\cos \gamma_j(\nu) + O(\nu^{-1})) a_j - i (\sin \gamma_j(\nu) + O(\nu^{-1})) b_j = 0,
    \end{cases}
\end{equation}
where all $O(\nu^{-1})$ are uniform in $\alpha\in[\alpha_0,1)$,
\[
G^* = 
\begin{pmatrix}
1 & \mathcal{S}_{1} & \mathcal{S}_{1}^2 & \ldots & \mathcal{S}_{1}^{2\ell} \\
1 & \mathcal{S}_{2} & \mathcal{S}_{2}^2 & \ldots & \mathcal{S}_{2}^{2\ell} \\
\vdots & \vdots & \vdots & \vdots & \vdots \\
1 & \mathcal{S}_{\mathfrak n} & \mathcal{S}_{\mathfrak n}^2 & \ldots & \mathcal{S}_{\mathfrak n}^{2\ell} \\
1 & \overline{\mathcal{S}}_{1} & \overline{\mathcal{S}}_{1}^2 & \ldots & \overline{\mathcal{S}}_{1}^{2\ell} \\
\vdots & \vdots & \vdots & \vdots & \vdots \\
1 & \overline{\mathcal{S}}_{\mathfrak n} & \overline{\mathcal{S}}_{\mathfrak n}^2 & \ldots & \overline{\mathcal{S}}_{\mathfrak n}^{2\ell} \\
\end{pmatrix} \in M^{\ell \times (2\ell+1)},
\]
and $\gamma_j(\nu)$ are defined in \eqref{gamma_j_definition}.

\subsubsection{Complete conditions}
\label{sec:complete_conditions_even}
Denote
\[
\mathfrak{Cos}^*(\nu) = ( \cos \gamma_0(\nu), \cos \gamma_1(\nu), \ldots, \cos \gamma_{2\ell}(\nu)),
\]
\[
\mathfrak{Sin}^*(\nu) = ( \sin \gamma_0(\nu), \sin \gamma_1(\nu), \ldots, \sin \gamma_{2\ell}(\nu)),
\]
\begin{equation*}
\mathcal{J}^*_\pm = (1, \pm i, -1, \mp i, \ldots, (\pm i)^{2\ell}).
\end{equation*}
Unifying all of the conditions stated in \eqref{a_b_even_matrix_eq2}, \eqref{G_equation_even}, \eqref{S0_equations_even} we arrive at the following relation on $a^*, b^*$:
\[
\mathfrak{M}^*(\nu) \begin{bmatrix} a^*\\ b^* \end{bmatrix} = 0,
\]
where
\begin{equation}\label{M_a_b_equation_even}
\mathfrak{M}^*(\nu) = \begin{bmatrix}
\{(\widetilde{\mathcal{Q}}_0 + \widetilde{\mathcal{Q}}_1) \mathcal{B}^*\} & \{(\widetilde{\mathcal{Q}}_0 - \widetilde{\mathcal{Q}}_1) \mathcal{B}^*\} \\
\{G^*\} & \{G^*\} \\
\{G^*\} & -\{G^*\} \\
\{\mathfrak{Cos}^*(\nu)\} & i\{\mathfrak{Sin}^*(\nu)\} \\
\{\mathfrak{Cos}^*(\nu)\} & -i\{\mathfrak{Sin}^*(\nu)\}
\end{bmatrix}.
\end{equation}
Taking the sum and difference of $a^*$ and $b^*$, we obtain
\[
\{\mathcal{M}^*(\nu)\} \begin{bmatrix}
a^*+b^* \\ a^*-b^*
\end{bmatrix} = 0,
\]
where
\[
\mathcal{M}^*(\nu) = \begin{bmatrix}
\widetilde{\mathcal{Q}}_0 \mathcal{B}^* & \widetilde{\mathcal{Q}}_1 \mathcal{B}^* \\
G^* & 0 \\
0 & G^* \\
e^{i\gamma_0(\nu)} \mathcal{J}^*_+ & e^{-i\gamma_0(\nu)} \mathcal{J}^*_- \\
e^{-i\gamma_0(\nu)} \mathcal{J}^*_- & e^{i\gamma_0(\nu)} \mathcal{J}^*_+
\end{bmatrix} 
\in M^{(4\ell+2)\times (4\ell+2)}.
\]
Notice that
\begin{equation}\label{det_M_approx_even}
\det\mathfrak{M}^*(\nu) = \det \mathcal{M}^*(\nu) + O(\nu^{-1}), \quad \nu\to +\infty.
\end{equation}
Moreover, from the estimates derived in the previous subsection it follows that $O(\nu^{-1})$ is uniform in $\alpha\in[\alpha_0,1)$ for any $\alpha_0\in(0,1)$.

Similarly to subsection~\ref{sec:complete_conditions_odd}, according to Theorem~\ref{thm1} and Remark~\ref{remark_system_determinant} the positive real solutions of 
\begin{equation}\label{eq:mathfrak_M_zero_even}
    \det\mathfrak{M}^*(\nu) = 0
\end{equation} 
correspond to the eigenvalues of the original problem \eqref{main_eq}, \eqref{boundary_conditions}, and the roots of 
\begin{equation}\label{eq:det_M_approx_zero_even}
\det \mathcal{M}^*(\nu) = 0
\end{equation}
are approximations of the solutions of \eqref{eq:mathfrak_M_zero_even} for large $\nu$.

\subsubsection{Separated and almost separated boundary conditions}
\label{sect_evel_ell_alpa_lt_1}
As in the subsection~\ref{sec:separated_boundary_conditions_asymp}, we consider the (almost) separated boundary conditions and assume that $\widetilde{\mathcal Q}_{0,1}$ have the form \eqref{Q_separated_assumption}. Lemma~\ref{lemma_odd_determinant_sum} requires no additional changes and holds as stated if $\mathcal B$, $G$, $\mathcal J_\pm$ are replaced with $\mathcal B^*$, $G^*$, $\mathcal J^*_\pm$. 

The following statement is the analogue of Lemma~\ref{main_lemma_odd}.

\begin{lemma}\label{main_lemma_even}
For the (almost) separated boundary conditions we have
\[
\det \begin{bmatrix}
\widetilde{\mathcal{Q}}_0 \mathcal{B}^* & \widetilde{\mathcal{Q}}_1 \mathcal{B}^* \\
G^*_\pm& 0 \\
0 & G^*_\pm\\
\end{bmatrix} = \Big(V(\mathfrak{S}^*_\pm)\Big)^2 e^{\pm i \kappa \varphi} \mathcal{D},
\]
where $\mathcal{D} = \mathcal D(\alpha)$ is the real number that also depends on $\ell$ and the boundary conditions, $\kappa = \varkappa - \ell(\ell - 1)$, $\varkappa$ is given in \eqref{eq:kappa_def}, $\varphi$ is defined in \eqref{eq:varphi_def},
\[
\mathfrak{S}^*_\pm= (\mathcal{S}_1, \ldots, \mathcal{S}_{\mathfrak n}, \overline{\mathcal{S}}_1, \ldots, \overline{\mathcal{S}}_{\mathfrak n},\pm i), \quad \mathfrak n=\dfrac{\ell}{2},
\] 
and $V$ is the Vandermonde determinant of order $\ell+1$:
\[
V(x_1, \ldots, x_{\ell+1}) = \prod\limits_{1 \leq j < k \leq \ell+1} (x_j - x_k).
\]
\end{lemma}

\begin{proof}
The proof of this lemma follows the same steps as the proof of Lemma \ref{main_lemma_odd}. First, we follow the same transformation steps (note that in this case the transformation matrices are $R_j^*\in M^{(2\ell+1)\times(2\ell+1)}$ and we repeat steps for $j = 1, \ldots, \ell+1$) to arrive at
\begin{equation*}
\begin{split}
\det &\begin{bmatrix}
\widetilde{\mathcal{Q}}_0 \mathcal{B}^* & \widetilde{\mathcal{Q}}_1 \mathcal{B}^* \\
G^*_\pm& 0 \\
0 & G^*_\pm\\
\end{bmatrix} = 
\Big(V(\mathfrak{S}^*_\pm)\Big)^2 
\det \begin{bmatrix}
\widetilde{\mathcal{Q}}_0 \mathcal{B}^* \mathcal{R}^* & \widetilde{\mathcal{Q}}_1 \mathcal{B}^* \mathcal{R}^* \\
\begin{array}{cc}
\mymathbb{L}_{\ell+1} & \mymathbb{0}^*_{\ell}
\end{array}
 & \begin{array}{cc}
\mymathbb{0}_{\ell+1} & \mymathbb{0}^*_{\ell}
\end{array} \\
\begin{array}{cc}
\mymathbb{0}_{\ell+1} & \mymathbb{0}^*_{\ell}
\end{array} & \begin{array}{cc}
\mymathbb{L}_{\ell+1} & \mymathbb{0}^*_{\ell}
\end{array} \\
\end{bmatrix},
\end{split}
\end{equation*}
where $\mymathbb{0}^*_{\ell} = \mymathbb{0}_{(\ell+1)\times\ell} \in M^{(\ell+1)\times\ell}$ is a rectangular zero matrix and $\mathcal{R}^*$ is the product of all $R_j^*$:
\[
\mathcal{R}^* = \prod\limits_{j=1}^{\ell+1} R_j^*.
\]
Thus, it is easy to see that
\[
\mathcal{B}^* \mathcal{R}^* = \begin{pmatrix}
0 & H^*_0 & H^*_1 & H^*_2 & \ldots & H^*_{2\ell-1} \\
0 & 0 & H^*_0 & H^*_1 & \ldots & H^*_{2\ell-2} \\
\vdots & \vdots & \vdots & \vdots & \vdots & \vdots \\
0 & 0 & 0 &  0 & 0 & H^*_0 
\end{pmatrix},
\]
where
\[
H^*_n = \sum_{m=0}^{n} (-1)^{n-m} \beta_{m} \sigma^*_{n-m},
\]
\begin{align*}
\sigma^*_0 = 1, \quad \sigma^*_1 = \sum\limits_{1 \leq j \leq \ell+1} x_j, \quad \sigma^*_2 = \sum\limits_{1 \leq j < k \leq \ell+1} x_j x_k, \quad\ldots,\quad \sigma^*_{\ell+1} = \prod\limits_{1 \leq j \leq \ell+1} x_j,
\end{align*}
and $\sigma^*_j = 0$ for $j>\ell+1$. 

Note that Lemma~\ref{lemma_H_k} holds for this case as well, as mentioned in the Appendix~\ref{app_A}. Therefore, we have 
\[
H_n^* = H_n = e^{in\varphi} \cdot (-1)^n \prod\limits_{m=0}^{n-1} \dfrac{\cos(m\varphi)}{\sin ((m+1)\varphi)}.
\]

Now, taking the separation into account, we use \eqref{Q_separated_assumption} and derive
\begin{align*}
\det &\begin{bmatrix}
\widetilde{\mathcal{Q}}_0 \mathcal{B}^* \mathcal{R}^* & \widetilde{\mathcal{Q}}_1 \mathcal{B}^* \mathcal{R}^* \\
\begin{array}{cc}
\mymathbb{L}_{\ell+1} & \mymathbb{0}^*_{\ell}
\end{array}
 & \begin{array}{cc}
\mymathbb{0}_{\ell+1} & \mymathbb{0}^*_{\ell}
\end{array} \\
\begin{array}{cc}
\mymathbb{0}_{\ell+1} & \mymathbb{0}^*_{\ell}
\end{array} & \begin{array}{cc}
\mymathbb{L}_{\ell+1} & \mymathbb{0}^*_{\ell}
\end{array} \\
\end{bmatrix}
 =
\det \begin{bmatrix}
B_0 \mathcal{B}^* \mathcal{R}^* & \begin{array}{cc}
\mymathbb{0}_{\ell+1} & \mymathbb{0}^*_{\ell}
\end{array} \\
\begin{array}{cc}
\mymathbb{0}_{\ell+1} & \mymathbb{0}^*_{\ell}
\end{array} & B_1 \mathcal{B}^* \mathcal{R}^* \\
\begin{array}{cc}
\mymathbb{1}_{\ell+1} & \mymathbb{0}^*_{\ell}
\end{array}
 & \begin{array}{cc}
\mymathbb{0}_{\ell+1} & \mymathbb{0}^*_{\ell}
\end{array} \\
\begin{array}{cc}
\mymathbb{0}_{\ell+1} & \mymathbb{0}^*_{\ell}
\end{array} & \begin{array}{cc}
\mymathbb{1}_{\ell+1} & \mymathbb{0}^*_{\ell}
\end{array} \\
\end{bmatrix}   \\
{} = - &\det \begin{bmatrix}
B_0 \mathcal{B}^* \mathcal{R}^* & \begin{array}{cc}
\mymathbb{0}_{\ell+1} & \mymathbb{0}^*_{\ell}
\end{array} \\
\begin{array}{cc}
\mymathbb{1}_{\ell+1} & \mymathbb{0}^*_{\ell}
\end{array}
 & \begin{array}{cc}
\mymathbb{0}_{\ell+1} & \mymathbb{0}^*_{\ell}
\end{array} \\
\begin{array}{cc}
\mymathbb{0}_{\ell+1} & \mymathbb{0}^*_{\ell}
\end{array} & B_1 \mathcal{B}^* \mathcal{R}^* \\
\begin{array}{cc}
\mymathbb{0}_{\ell+1} & \mymathbb{0}^*_{\ell}
\end{array} & \begin{array}{cc}
\mymathbb{1}_{\ell+1} & \mymathbb{0}^*_{\ell}
\end{array} \\
\end{bmatrix} =
- \det \begin{bmatrix}
B_0 \mathcal{B}^* \mathcal{R}^* \\
\begin{array}{cc}
\mymathbb{1}_{\ell+1} & \mymathbb{0}^*_{\ell}
\end{array}
\end{bmatrix} \cdot 
\det \begin{bmatrix}
B_1 \mathcal{B}^* \mathcal{R}^* \\
\begin{array}{cc}
\mymathbb{1}_{\ell+1} & \mymathbb{0}^*_{\ell}
\end{array}
\end{bmatrix} \\
{} = -
&\det \left( 
B_0 \mathcal{B}^*\mathcal{R}^* \begin{bmatrix}
\mymathbb{0}^*_{\ell} \\
\mymathbb{1}_\ell
\end{bmatrix}
\right)
\cdot
\det \left( 
B_1 \mathcal{B}^*\mathcal{R}^* \begin{bmatrix}
\mymathbb{0}^*_{\ell} \\
\mymathbb{1}_\ell
\end{bmatrix}
\right).
\end{align*}
Note that since $H_n^* = H_n$ and the first zero column of $\mathcal{B}^*\mathcal{R}^*$ is multiplied with the first zero row of $\mymathbb{0}^*_{\ell}$, we can rewrite 
\begin{multline*}
-
\det \left( 
B_0 \mathcal{B}^*\mathcal{R}^* \begin{bmatrix}
\mymathbb{0}^*_{\ell} \\
\mymathbb{1}_\ell
\end{bmatrix}
\right)
\cdot
\det \left( 
B_1 \mathcal{B}^*\mathcal{R}^* \begin{bmatrix}
\mymathbb{0}^*_{\ell} \\
\mymathbb{1}_\ell
\end{bmatrix}
\right) \\
{} = -
\det \left( 
B_0 \mathcal{B}\mathcal{R} \begin{bmatrix}
\mymathbb{0}_\ell \\
\mymathbb{1}_\ell
\end{bmatrix}
\right)
\cdot
\det \left( 
B_1 \mathcal{B}\mathcal{R} \begin{bmatrix}
\mymathbb{0}_\ell \\
\mymathbb{1}_\ell
\end{bmatrix}
\right),
\end{multline*}
where $\mathcal{B}\mathcal{R}$ is defined in \eqref{BR_def}. Note that these are exactly the same determinants as in Lemma~\ref{main_lemma_odd}, and the rest of the proof needs no changes.
\end{proof}

Since the determinants are exactly the same, the formula for $\mathcal D(\alpha)$ in Lemma~\ref{lemma_odd_D_nonzero} holds. 

The statement and the proof of Theorem~\ref{thm:main} require minor changes.

\begin{theorem}\label{thm:main_even}
Let $\alpha<1$ and $\ell\divisible 2$. Then the eigenvalues of the problem \eqref{main_eq_below_1} supplemented by (almost) separated
boundary conditions have the following asymptotics as $m\to\infty$:
\[
\lambda_{m+k_\alpha} = \sin \frac{\pi\alpha}{2}\, \Gamma(3-\alpha) \left( \pi m + \dfrac{5+\alpha}{4}\pi - \dfrac{\varkappa - \ell(\ell-1)}{2\ell+1-\alpha}\pi + m^{-1}r_m(\alpha) \right)^{\alpha - 2\ell - 1}
\]
for some $k_\alpha\in\mathbb{Z}$, where $\varkappa$ is given by \eqref{eq:kappa_def} and $r_m(\alpha)$ are uniformly bounded in $m$ and $\alpha\in[\alpha_0, 1]$ for any $\alpha_0\in(0,1)$.
\end{theorem}
\begin{proof}
The proof of Theorem \ref{thm:main} remains unchanged up to formula \eqref{eq:2gamma0_equals}, where we re-calculate
\[
\aligned
2\gamma_0(\widetilde{\nu}) &= \widetilde{\nu} + 2 \arg (X_0(i)) = \widetilde{\nu} + 2 \arg \Big(e^{-i\frac{\pi}{2}} X_c(i)\Big) \\
{} &= \widetilde{\nu} -\pi + \dfrac{\theta_0(0+)}{2} = \widetilde{\nu} - \dfrac{5+\alpha}{4}\pi.
\endaligned
\]
That is the only change to the proof, and the corresponding change in the statement is evident.
\end{proof}

Theorem~\ref{thm_k_alpha_constant} applies with no changes in proof as well.
\medskip

In the current case, from \cite[Theorem 7.1]{NazNik} we derive $k_1 = -\frac{\ell}{2}+2$, and therefore the statement of Theorem~\ref{thm:mainest} for $\alpha<1$ and $\ell\divisible 2$ follows from Theorems~\ref{thm:main_even} and \ref{thm_k_alpha_constant}. The statement of Remark \ref{remark_about_nu_zero} holds in this case as well.

\section{Analysis of the problem \eqref{main_eq} for $\alpha > 1$}
\label{sec:alpha_above_1}

For $\alpha\in (1,2)$ the derivative and integration in equation \eqref{main_eq} cannot be interchanged and it remains in the form  
\begin{equation}\label{main_eq_above_1}
 (1-\alpha/2) \dfrac{d}{dx} \int\limits_0^1 |x-y|^{1-\alpha} \sign(x-y) \psi(y) dy =
 \lambda (-1)^{\ell} \psi^{(2\ell)}(x), \quad x\in[0,1].
\end{equation}

\subsection{Transformation of the problem}
In this subsection we transform the equation \eqref{main_eq_above_1} Similarly to subsection~\ref{sec:transformation_alpha_below_1}. Most of the formulae are identical, some others have minimal changes. We use the same notations as subsection~\ref{sec:transformation_alpha_below_1} for similar entities, even when their definitions are slightly different. 

Define the functions, cf. \eqref{eq:u_u0_def},
\begin{equation}
\label{eq:u_u0_def_1}
u(x,t) =  \int\limits_0^1    \sign(x-y) e^{-t|x-y|}   \psi(y) dy, \qquad
u_0(x) = \int\limits_0^\infty t^{\alpha-2}  u(x,t) dt.
\end{equation}
Then equation \eqref{main_eq_above_1} becomes 
\[
\frac{d}{dx}u_0(x) = - \xi_\alpha \psi^{(2\ell)}(x), \qquad \xi_\alpha = \frac {\lambda (-1)^{\ell}} {(1- \alpha/2)(1-\alpha)}  \Gamma(\alpha).
\]
Applying the Laplace transform to this equation gives 
\begin{equation}\label{u0_laplace_i}
\begin{aligned}
& 
z\widehat u_0(z)+u_0(1)e^{-z} - u_0(0)  \\
&
 = - \xi_\alpha\{ z^{2\ell} \widehat \psi(z) + e^{-z} \sum_{k=0}^{ 2\ell-1}\psi^{(2\ell-1-k)}(1)z^k 
-\sum_{k=0}^{ 2\ell-1}\psi^{(2\ell-1-k)}(0)z^k\}.
\end{aligned}
\end{equation}
On the other hand,  similarly to \eqref{eq:laplace_u_formula} we obtain
\[
(z^2-t^2)\widehat u(z,t) = 2z \widehat \psi (z) + u(0,t)(z+t) - e^{-z} u(1,t) (z-t),
\]
so for $z\not\in \mathbb{R}$ from \eqref{eq:u_u0_def_1} we get 
\[
\widehat u_0(z)  = z \widehat \psi (z) \int\limits_0^\infty \frac{ 2t^{\alpha-2}  }{z^2-t^2}dt +
 \int\limits_0^\infty   \frac {t^{\alpha-2}} {z-t} u(0,t)dt
- e^{-z}\int\limits_0^\infty   \frac {t^{\alpha-2}}{z+t}u(1,t)  dt,
\]
or
\begin{equation}\label{u0_laplace_ii}
z \widehat u_0(z)  =  -  \widehat \psi (z) \mu(z) + u_0(0) - \Psi_0(z) - e^{-z}u_0(1) + e^{-z}\Psi_1(-z),
\end{equation}
where 
\[
\mu(z) = z^2\int\limits_0^\infty \frac{ 2t^{\alpha-2}  }{t^2-z^2}dt = \frac{\pi}{\cos(\frac \pi 2 \alpha)}z^{\alpha-1}
e^{\pm \frac {1-\alpha} 2   \pi i}, \qquad
\Im(z)\gtrless 0
\]
and
\[
\Psi_j(z) = \int\limits_0^\infty   \frac {t^{\alpha-1}} {t-z} u(j,t)dt, \qquad j=0,1.
\]
Note that formulae for $\mu(z)$ and $\Psi_{j}(z)$ coincide with \eqref{eq:mu_def} and \eqref{eq:Psi_def} respectively. Combining \eqref{u0_laplace_i} and \eqref{u0_laplace_ii} shows that $\widehat \psi(z)$ satisfies a representation formula similar to \eqref{psi_laplace}:
\begin{equation}\label{psi_laplace_1}
\xi_\alpha z^{2\ell} \widehat{\psi}(z) = 
\dfrac{\Phi_0(z) + e^{-z} \Phi_1(-z)}{\Lambda(z)},
\end{equation}
where $\Lambda(z)$ is defined in \eqref{Lambda}--\eqref{nu}, and 
\begin{equation}\label{eq:Phi01_def_1}
\begin{aligned}
&\Phi_0(z) = \phantom + \Psi_0(z) + \xi_\alpha \sum\limits_{k=0}^{2\ell-1} \psi^{(2\ell-1-k)}(0) z^{k},   \\
&\Phi_1(z) =  - \Psi_1(z) - \xi_\alpha \sum\limits_{k=0}^{2\ell-1} \psi^{(2\ell-1-k)}(1)(-z)^k,  
\end{aligned}
\end{equation}
cf. \eqref{Phi_0_def}--\eqref{Phi_1_def}, only the sign before $\Psi_0(z)$ changes.

All zeroes of $\Lambda(z)$ are still given by the formulae \eqref{Lambda_zeroes}. However, the number of zeroes 
depends on the parity of $\ell$ in a different way: for odd $\ell$ there are $2\ell$ zeroes, while for even $\ell$ 
there are $2(\ell-1)$ zeroes. Note that, in contrast with Remark~\ref{remark_roots_imaginary_part}, $k = \frac{\ell}{2}$ is not admissible here, even when $\ell$ is even. Therefore, \mbox{$k \leqslant \frac{\ell-1}{2}$}, and the argument of every root in \eqref{Lambda_zeroes} is separated from zero uniformly in $\alpha$:
\begin{equation}
\label{eq:root_arg_estimate}
\arg \mathcal S_k \geqslant \dfrac{\pi}{2}-\dfrac{\pi(\ell-1)}{2\ell+1-\alpha} \geqslant \dfrac{\pi}{4\ell-2}, \qquad |k| \leqslant \mathfrak{n} = \left\lfloor \tfrac{2\ell + 1-\alpha}{4}\right\rfloor.
\end{equation}
This makes the analysis in Appendix~\ref{appLemma1_above_1} possible, as Lemma~\ref{lemma_p_q_asymp_1} uses this uniform estimate.

We recall the notation $\Lambda^\pm(t)$ and $\theta(t)$ (see \eqref{Lambda_plus_def} and \eqref{theta_def}). The function $\theta_0(t)=\theta(\nu t)$, $t>0$, in this case admits
\begin{equation}\label{theta_0_def_1}
\theta_0(t) = (-1)^{\ell} \arccot \dfrac {(-1)^{\ell+1}\cos\left(\frac{\pi(\alpha-1)}{2}\right) + t^{2\ell + 1 - \alpha} }{\sin\left(\frac{\pi(\alpha-1)}{2}\right)},
\end{equation}
cf.~\eqref{theta_0_def}. It is still monotone, $\theta_0(\infty)=0$, and 
\begin{equation}\label{theta_0_plus_1}
\theta_0(0+) = \begin{cases}
\frac{\pi(1-\alpha)}{2}, & \ell \notdivisible 2, \\
 \frac{\pi(3-\alpha)}{2}, & \ell\divisible 2.
\end{cases}
\end{equation}
Looking at the equation \eqref{psi_laplace_1} on the real line we arrive at the same equations 
\eqref{system_without_lambdas}.
The functions $\Phi_{0,1}$ still behave as polynomials of order no greater than $2\ell-1$ at infinity and are $O(z^{\alpha-1})$ at the origin.

To arrive at the standard Riemann--Hilbert problems we construct the function $X_0(z)$ satisfying the same conditions as \eqref{X_0_conditions}:
\begin{equation}\label{X_0_conditions_1}
\dfrac{X_0^+(t)}{X_0^-(t)} = e^{2i\theta_0(t)}, \quad t > 0; \qquad X_0(z) \asymp z^{\frac{\alpha-1}{2}}, \quad z\to 0,
\end{equation}

Note that the formula \eqref{theta_0_plus_1} for $\theta_0(0+)$ differs from \eqref{theta_0_plus}, therefore, instead of \eqref{X0_def}, these conditions are satisfied by the function
\begin{equation}\label{X0_def_1}
X_0(z) := \begin{cases}
X_c(z), & \ell \notdivisible 2, \\
z X_c(z), & \ell\divisible 2,
\end{cases}
\end{equation}
where $X_c(z)$ is the same as in \eqref{Xc_def}. 

We define the functions $S(z)$ and $D(z)$ by formulae \eqref{S_D_definition} using the definitions \eqref{eq:Phi01_def_1}, \eqref{X0_def_1}. They satisfy the equations \eqref{eq:S_D_equations} and the formulae
\eqref{SDeq} as before. Also, we have $S(z), D(z) = O(z^{\frac{\alpha-1}{2}})$ as $z\to 0$ and polynomial behavior at infinity, which means that $P_S$ and $P_D$ in \eqref{SDeq} are polynomials of the order
\begin{equation}\label{d_definition_1}
\deg P_{S,D} \leqslant d :=  \begin{cases}
2\ell-1, &\ell \notdivisible 2, \\
2\ell-2, &\ell\divisible 2.
\end{cases}
\end{equation}

Notice that in contrast to the case $\alpha<1$, Proposition~\ref{prop_lemma56} fails\footnote{Operator $\mathcal A$ is still contracting in $L_2(\mathbb{R}_+)$, but not uniformly in $\alpha$.} for $\alpha > 1$ and $\ell$ even. Due to this failure, we consider operator $\mathcal A$ on a weighted Sobolev space $\dot{W}_2^1(\mathbb{R}_+)$ instead (see Definition~\ref{def:W_1_2} in Appendix~\ref{appLemma1_above_1}). 

Lemma~\ref{lemma_A_contraction} shows that the operator $\mathcal{A}$ is contracting in $\dot{W}_2^1(\mathbb{R}_+)$ for $\nu$ large enough. Due to Lemma~\ref{lemma_A_tj} it also maps arbitrary polynomials into $\dot{W}^1_2(\mathbb{R}_+)$. Therefore, equations \eqref{tilda_S_D_equations} are uniquely solvable, and $\widetilde{S}, \widetilde{D} \in \dot{W}^1_2(\mathbb{R}_+)$. 

\begin{theorem}\label{thm1_alpha_gt_1}
1. If $\psi$ is a solution of \eqref{main_eq_above_1}, then $\widehat{\psi}$ satisfies \eqref{psi_laplace_1}, where $\Phi_0$ and $\Phi_1$ are defined in \eqref{eq:Phi01_def_1}. The functions $S$ and $D$, derived from $\Phi_0$ and $\Phi_1$ via the definitions \eqref{S_D_definition}, \eqref{X0_def_1}, can be represented in the form \eqref{S_D_expansion_p_q} with $d$ given by \eqref{d_definition_1} (recall that $p_{j, \nu}, q_{j, \nu}$ are defined as solutions of \eqref{pqeq}). Moreover,  
formulae \eqref{Lambda_zeroes}--\eqref{eq:numerator_zeroes} give additional restrictions
\begin{equation}\label{Phi_at_zeroes_theorem_above_1}
X_0(\mathcal{S}_k) (S(\mathcal{S}_k) + D(\mathcal{S}_k)) + e^{-\nu \mathcal{S}_k} X_0(-\mathcal{S}_k) (S(-\mathcal{S}_k) - D(-\mathcal{S}_k)) = 0.
\end{equation}

2. Conversely, suppose the real coefficients $a_k$, $b_k$ of the polynomials $P_S(z)$, $P_D(z)$ are chosen such that the functions $S$ and $D$, defined by \eqref{S_D_expansion_p_q} (and thus solutions to the equations \eqref{tilda_S_D_equations}), satisfy the asymptotic relations
\begin{equation}\label{Phi01_asymp_thm_above_1}
\begin{aligned}
X_0(z) (S(z) + D(z)) &= \xi_\alpha \sum\limits_{k=0}^{2\ell-1} \varphi_{0, 2\ell-1-k}\nu^k z^{k} + o(1), &\quad z\to\infty, \\
X_0(z) (S(z) - D(z)) &= -\xi_\alpha \sum\limits_{k=0}^{2\ell-1} \varphi_{1, 2\ell-1-k}(-\nu)^k z^{k} + o(1), &\quad z\to\infty,
\end{aligned}
\end{equation}
for some real coefficients $\varphi_{0, j}$ and $\varphi_{1, j}$, $j=0,\ldots,2\ell-1$, and $\nu\in\mathbb{R}_+$.
Suppose further that \eqref{Phi_at_zeroes_theorem_above_1} holds for all $|k| \leqslant\mathfrak{n}$. 

Then the function $\widehat{\psi}(z)$ given by \eqref{psi_laplace_1} with
\begin{align}
\label{Phi01_def_via_S_D_1}
\begin{split}
\Phi_0(z) &= X_0(\nu^{-1}z) (S(\nu^{-1}z) + D(\nu^{-1}z)), \\
\Phi_1(z) &= X_0(\nu^{-1}z) (S(\nu^{-1}z) - D(\nu^{-1}z)),
\end{split}
\end{align}
is an entire function of $z$, and its inverse Laplace transform, $\psi(x)$, solves the equation \eqref{main_eq_above_1} (recall that $\lambda$ is related to $\nu\in\mathbb{R}_+$ via \eqref{nu}) and has the boundary values 
\begin{equation}\label{psi_boundary_values_theorem_>1}
\psi^{(j)}(0) = \varphi_{0, j}, \quad \psi^{(j)}(1) = \varphi_{1, j}, \qquad j=0,\ldots,2\ell-1.
\end{equation}
\end{theorem}
\begin{proof}
Assertion 1 of this theorem follows immediately from the construction performed before.

For assertion 2, notice that, as in Theorem \ref{thm1}, functions $\Phi_{0, 1}(z)$ given by \eqref{Phi01_def_via_S_D_1} satisfy \eqref{system_with_lambdas} by construction. Therefore, if we substitute \eqref{Phi01_def_via_S_D_1} for $\Phi_{0,1}(z)$ in \eqref{psi_laplace_1}, then the function $\widehat{\psi}(z)$ has no cut on the real line. Moreover, since all zeroes $z_k$ of $\Lambda(z)$ (see \eqref{Lambda_zeroes}) are zeroes of the numerator in \eqref{psi_laplace_1} as well (due to \eqref{Phi_at_zeroes_theorem_above_1}), the right-hand side of \eqref{psi_laplace_1} has no singularities (except possibly at zero). As a result, the only singularity the function $\widehat\psi$ defined this way can have is at zero.

Suppose $\widehat\psi$ is not entire and has a singularity at zero. Then this singularity is a pole (let's say, of the degree $\mathfrak{k}\geqslant 1$). From \eqref{psi_laplace_1} and \eqref{Lambda}, at least one of the functions $\Phi_0(z)$ and $\Phi_1(z)$ behaves as $z^{\alpha-\mathfrak{k}-1}$ as $z\to 0$. Further, using \eqref{X_0_conditions_1} and \eqref{S_D_definition} we obtain at least one of the relations
\[
S(z)\asymp z^{-\mathfrak{k} + \frac{\alpha-1}{2}},
\qquad D(z)\asymp z^{-\mathfrak{k} + \frac{\alpha-1}{2}}, \qquad z\to 0.
\]
Note that $-\mathfrak{k} + \frac{\alpha-1}{2} < -\frac{1}{2}$. 
But this implies that either $\widetilde S(t)$ or $\widetilde D(t)$ is not in $L_2(\mathbb{R}_+)$ (and therefore not in $\dot{W}_2^1(\mathbb{R}_+)$, see \eqref{eq:Hardy_inequality}), a contradiction.

Finally, the relations \eqref{psi_boundary_values_theorem_>1} follow immediately from \eqref{eq:Phi01_def_1}, \eqref{Phi01_asymp_thm_above_1}.
\end{proof}

\begin{remark}\label{remark_system_determinant_1}
Similarly to Remark~\ref{remark_system_determinant}, we
use the relations \eqref{Phi01_asymp_thm_above_1}
to represent the boundary conditions as additional restrictions on $S$ and $D$. When we compare the order $d$ defined in \eqref{d_definition_1} to \eqref{d_definition}, we note that for odd 
$\ell$ they coincide. Therefore, the boundary conditions and the relations \eqref{Phi_at_zeroes_theorem_above_1} give us $2d+2$ linear equations for $a_k$, $b_k$, $k=0,\ldots,d$ when $\ell$ is odd. 

For even $\ell$ there are significant deviations from the previous pattern. The changes to $X_0(z)$ (cf.~\eqref{X0_def_1} and \eqref{X0_def}) necessitate the consideration of two additional coefficients $a_{-1}$ and $b_{-1}$ (see \eqref{a_-1_b_-1_def}). Therefore, in the end we obtain $2d+4$ linear equations for $a_k$, $b_k$, $k=-1,\ldots,d$ when $\ell$ is even.

In both cases, the determinants of the corresponding matrices are entire functions of $\nu$ (cf. Remark~\ref{remark_system_determinant}) and their positive real zeroes give the eigenvalues of the original problem \eqref{main_eq}, \eqref{boundary_conditions} via the relation \eqref{nu}.
\end{remark}

Similarly to Section~\ref{sec:alpha_below_1}, we find the zeroes of these determinants asymptotically as $\nu\to\infty$, separately for the cases \mbox{$\ell \notdivisible 2$} and $\ell\divisible 2$. Necessary asymptotics of the function $X_c$ for this case are provided in Appendix~\ref{app:X_c_asymp_above_1} (see \eqref{X_c_asymp_1}).

\subsection{$\ell$ is odd}
In this case $X_0(z)\asymp 1$ as $z\to \infty$ and therefore, to match the growth of the functions in
\eqref{eq:Phi01_def_1}, the orders of the polynomials in \eqref{SDeq} are no greater than $2\ell-1$, just as in 
the analogous case for $\alpha<1$. 
Since for odd $\ell$ there are $2\ell$ zeroes and $2\ell$ boundary conditions \eqref{boundary_conditions}, we follow the derivations of subsection~\ref{sec:linear_system_for_below_1} without any changes up to \eqref{S_k_equation_p_q}. 

When deriving \eqref{S_k_equation_k_positive}, we use Lemma~\ref{lemma_p_q_asymp_1} from Appendix~\ref{appLemma1_above_1} instead of Lemma~\ref{lemma_p_q_asymp}. The additional assumption $\arg z \geqslant \phi$ of Lemma~\ref{lemma_p_q_asymp_1} holds for all $z= \mathcal S_{k}$ due to \eqref{eq:root_arg_estimate}.
Let us emphasize that in this case all estimates $O(\nu^{-1})$ are uniform in $\alpha\in(1, \alpha_0]$ for any $\alpha_0\in(1,2)$.

Thus, the coefficients of $P_S$ and $P_D$ satisfy the linear system with matrix  \eqref{M_a_b_equation_odd}. 
After that, no changes are necessary up to \eqref{eq:det_M_approx_zero}. From there on we only consider the (almost) separated boundary conditions.
All further statements and arguments including the assertions and the proofs of Theorem \ref{thm:main} and Theorem~\ref{thm_k_alpha_constant} remain intact with mild changes for $\alpha\in[1,2)$.
\medskip

In the current case, from \cite[Theorem 7.1]{NazNik} we derive $k_1 = -\frac{\ell-1}{2}$, and therefore the statement of Theorem~\ref{thm:mainest} for $\alpha>1$ and $\ell\notdivisible 2$ follows from Theorems~\ref{thm:main} and \ref{thm_k_alpha_constant} adapted to the case $\alpha>1$. The statement of Remark \ref{remark_about_nu_zero} holds in this case as well.

\subsection{$\ell$ is even}
In this case $X_0(z)\asymp z$ as $z\to\infty$ and thus, in view of definitions \eqref{S_D_definition} and \eqref{eq:Phi01_def_1}, the orders of the polynomials in \eqref{SDeq} are no greater than $2\ell-2$:
\[
P_S(z) = \sum\limits_{k=0}^{2\ell-2} a_k z^k, \qquad P_D(z) = \sum\limits_{k=0}^{2\ell-2} b_k z^k.
\]
Note that in this case, by definitions \eqref{S_D_definition} and \eqref{X0_def_1},
\[
\Phi_0(\nu z)= X_0(z) (S(z) + D(z)) = X_c(z) (zS(z) + zD(z)).
\]
Therefore, to satisfy the asymptotics 
\eqref{eq:Phi01_def_1}, see \eqref{Phi0_asymp_poly} and \eqref{Phi1_asymp_poly} below, we should consider the polynomials
\[
\widetilde{P}_S(z) = zP_S(z) + a_{-1}, \quad \widetilde{P}_D(z) = zP_D(z) + b_{-1},
\]
where
\begin{equation}\label{a_-1_b_-1_def}
\begin{aligned}
&a_{-1} = \lim_{z\to\infty} z\,  \dfrac{1}{\pi} \int\limits_0^\infty \dfrac{e^{-\nu s}h_0(s)}{s-z} S(-s) \, ds  = 
-\dfrac{1}{\pi} \int\limits_0^\infty  e^{-\nu s}h_0(s)   S(-s) \, ds, \\
&b_{-1} = -\lim_{z\to\infty} z\,  \dfrac{1}{\pi} \int\limits_0^\infty \dfrac{e^{-\nu s}h_0(s)}{s-z} D(-s) \, ds =
 \dfrac{1}{\pi} \int\limits_0^\infty  e^{-\nu s}h_0(s)  D(-s) \, ds.
\end{aligned}
\end{equation}
 Therefore, using \eqref{X_c_asymp_1} we obtain the asymptotics
\begin{equation}\label{Phi0_asymp_poly}
\begin{aligned}
\Phi_0(\nu z) \underset{z\to\infty}{\sim} &\,    X_c(z) \cdot \Big(\widetilde{P}_S(z) + \widetilde{P}_D(z)\Big) \\ 
\underset{z\to\infty}{\sim}
&\,    \left( \sum_{k=0}^{2\ell-1} \beta_k z^{-k} \right) \cdot \left(\sum\limits_{k=0}^{2\ell-1} (a_{k-1} + b_{k-1}) z^{k} \right);
\end{aligned}
\end{equation}
\begin{equation}\label{Phi1_asymp_poly}
\begin{aligned}
\Phi_1(\nu z) \underset{z\to\infty}{\sim} &\,    X_c(z) \cdot \Big(\widetilde{P}_S(z) - \widetilde{P}_D(z)\Big) \\
\underset{z\to\infty}{\sim} 
& \,  \left( \sum_{k=0}^{2\ell-1} \beta_k z^{-k} \right) \cdot \left(\sum\limits_{k=0}^{2\ell-1} (a_{k-1} - b_{k-1}) z^{k} \right).
\end{aligned}
\end{equation}
Matching the powers in these expressions with \eqref{eq:Phi01_def_1} gives 
\begin{equation}\label{Beq1}
\aligned
 \sum_{r=0}^{2\ell-1-j} \beta_r (a_{r+j-1}+b_{r+j-1}) &= \xi_\alpha \nu^j \psi^{(2\ell-1-j)}(0),   &j=0,\ldots,2\ell-1, \\
 \sum_{r=0}^{2\ell-1-j} \beta_r (a_{r+j-1}-b_{r+j-1})&= -\xi_\alpha (-\nu)^j \psi^{(2\ell-1-j)}(1), &j=0,\ldots,2\ell-1.
\endaligned
\end{equation}
Define the same matrices as in \eqref{Matrices_def_odd}: 
\begin{equation}\label{Matrices_def_even_1}
\begin{split}
\mathcal{B} &= 
\begin{pmatrix}
1 & \beta_1 & \beta_2 & \ldots & \beta_{2\ell-1} \\
0 & 1 & \beta_1 & \ldots & \beta_{2\ell-2} \\
\vdots & \vdots & \vdots & \vdots & \vdots \\
0 & \ldots & \ldots & \ldots & 1
\end{pmatrix} \in M^{2\ell \times 2\ell}, \\
N &= \diag(1, \nu, \nu^2, \ldots, \nu^{2\ell-1})
\in M^{2\ell \times 2\ell}, \\
\pmb{\psi}_0 &= (\psi^{(2\ell-1)}(0), \psi^{(2\ell-2)}(0), \ldots, \psi(0))^\top, \\
\pmb{\psi}_1 &= (-\psi^{(2\ell-1)}(1), \psi^{(2\ell-2)}(1), \ldots, -\psi'(1), \psi(1))^\top, 
\end{split}
\end{equation}
and new vectors 
\[
\widetilde a = (a_{-1}, a_0, a_1, \ldots, a_{2\ell-2})^\top,\qquad\widetilde b = (b_{-1}, b_0, b_1, \ldots, b_{2\ell-2})^\top. \]
Then equations \eqref{Beq1} take the form similar to \eqref{a_b_odd_matrix_eq1}:
\begin{equation}\label{tildaBeq}
\begin{cases}
\mathcal B \widetilde a + \mathcal B\widetilde b = \xi_\alpha N \pmb{\psi}_0, \\
\mathcal B \widetilde a - \mathcal B\widetilde b = \xi_\alpha N \pmb{\psi}_1.
\end{cases}
\end{equation}
Recall that the functions $S(z)$ and $D(z)$ satisfy 
\[
\begin{aligned}
    S(z) &= \sum_{j=0}^{2\ell-2} a_j (-1)^j p_{j, \nu}(-z), \\
    D(z) &= \sum_{j=0}^{2\ell-2} b_j (-1)^j q_{j, \nu}(-z),
\end{aligned}
\]
where $p_{j,\nu}$ and $q_{j,\nu}$ solve \eqref{pqeq}.
Plugging these expressions into the definitions \eqref{a_-1_b_-1_def} we obtain the equations 
\begin{equation}\label{abminus1}
\begin{aligned}
&a_{-1} +  \sum_{j=0}^{2\ell-2}   c_{S,j} a_j = 0,\\
&b_{-1} - \sum_{j=0}^{2\ell-2}  c_{D,j} b_j =0, 
\end{aligned}
\end{equation}
where  
\begin{align*}
c_{S,j} = &\, (-1)^j \dfrac{1}{\pi} \int\limits_0^\infty  e^{-\nu s}h_0(s) p_{j, \nu}(s) \, ds, 
\\
c_{D,j} = &\, (-1)^j\dfrac{1}{\pi} \int\limits_0^\infty  e^{-\nu s}h_0(s) q_{j, \nu}(s) \, ds.
\end{align*}
From \eqref{eq:lemma_pj_estimate_final} in Lemma~\ref{lemma_p_q_asymp_1}, we obtain the estimates
\begin{align*}
|c_{S,j}| &\leqslant \dfrac{C}{\nu^{j+1}},
\end{align*}
and the same for $c_{D,j}$. Therefore,
\begin{equation}\label{cScD}
\max\{|c_{S,j}| , |c_{D,j}|\}\leqslant C \nu^{-j-1}, \quad j=0,\ldots,2\ell-2.
\end{equation}
with some constant $C>0$. 
Since the matrix $\mathcal B$ does not depend on $\nu$, 
in view of \eqref{cScD}, substituting \eqref{abminus1} into \eqref{tildaBeq} we obtain 
\begin{equation}\label{sysB}
\begin{aligned}
&  \{\mathcal B^\star\}   a^\star + \{\mathcal B^\star\}   b^\star = \xi_\alpha N \pmb{\psi}_0, \\
& \{\mathcal B^\star\}   a^\star - \{\mathcal B^\star\}   b^\star =  \xi_\alpha N \pmb{\psi}_1,
\end{aligned}
\end{equation}
where
\begin{equation}\label{mB}
 \mathcal B^\star  = \begin{pmatrix}
   \beta_1 & \beta_2 & \dots & \beta_{2\ell-1} \\
    1       & \beta_1 & \dots & \beta_{2\ell-2} \\
    \vdots & \vdots & \vdots & \vdots \\
    0 & \dots  & \dots &  1
\end{pmatrix}\in M^{ 2\ell\times (2\ell-1) },
\end{equation}
\[
a^\star = (a_0, a_1, \ldots, a_{2\ell-2})^\top, \qquad b^\star = (b_0, b_1, \ldots, b_{2\ell-2})^\top.
\]

\subsubsection{Boundary and algebraic conditions}

The system \eqref{sysB} with boundary conditions \eqref{boundary_conditions_matrix_form} gives a system similar to \eqref{a_b_odd_matrix_eq2}:
\begin{equation}\label{a_b_odd_matrix_eq2_above_1}
\begin{bmatrix}
\{\widetilde{\mathcal{Q}}_0\} & \{\widetilde{\mathcal{Q}}_1\}
\end{bmatrix}
\begin{bmatrix}
\{\mathcal{B}^\star\} & \{\mathcal{B}^\star\} \\
\{\mathcal{B}^\star\} & -\{\mathcal{B}^\star\}
\end{bmatrix}
\begin{bmatrix}
a^\star \\
b^\star
\end{bmatrix} = 0.
\end{equation}
The algebraic conditions \eqref{Phi_at_zeroes_theorem_above_1}
with $k\ne 0$ can be written Similarly to \eqref{G_equation_even}:
\begin{equation}\label{G_matrix_1_above_1}
\aligned
    &\{G^\star\} a^\star + \{G^\star\} b^\star = 0, \\
    &\{G^\star\} a^\star - \{G^\star\} b^\star = 0,
\endaligned
\end{equation}
with the matrix   
\[
G^\star = \begin{pmatrix}
 1 & \mathcal S_1 & \mathcal S_1^2 & \dots & \mathcal S_1^{2\ell-2} \\
 1 & \mathcal S_2 & \mathcal S_2^2 & \dots & \mathcal S_2^{2\ell-2} \\
  \vdots & \vdots & \vdots & \vdots & \vdots \\
 1 & \mathcal S_{\mathfrak n} & \mathcal S_{\mathfrak n}^2 & \dots & \mathcal S_{\mathfrak n}^{2\ell-2}\\
  1 & \overline {\mathcal S_1} & \overline{\mathcal S_1}^2 & \cdots & \overline{\mathcal S_1}^{2\ell-2} \\
  1 & \overline{\mathcal S_2} & \overline {\mathcal S_2}^2 & \dots & \overline {\mathcal S_2}^{2\ell-2} \\
  \vdots & \vdots & \vdots & \vdots & \vdots \\
  1 & \overline {\mathcal S_{\mathfrak n}} & \overline {\mathcal S_{\mathfrak n}}^2 & \dots & \overline {\mathcal S_{\mathfrak n}}^{2\ell-2}\\
\end{pmatrix}\in M^{(\ell-2)\times (2\ell-1)},
\]
where $\mathfrak n=\frac{\ell-2}2$. The algebraic conditions for $k=0$ give two more equations 
\begin{equation}\label{S0_equations_above_1}
\{\mathfrak{Cos}^\star(\nu)\} a^\star \pm i \{\mathfrak{Sin}^\star(\nu)\} b^\star =0
\end{equation}
with the vectors
\begin{align*}
\mathfrak{Cos}^\star(\nu) =&  \big(\cos\gamma_0(\nu), \cos\gamma_1(\nu),\dots, \cos \gamma_{2\ell-2}(\nu)\big), \\
\mathfrak{Sin}^\star(\nu) =&  \big(\sin\gamma_0(\nu), \sin\gamma_1(\nu),\dots, \sin \gamma_{2\ell-2}(\nu)\big),
\end{align*}
where $\gamma_j$ are defined in \eqref{gamma_j_definition}.

\subsubsection{Complete conditions}
\label{sec:complete_conditions_odd_1}
Unifying all of the conditions stated in \eqref{a_b_odd_matrix_eq2_above_1}, \eqref{G_matrix_1_above_1}, \eqref{S0_equations_above_1} we arrive at the following relation:
\[
\mathfrak{M}^\star(\nu) \begin{bmatrix} a^\star\\ b^\star \end{bmatrix} = 0,
\]
where
\begin{equation}\label{M_a_b_equation_odd_above_1}
\mathfrak{M}^\star(\nu) = \begin{bmatrix}
\{(\widetilde{\mathcal{Q}}_0 + \widetilde{\mathcal{Q}}_1) \mathcal{B}^\star\} & \{(\widetilde{\mathcal{Q}}_0 - \widetilde{\mathcal{Q}}_1) \mathcal{B}^\star\} \\
\{G^\star\} & \{G^\star\} \\
\{G^\star\} & -\{G^\star\} \\
\{\mathfrak{Cos}^\star(\nu)\} & i\{\mathfrak{Sin}^\star(\nu)\} \\
\{\mathfrak{Cos}^\star(\nu)\} & -i\{\mathfrak{Sin}^\star(\nu)\}
\end{bmatrix}.
\end{equation}
Taking the sum and difference of $a^\star$ and $b^\star$, we obtain
\[
\{\mathcal{M}^\star(\nu)\} \begin{bmatrix}
a^\star+b^\star \\ a^\star-b^\star
\end{bmatrix} = 0,
\]
where
\[
\mathcal{M}^\star(\nu) = \begin{bmatrix}
\widetilde{\mathcal{Q}}_0 \mathcal{B}^\star & \widetilde{\mathcal{Q}}_1 \mathcal{B}^\star \\
G^\star & 0 \\
0 & G^\star \\
e^{i\gamma_0(\nu)} \mathcal{J}^\star_+ & e^{-i\gamma_0(\nu)} \mathcal{J}^\star_- \\
e^{-i\gamma_0(\nu)} \mathcal{J}^\star_- & e^{i\gamma_0(\nu)} \mathcal{J}^\star_+
\end{bmatrix} 
\in M^{(4\ell-2)\times (4\ell-2)}
\]
and
\begin{equation*}\mathcal{J}^\star_\pm= (1, \pm i, -1, \mp i, \ldots, (\pm i)^{2\ell-2}).
\end{equation*}
Notice that
\begin{equation}\label{det_M_approx_above_1}
\det\mathfrak{M}^\star(\nu) = \det \mathcal{M}^\star(\nu) + O(\nu^{-1}), \quad \nu\to +\infty.
\end{equation}
Moreover, from the estimates derived in the previous subsection it follows that $O(\nu^{-1})$ is uniform in $\alpha\in(1, \alpha_0]$ for any $\alpha_0\in(1,2)$.

Similarly to subsections~\ref{sec:complete_conditions_odd} and \ref{sec:complete_conditions_even}, according to Theorem~\ref{thm1_alpha_gt_1} and Remark~\ref{remark_system_determinant_1} the solutions of 
\begin{equation}\label{eq:mathfrak_M_zero_above_1}
    \det\mathfrak{M}^\star(\nu) = 0
\end{equation} 
correspond to the eigenvalues of the original problem \eqref{main_eq}, \eqref{boundary_conditions}.
A standard argument based on the Rouch\'{e} theorem shows that the roots of 
\begin{equation}\label{eq:det_M_approx_zero_above_1}
\det \mathcal{M}^\star(\nu) = 0
\end{equation}
are approximations of the solutions of \eqref{eq:mathfrak_M_zero_above_1} for large $\nu$. 
\subsubsection{Separated and almost separated boundary conditions}

As in the subsections~\ref{sec:separated_boundary_conditions_asymp} and \ref{sect_evel_ell_alpa_lt_1}, we consider the (almost) separated boundary conditions and assume that $\widetilde{\mathcal Q}_{0,1}$ have the form \eqref{Q_separated_assumption}. Lemma~\ref{lemma_odd_determinant_sum} requires no additional changes and holds as stated if $\mathcal B$, $G$, $\mathcal J_\pm$ are replaced with $\mathcal B^\star$, $G^\star$, $\mathcal J^\star_\pm$.

Similarly to Lemma~\ref{main_lemma_even}, we formulate the counterpart to Lemma~\ref{main_lemma_odd} in this case.

\begin{lemma}\label{main_lemma_even_1}
For the (almost) separated boundary conditions we have
\[
\det \begin{bmatrix}
\widetilde{\mathcal{Q}}_0 \mathcal{B}^\star & \widetilde{\mathcal{Q}}_1 \mathcal{B}^\star \\
G^\star_\pm& 0 \\
0 & G^\star_\pm\\
\end{bmatrix} = \Big(V(\mathfrak{S}^\star_\pm)\Big)^2 e^{\pm i \kappa \varphi} \mathcal{D},
\]
where $\mathcal{D} = \mathcal D(\alpha)$ is the real number that also depends on $\ell$ and the boundary conditions, $\kappa = \varkappa - \ell(\ell - 1)$, $\varkappa$ is given in \eqref{eq:kappa_def}, $\varphi$ is defined in \eqref{eq:varphi_def},
\[
\mathfrak{S}^\star_\pm= (\mathcal{S}_1, \ldots, \mathcal{S}_{\mathfrak n}, \overline{\mathcal{S}}_1, \ldots, \overline{\mathcal{S}}_{\mathfrak n},\pm i), \quad \mathfrak n=\dfrac{\ell-2}{2},
\] 
and $V$ is the Vandermonde determinant of order $\ell-1$:
\[
V(x_1, \ldots, x_{\ell-1}) = \prod\limits_{1 \leq j < k \leq \ell-1} (x_j - x_k).
\]
\end{lemma}

\begin{proof}
The proof of this lemma follows the same steps as the proof of Lemma \ref{main_lemma_odd}. First, we follow the same transformation steps (note that in this case the transformation matrices are $R_j^\star\in M^{(2\ell-1)\times(2\ell-1)}$ and we repeat steps for $j = 1, \ldots, \ell-1$) to arrive at
\begin{equation*}
\begin{split}
\det &\begin{bmatrix}
\widetilde{\mathcal{Q}}_0 \mathcal{B}^\star & \widetilde{\mathcal{Q}}_1 \mathcal{B}^\star \\
G_\pm^\star& 0 \\
0 & G_\pm^\star\\
\end{bmatrix} = 
\Big(V(\mathfrak{S}^\star_\pm)\Big)^2 
\det \begin{bmatrix}
\widetilde{\mathcal{Q}}_0 \mathcal{B}^\star \mathcal{R}^\star & \widetilde{\mathcal{Q}}_1 \mathcal{B}^\star \mathcal{R}^\star \\
\begin{array}{cc}
\mymathbb{L}_{\ell-1} & \mymathbb{0}^\star_{\ell}
\end{array}
 & \begin{array}{cc}
\mymathbb{0}_{\ell-1} & \mymathbb{0}^\star_{\ell}
\end{array} \\
\begin{array}{cc}
\mymathbb{0}_{\ell-1} & \mymathbb{0}^\star_{\ell}
\end{array} & \begin{array}{cc}
\mymathbb{L}_{\ell-1} & \mymathbb{0}^\star_{\ell}
\end{array} \\
\end{bmatrix},
\end{split}
\end{equation*}
where $\mymathbb{0}^\star_{\ell} = \mymathbb{0}_{(\ell-1)\times\ell} \in M^{(\ell-1)\times\ell}$ is a rectangular zero matrix and $\mathcal{R}^\star$ is the product of all $R_j^\star$:
\[
\mathcal{R}^\star = \prod\limits_{j=1}^{\ell-1} R_j^\star.
\]
Thus, Similarly to Lemma~\ref{main_lemma_even}, we obtain
\[
\mathcal{B}^\star \mathcal{R}^\star = \begin{pmatrix}
 H_1 & H_2 & \ldots & H_{2\ell-1} \\
 H_0 & H_1 & \ldots & H_{2\ell-2} \\
 \vdots & \vdots & \vdots & \vdots \\
 0 &  0 & 0 & H_0 
\end{pmatrix},
\]
where $H_n$ are given in Lemma~\ref{lemma_H_k}:
\[
H_n = e^{in\varphi} \cdot (-1)^n \prod\limits_{m=0}^{n-1} \dfrac{\cos(m\varphi)}{\sin ((m+1)\varphi)}.
\]
Now, taking the separation into account, we use \eqref{Q_separated_assumption} and Similarly to Lemma~\ref{main_lemma_odd} derive
\begin{align*}
\det \begin{bmatrix}
\widetilde{\mathcal{Q}}_0 \mathcal{B}^\star \mathcal{R}^\star & \widetilde{\mathcal{Q}}_1 \mathcal{B}^\star \mathcal{R}^\star \\
\begin{array}{cc}
\mymathbb{L}_{\ell-1} & \mymathbb{0}^\star_{\ell}
\end{array}
 & \begin{array}{cc}
\mymathbb{0}_{\ell-1} & \mymathbb{0}^\star_{\ell}
\end{array} \\
\begin{array}{cc}
\mymathbb{0}_{\ell-1} & \mymathbb{0}^\star_{\ell}
\end{array} & \begin{array}{cc}
\mymathbb{L}_{\ell-1} & \mymathbb{0}^\star_{\ell}
\end{array} \\
\end{bmatrix}
& = -\det \left( 
B_0 \mathcal{B}^\star\mathcal{R}^\star \begin{bmatrix}
\mymathbb{0}^\star_{\ell} \\
\mymathbb{1}_\ell
\end{bmatrix}
\right)
\cdot
\det \left( 
B_1 \mathcal{B}^\star\mathcal{R}^\star \begin{bmatrix}
\mymathbb{0}^\star_{\ell} \\
\mymathbb{1}_\ell
\end{bmatrix}
\right) \\
& = -\det \left( 
B_0 \mathcal{B}\mathcal{R} \begin{bmatrix}
\mymathbb{0}_{\ell} \\
\mymathbb{1}_\ell
\end{bmatrix}
\right)
\cdot
\det \left( 
B_1 \mathcal{B}\mathcal{R} \begin{bmatrix}
\mymathbb{0}_{\ell} \\
\mymathbb{1}_\ell
\end{bmatrix}
\right),
\end{align*}
where $\mathcal{B}\mathcal{R}$ is defined in \eqref{BR_def}.
Note that the last equality holds because the first column of $\mathcal{B}\mathcal{R}$ is multiplied with the first zero row of $\mymathbb{0}_{\ell}$.
Note also that these are exactly the same determinants as in Lemma~\ref{main_lemma_odd}, and the rest of the proof needs no changes.
\end{proof}

Since the determinants are exactly the same, the formula for $\mathcal D(\alpha)$ in Lemma~\ref{lemma_odd_D_nonzero} holds.

The statement and the proof of Theorem~\ref{thm:main} require minor changes again.

\begin{theorem}\label{thm:main_even_1}
Let $\alpha>1$ and $\ell\divisible 2$. Then the eigenvalues of the problem \eqref{main_eq_above_1} supplemented by (almost) separated
boundary conditions have the following asymptotics as $m\to\infty$:
\[
\lambda_{m+k_\alpha} = \sin \frac{\pi\alpha}{2}\, \Gamma(3-\alpha) \left( \pi m - \dfrac{7-\alpha}{4}\pi - \dfrac{\varkappa - \ell(\ell-1)}{2\ell+1-\alpha}\pi + m^{-1}r_m(\alpha) \right)^{\alpha - 2\ell - 1}
\]
for some $k_\alpha\in\mathbb{Z}$, where $\varkappa$ is given by \eqref{eq:kappa_def} and $r_m(\alpha)$ are uniformly bounded in $m$ and $\alpha\in[1, \alpha_0]$ for any $\alpha_0\in(1,2)$.
\end{theorem}
\begin{proof}
The proof of Theorem \ref{thm:main} remains unchanged up to formula \eqref{eq:2gamma0_equals}, where we re-calculate
\[
\aligned
2\gamma_0(\widetilde{\nu}) &= \widetilde{\nu} + 2 \arg (X_0(i)) = \widetilde{\nu} + 2 \arg \Big(e^{i\frac{\pi}{2}} X_c(i)\Big) \\
{} &= \widetilde{\nu} +\pi + \dfrac{\theta_0(0+)}{2} = \widetilde{\nu} + \dfrac{7-\alpha}{4}\pi.
\endaligned
\]
That is the only change to the proof, and the corresponding change in the statement is evident.
\end{proof}

Theorem~\ref{thm_k_alpha_constant} applies with no changes as well.
\medskip

In the current case, from \cite[Theorem 7.1]{NazNik} we derive $k_1 = -\frac{\ell}{2}-1$, and therefore the statement of Theorem~\ref{thm:mainest} for $\alpha>1$ and $\ell\divisible 2$ follows from Theorems~\ref{thm:main_even_1} and \ref{thm_k_alpha_constant} adapted to the case $\alpha>1$. The statement of Remark \ref{remark_about_nu_zero} holds in this case as well.

\begin{appendices}

\section{Properties of $X_c$}\label{app_X_c}
Recall that by the definition \eqref{Xc_def} we have
\[
X_{c}(z) = \exp \left( \Theta_0(z) \right),  \quad \Theta_0(z) = \dfrac{1}{\pi} \int\limits_0^\infty \dfrac{\theta_0(\tau)}{\tau-z} d\tau,
\]
where $\theta_0$ is defined in \eqref{theta_0_def} for $\alpha<1$ and in \eqref{theta_0_def_1} for $\alpha>1$.

\begin{lemma}\label{arg_X_c}
We can explicitly calculate
\[
\arg( X_c(i) ) = \theta_0(0+)/4.
\]
Recall that the value $\theta_0(0+)$ is given in \eqref{theta_0_plus} for $\alpha<1$ and in \eqref{theta_0_plus_1} for $\alpha>1$.
\end{lemma}
\begin{proof}
The proof follows the same steps as \cite[Lemma 5.5]{ChiganskyKleptsyna} with minimal amendments for generalization. We note that
\[
\Im(\Theta_0(i)) = \dfrac{1}{\pi} \int\limits_0^\infty \dfrac{\theta_0(\tau)}{\tau^2+1} d\tau = \dfrac{1}{\pi} \int\limits_0^1 \dfrac{\theta_0(u) + \theta_0(u^{-1})}{u^2+1} du.
\]
By \eqref{theta_def} and \eqref{Lambda_plus_def} we have
\begin{align*}
&\theta_0(u) + \theta_0(u^{-1}) = \arg \left[ \Lambda^+(u\nu)\Lambda^+(u^{-1}\nu) \right] \\
{} = &\arg \left[ \left(1 - (-1)^\ell u^{\alpha-2\ell-1} e^{ i\pi \frac{1-\alpha}{2}}\right)\left(1 - (-1)^\ell u^{-\alpha+2\ell+1} e^{ i\pi \frac{1-\alpha}{2}}\right) \right] \\
{} = &\arg \left[ (-1)^{\ell+1} e^{ i\pi \frac{1-\alpha}{2}}\left(1 - (-1)^\ell u^{\alpha-2\ell-1} e^{ i\pi \frac{1-\alpha}{2}}\right)\left(1 - (-1)^\ell u^{\alpha-2\ell-1} e^{ i\pi \frac{\alpha-1}{2}}\right) \right] \\
{} = &\arg \left[ (-1)^{\ell+1} e^{ i\pi \frac{1-\alpha}{2}} \right] = \arg \left[ e^{ i\pi \frac{2\ell + 3 -\alpha}{2}} \right].
\end{align*}
Due to \eqref{theta_0_plus} for $\alpha<1$ and \eqref{theta_0_plus_1} for $\alpha > 1$, the latter expression calculates as
$\theta_0(0+)$.
Hence,
\[
\arg( X_c(i) ) = \Im(\Theta_0(i)) = \dfrac{\theta_0(0+)}{\pi} \int\limits_0^1 \dfrac{1}{u^2+1} du = \dfrac{\theta_0(0+)}{4}.
\]
\end{proof}

\begin{lemma}\label{lemma_X_0_ratio}
For all $k=0,\ldots, \mathfrak{n}$, the ratios 
\begin{equation}\label{eq:lemma_X_0_ratio}
\left|\frac{X_0(-\mathcal{S}_k)}{X_0(\mathcal{S}_k)}\right| \leqslant C, \qquad \left|\frac{X_0(\mathcal{S}_{-k})}{X_0(-\mathcal{S}_{-k})}\right| \leqslant C,
\end{equation}
are bounded uniformly with respect to $\alpha\in[\alpha_0, 1)$ and $\alpha\in(1, 2-\alpha_0]$ for $\alpha_0\in(0,1)$.
\end{lemma}
\begin{proof}
First, we prove that
\begin{equation}\label{eq:X_0_estimate}
 |\ln X_0(z)| \leqslant C |\Im(z)|^{-1}, \quad \Im(z) \neq 0.
\end{equation}
Indeed, due to the definition \eqref{theta_0_def} of $\theta_0(t)$ we can estimate
\[
|\theta_0(s)| \leqslant \dfrac{C}{s^{2\ell+1-\alpha}}
\]
for sufficiently large $s$, where $C$ does not depend on $\alpha$. Therefore, we estimate
\[
\left|\int\limits_0^\infty \dfrac{\theta_0(s)}{s-z}\,ds\right| \leqslant \dfrac{C}{|\Im(z)|}.
\]

We prove the first estimate in \eqref{eq:lemma_X_0_ratio}, the second is similar.
For $\alpha>1$ with all $\ell$ or $\alpha<1$ with odd $\ell$, we have $\arg \mathcal{S}_k\geqslant \frac{\pi}{4\ell-2}$ (Similarly to \eqref{eq:root_arg_estimate}), therefore, $\Im \;\mathcal S_k$ is separated from zero uniformly in $\alpha$. Thus, using \eqref{eq:X_0_estimate} gives the necessary estimates.

In the case $\alpha<1$ with even $\ell$, the root $\mathcal S_{\mathfrak n}$ approaches $1$ as $\alpha\to 1$, so we need a different derivation. In this case, due to \eqref{h0_definition}, we have
\[
\left|\frac{X_0(-t)}{X^+_0(t)}\right| = \exp(-\mathcal I(t)), \quad t\in\mathbb{R}_+,
\]
where $\mathcal I(t)$ is defined in \eqref{eq_I(t)}. As is noted in the proof of Lemma~\ref{lemma_h_0}, $\mathcal I(t) > 0$ in this case. Therefore,
\[
\left|\frac{X_0(-t)}{X^+_0(t)}\right| \leqslant 1, \quad \left|\frac{X_0(-it)}{X_0(it)}\right| = 1, \qquad t\in\mathbb{R}_+.
\]
Moreover, $\frac{X_0(-z)}{X_0(z)}$ is analytic in the first quadrant, remains bounded
as $z\to0$ due to \eqref{X_0_conditions}, and
$\frac{X_0(-z)}{X_0(z)}\to-1$ as $z\to\infty$ due to \eqref{X0_def} with \eqref{X_c_asymp}. By the maximum principle, this concludes the proof.
\end{proof}

\subsection{Asymptotics for $\alpha<1$}
\label{app:X_c_asymp_below_1}
Note that by the definition \eqref{theta_0_def} we have
\[
\theta_0(t) \sim (-1)^{\ell+1} \sin\left(\dfrac{1-\alpha}{2}\pi\right)  t^{\alpha-2\ell-1}, \qquad t\to\infty,
\]
therefore it is possible to write the asymptotic expansion
\begin{equation}\label{Gamma_0_asymp}
\Theta_0(z) = \dfrac{1}{\pi} \int\limits_0^\infty \dfrac{\theta_0(\tau)}{\tau-z} d\tau = -\sum_{r=0}^{2\ell-1} \mathfrak{b}_r z^{-r-1} + o(z^{-2\ell}), \qquad z\to\infty,
\end{equation}
where
\begin{equation}\label{b_r_definition}
\mathfrak{b}_r = \dfrac{1}{\pi} \int\limits_0^\infty \tau^r \theta_0(\tau) d\tau, \qquad r=0,1,\ldots,2\ell-1.
\end{equation}
Coefficients $\mathfrak{b}_r$ can be calculated explicitly. By \eqref{theta_0_def} we have
\begin{align*}
\mathfrak{b}_r &= (-1)^{\ell+1} \dfrac{1}{\pi} \int\limits_0^\infty \tau^r \arccot \left( \dfrac{(-1)^{\ell+1}\cos(\frac{1-\alpha}{2}\pi) + \tau^{2\ell+1-\alpha}}{\sin(\frac{1-\alpha}{2}\pi)} \right) d\tau.
\end{align*}
Changing the variable $s = \tau^{2\ell+1-\alpha}$, we obtain
\begin{align*}
\mathfrak{b}_r &= (-1)^{\ell+1} \dfrac{1}{\pi} \int\limits_0^\infty \frac{s^{\frac{r+1}{2\ell+1-\alpha}-1}}{2\ell+1-\alpha}  \arccot \left( \dfrac{(-1)^{\ell+1}\cos(\frac{1-\alpha}{2}\pi) + s}{\sin(\frac{1-\alpha}{2}\pi)} \right) ds \\
{} &=  \dfrac{(-1)^{\ell+1}}{\pi(r+1)} \int\limits_0^\infty \Big(s^{\frac{r+1}{2\ell+1-\alpha}}\Big)' \arccot \left( \dfrac{(-1)^{\ell+1}\cos(\frac{1-\alpha}{2}\pi) + s}{\sin(\frac{1-\alpha}{2}\pi)} \right) ds.
\end{align*}
Integrating by parts we arrive at
\begin{align*}
\mathfrak{b}_r &= \dfrac{(-1)^{\ell+1}\sin(\frac{1-\alpha}{2}\pi) }{\pi(r+1)} \int\limits_0^\infty \dfrac{s^{\frac{r+1}{2\ell+1-\alpha}}}{((-1)^{\ell+1}\cos(\frac{1-\alpha}{2}\pi) +  s)^2 + \sin^2(\frac{1-\alpha}{2}\pi)} ds.
\end{align*}
Note that due to \eqref{theta_0_plus} we have
\begin{align*}
\sin(\theta_0(0+)) &= (-1)^{\ell+1} \sin(\tfrac{1-\alpha}{2}\pi),\\
\cos(\theta_0(0+)) &= (-1)^{\ell+1} \cos(\tfrac{1-\alpha}{2}\pi),
\end{align*}
thus we derive
\begin{equation}\label{eq:b_r_through_theta_0_plus}
\mathfrak{b}_r = \dfrac{\sin(\theta_0(0+)) }{\pi(r+1)} \int\limits_0^\infty   \dfrac{s^{\frac{r+1}{2\ell+1-\alpha}}}{s^2 +  2s\cos(\theta_0(0+)) + 1}  ds.
\end{equation}
Using the integral \cite[3.252.12]{Ryzhik} 
we calculate
\begin{equation}\label{eq:b_r_explicit_through_theta_0_plus}
\aligned
\mathfrak{b}_r 
{} &= \dfrac{\sin\Big(\frac{r+1}{2\ell+1-\alpha}\theta_0(0+)\Big)}{(r+1)\sin\Big(\frac{r+1}{2\ell+1-\alpha}\pi\Big)}, \qquad r < 2\ell-\alpha.
\endaligned
\end{equation}
From \eqref{theta_0_plus} it is clear that the signs of $\mathfrak{b}_r$ and $\theta_0(0+)$ coincide. 

Now we express $\mathfrak{b}_r$ using the angle $\varphi$ defined in \eqref{eq:varphi_def} (this expression will be used in Appendix~\ref{app_A}). We expand the numerator
\begin{align*}
\sin\Big(\tfrac{r+1}{2\ell+1-\alpha}\theta_0(0+)\Big) &= \sin\left(\dfrac{(r+1)(-\alpha+(-1)^{\ell+1})}{2\ell+1-\alpha}\cdot\dfrac{\pi}{2}\right) \\
  &= \sin\left((r+1)\dfrac{\pi}{2} - \dfrac{(r+1)(2\ell+1 +(-1)^{\ell})}{2\ell+1-\alpha}\cdot\dfrac{\pi}{2}\right) \\
 &= \cos\left(\dfrac{r}{2}\pi - (r+1)\Big(\ell + \tfrac{1 + (-1)^{\ell}}{2}\Big)\varphi\right).
\end{align*}
Note that due to the definition \eqref{Lambda_zeroes} of $\mathfrak{n}$, we can express $\ell + \tfrac{1 + (-1)^{\ell}}{2} = 2\mathfrak{n} + 1$.
Thus we arrive at the explicitly calculated values of $\mathfrak{b}_r$:
\begin{equation}\label{br_explicit}
\mathfrak{b}_r = \dfrac{\cos\left(\dfrac{r}{2}\pi - (r+1) (2\mathfrak{n}+1)\varphi\right)}{(r+1)\sin\left((r+1)\varphi\right)}.
\end{equation}

From \eqref{Gamma_0_asymp} we derive the expansion
\begin{equation}\label{X_c_asymp}
X_{c}(z) = \exp \left( \Theta_0(z) \right) \underset{z\to\infty}{\sim} \sum_{k=0}^{2\ell-1} \beta_k z^{-k} + O(z^{-2\ell}), \quad \beta_0 = 1.
\end{equation}
The coefficients $\beta_k$ are related to $\mathfrak{b}_r$ via the Newton's identities (see Lemma~\ref{lemma_Newtons_identities} in Appendix~\ref{app_A}) and that relation is sufficient for the explicit calculation of $H_n$ (see formula in Lemma~\ref{lemma_H_k}). Note also that the $O(z^{-2\ell})$ estimate in \eqref{X_c_asymp} comes from disregarding the last term $\mathfrak{b}_{2\ell-1}z^{-2\ell}$ in \eqref{Gamma_0_asymp}.

\subsection{Asymptotics for $\alpha>1$}
\label{app:X_c_asymp_above_1}
Since $\theta_0(t)=O(t^{\alpha-2\ell-1})$ as $t\to  \infty$ by \eqref{theta_0_def_1}, we have analogously to \eqref{Gamma_0_asymp}
\begin{equation}\label{Gamma_0_asymp_1}
\Theta_0(z) =\frac 1\pi\int\limits_0^\infty \frac{\theta_0(t)}{t-z}dt = 
-  \sum_{r=0}^{2\ell -2} \mathfrak{b}_r z^{-r-1}+ o(z^{-2\ell+1}) \end{equation}
with the coefficients $\mathfrak{b}_r$ (up to $r=2\ell-2$) defined in \eqref{b_r_definition}.

Coefficients $\mathfrak{b}_r$ can be calculated explicitly similarly to the previous case. By \eqref{theta_0_def_1} we have
\begin{align*}
\mathfrak{b}_r &= (-1)^{\ell} \dfrac{1}{\pi} \int\limits_0^\infty \tau^r \arccot \left( \dfrac{(-1)^{\ell+1}\cos(\frac{\alpha-1}{2}\pi) + \tau^{2\ell+1-\alpha}}{\sin(\frac{\alpha-1}{2}\pi)} \right) d\tau.
\end{align*}
Changing the variable $s = \tau^{2\ell+1-\alpha}$
and integrating by parts we arrive at
\begin{align*}
\mathfrak{b}_r &= \dfrac{(-1)^{\ell}\sin(\frac{\alpha-1}{2}\pi) }{\pi(r+1)} \int\limits_0^\infty \dfrac{s^{\frac{r+1}{2\ell+1-\alpha}}}{((-1)^{\ell+1}\cos(\frac{\alpha-1}{2}\pi) +  s)^2 + \sin^2(\frac{\alpha-1}{2}\pi)} ds.
\end{align*}
Note that due to \eqref{theta_0_plus_1} we have
\begin{align*}
\sin(\theta_0(0+)) &= (-1)^{\ell} \sin(\tfrac{\alpha-1}{2}\pi),\\
\cos(\theta_0(0+)) &= (-1)^{\ell+1} \cos(\tfrac{\alpha-1}{2}\pi),
\end{align*}
thus we derive \eqref{eq:b_r_through_theta_0_plus} and thus \eqref{eq:b_r_explicit_through_theta_0_plus}.

Similarly to the previous case, we expand the numerator in \eqref{eq:b_r_explicit_through_theta_0_plus} to obtain
\begin{align*}
\sin\Big(\tfrac{r+1}{2\ell+1-\alpha}\theta_0(0+)\Big) 
 &= \cos\left(\dfrac{r}{2}\pi - (r+1)\Big(\ell - \tfrac{1 + (-1)^{\ell}}{2}\Big)\varphi\right).
\end{align*}
Note that due to \eqref{Lambda_zeroes}, in this case we can express \mbox{$\ell - \tfrac{1 + (-1)^{\ell}}{2} = 2\mathfrak{n} + 1$}.
Thus we again arrive at the explicit formula \eqref{br_explicit}.

From \eqref{Gamma_0_asymp_1} we derive the expansion
\begin{equation}\label{X_c_asymp_1}
X_{c}(z) = \exp \left( \Theta_0(z) \right) \underset{z\to\infty}{\sim} \sum_{k=0}^{2\ell-1} \beta_k z^{-k} + o(z^{-2\ell+1}), \quad \beta_0 = 1.
\end{equation}
Note that here we do not have the $\mathfrak{b}_{2\ell-1}z^{-2\ell}$ term to disregard, so the remainder estimate is weaker. 

\section{Newton's identities and proof of Lemma \ref{lemma_H_k}}\label{app_A}

\begin{lemma}\label{lemma_Newtons_identities}
Let $\sigma_j = \sigma_j(x_1, x_2, \ldots, x_n)$ be the elementary symmetric polynomials, i.e.
\[
\sigma_j = \sum\limits_{1\leq k_1 < k_2 < \ldots < k_j \leq n } x_{k_1}x_{k_2}\ldots x_{k_j},
\]
and $p_r = p_r(x_1, x_2, \ldots, x_n)$ be the power sums
\[
p_r = \sum\limits_{k=1}^{n} x_k^r.
\] 
Then the following identity for generating functions holds:
\[
\sum\limits_{j=0}^n (-1)^j \sigma_j z^j = \exp\left( - \sum\limits_{r=1}^\infty \dfrac{p_r}{r} z^r  \right).
\] 
\end{lemma}
\begin{proof}
This lemma follows from Newton's identities (see \cite{MacDonald}), but for the benefit of the reader we provide the short proof here. It is easy to see that
\begin{equation}\label{app_a_eq1}
\sum\limits_{j=0}^n (-1)^j \sigma_j z^j = \prod\limits_{k=1}^n (1 - x_k z).
\end{equation}
It is also easy to see that
\[
\dfrac{d}{dz} \sum\limits_{r=1}^\infty \dfrac{p_r}{r} z^r = \sum\limits_{r=0}^\infty p_{r+1} z^r = \sum\limits_{k=1}^n \sum\limits_{r=0}^\infty x_k^{r+1} z^r = \sum\limits_{k=1}^n \dfrac{x_k}{1 - x_k z} = -\sum\limits_{k=1}^n \dfrac{d}{dz} \ln(1 - x_kz),
\]
thus
\begin{equation}\label{app_a_eq2}
-\sum\limits_{r=1}^\infty \dfrac{p_r}{r} z^r = \ln \prod\limits_{k=1}^n (1-x_kz).
\end{equation}
Combining relations \eqref{app_a_eq1} and \eqref{app_a_eq2} we arrive at the assertion.
\end{proof}

\begin{proof}[Proof of Lemma \ref{lemma_H_k}]
We prove the lemma for all necessary cases, for $\alpha<1$ as well as $\alpha>1$, and both for \mbox{$\ell \notdivisible 2$} as well as $\ell\divisible 2$. Due to definition \eqref{eq:H_n_convolution} (and similar representations of $H_k$ in other cases) we have
\begin{equation}\label{lemma_H_k_eq1}
\sum\limits_{j=0}^{2\ell-1} H_j z^j = \left( \sum\limits_{j=0}^{2\ell-1} \beta_j z^j \right)\cdot \left( \sum\limits_{j=0}^{2\ell-1} (-1)^j \sigma_j z^j \right) + O(z^{2\ell}), \quad z\to 0
\end{equation}
(recall that $\sigma_j = 0$ for all $j>2\mathfrak n+1$). 

According to \eqref{X_c_asymp} (or \eqref{X_c_asymp_1}) and \eqref{Gamma_0_asymp} with change of variable $z\to z^{-1}$, the first multiplier in \eqref{lemma_H_k_eq1} can be represented as
\begin{equation}\label{eq:lemma3_exponent_1}
\sum\limits_{j=0}^{2\ell-1} \beta_j z^j = \exp\left( -\sum\limits_{r=1}^{2\ell-1} \mathfrak{b}_{r-1} z^{r} \right) + o(z^{2\ell-1}), \quad z\to 0.
\end{equation}
The second multiplier we transform using Lemma \ref{lemma_Newtons_identities}:
\begin{equation}\label{eq:lemma3_exponent_2}
\sum\limits_{j=0}^{2\ell-1} (-1)^j \sigma_j z^j = \sum\limits_{j=0}^{2\mathfrak n + 1} (-1)^j \sigma_j z^j = \exp\left( - \sum\limits_{r=1}^\infty \dfrac{p_r}{r} z^r  \right),
\end{equation}
where $p_r$ are the sums of $r$-th degrees:
\[
p_r = p_r(\mathfrak{S}_\pm) = p_r(\mathcal{S}_1, \ldots, \mathcal{S}_{\mathfrak n}, \overline{\mathcal{S}}_1, \ldots, \overline{\mathcal{S}}_{\mathfrak n},\pm i) = (\pm i)^r + \sum\limits_{j=1}^{\mathfrak n} \left(\mathcal{S}_{j}^r + \overline{\mathcal{S}}_{j}^{\,r} \right).
\]
Substituting two exponential representations \eqref{eq:lemma3_exponent_1} and \eqref{eq:lemma3_exponent_2} into the relation \eqref{lemma_H_k_eq1} we obtain
\begin{equation}\label{lemma2_H_j_exponential}
\sum\limits_{j=0}^{2\ell-1} H_j z^j 
= \exp\left( - \sum\limits_{r=1}^{2\ell-1} \left(r\mathfrak{b}_{r-1}+ p_r\right) \dfrac{z^{r}}{r}  \right) + O(z^{2\ell}), \quad z\to 0.
\end{equation}
Recall (see \eqref{eq:varphi_def}) that 
\[
\mathcal{S}_j = \exp\left( i\left(\dfrac{\pi}{2} - 2 j \varphi\right)  \right), \qquad j\in\left[ -\mathfrak{n}, \mathfrak{n} \right],
\]
thus
\[
\mathcal{S}_{j}^r = \exp\left( i\left(\dfrac{\pi}{2}r - 2rj\varphi\right)  \right), \quad
\mathcal{S}_{j}^r + \overline{\mathcal{S}}_{j}^{\,r} = 2\cos\left(\dfrac{\pi}{2}r - 2rj\varphi\right).
\]
Denote $\phi := r\varphi$ and let's study the coefficients of the sum in \eqref{lemma2_H_j_exponential}. Due to \eqref{br_explicit} we rewrite
\[
r \mathfrak{b}_{r-1} + p_{r} = \dfrac{\cos \left(\dfrac{\pi}{2}(r-1) - (2\mathfrak n+1)\phi\right)}{\sin \phi} + (\pm i)^{r} + \sum\limits_{j=1}^{\mathfrak n} 2 \cos \left( \dfrac{\pi}{2}r - 2j\phi \right)
\]
\[
{}= \dfrac{\cos \left(\dfrac{\pi}{2}(r-1) - (2\mathfrak n+1)\phi\right) + (\pm i)^{r}\sin \phi +  2\sin \phi \sum\limits_{j=1}^{\mathfrak n} \cos \left( \dfrac{\pi}{2}r - 2j\phi \right)}{\sin\phi}.
\]
Note that
\[
2 \sin\phi \cos \left( \dfrac{\pi}{2}r - 2j\phi \right)  = \sin \left( \dfrac{\pi}{2}r - (2j-1)\phi \right) - \sin \left( \dfrac{\pi}{2}r - (2j+1)\phi \right) {}
\]
\[
{}= \cos \left( \dfrac{\pi}{2}(r - 1) - (2j-1)\phi \right) - \cos \left( \dfrac{\pi}{2}(r - 1) - (2j+1)\phi \right).
\]
Thus the sum simplifies greatly: 
\begin{align*}
 2\sin\phi \sum\limits_{j=1}^{\mathfrak n} &\cos \left( \dfrac{\pi}{2}r - 2j\phi \right) = {} \\
&\cos \left( \dfrac{\pi}{2}(r - 1) - \phi \right) - \cos \left( \dfrac{\pi}{2}(r - 1) - (2\mathfrak n+1)\phi \right),
\end{align*}
and we obtain
\begin{align*}
&r \mathfrak{b}_{r-1} + p_{r} = {} \\
&\dfrac{1}{\sin\phi} \left(\cos\left( \dfrac{\pi}{2}(r-1) - \phi \right) + (\pm i)^r \sin\phi \right) = \begin{cases}
 \dfrac{(-1)^{(r-1)/2}e^{\pm i\phi}}{\sin\phi} , &r \not\divisible 2, \\
0, &r \divisible 2.
\end{cases}
\end{align*}
Hence \eqref{lemma2_H_j_exponential} rewrites as
\[
\sum\limits_{j=0}^{2\ell-1} H_j z^j = \exp\left( - \sum\limits_{r=0}^{\ell-1} \dfrac{(-1)^{r}(e^{\pm i\varphi}z)^{2r+1}}{(2r+1)\sin\left((2r+1)\varphi\right)}   \right) + O(z^{2\ell}), \quad z\to 0.
\]
We define $E_j \in \mathbb{R}$ via the relation
\begin{equation}\label{exponent_for_E_j}
\exp\left( - \sum\limits_{r=0}^{\ell-1}\dfrac{(-1)^{r}z^{2r+1}}{(2r+1)\sin\left((2r+1)\varphi\right)}   \right) =: \sum\limits_{j=0}^{2\ell-1} E_j z^j + O(z^{2\ell}), \quad z\to 0, 
\end{equation}
Therefore
\[
H_j = E_j e^{\pm ij\varphi}, \quad j = 0, \ldots, 2\ell-1.
\]
In order to calculate $E_j$ explicitly, denote
\begin{align*}
f(z) &= - \sum\limits_{r=0}^{\infty}\dfrac{(-1)^{r}z^{2r+1}}{(2r+1)\sin\left((2r+1)\varphi\right)}, \\
E(z) &= \exp f(z) = \sum\limits_{j=0}^{\infty} E_j z^j.
\end{align*}
Note that
\[
f(ze^{i\varphi}) = - \sum\limits_{r=0}^{\infty}\dfrac{\cos((2r+1)\varphi) + i\sin((2r+1)\varphi)}{(2r+1)\sin\left((2r+1)\varphi\right)} \cdot (-1)^{r} z^{2r+1},
\]
and therefore
\[
\Im f(ze^{i\varphi}) = -\sum\limits_{r=0}^{\infty}\dfrac{(-1)^{r}z^{2r+1}}{2r+1} = -\arctan(z).
\]
On the other hand,
\[
E(ze^{i\varphi}) = \sum\limits_{j=0}^{\infty} E_j z^j (\cos(j\varphi) + i\sin(j\varphi)),
\]
thus
\[
\dfrac{\sum\limits_{j=0}^{\infty} E_j z^j \sin(j\varphi)}{\sum\limits_{j=0}^{\infty} E_j z^j \cos(j\varphi)} = \dfrac{\Im \,E(ze^{i\varphi})}{\Re \,E(ze^{i\varphi})} = \tan \arg E(ze^{i\varphi}) = \tan \Im f(ze^{i\varphi}) = -z.
\]
From this we obtain
\[
\sum\limits_{j=1}^{\infty} E_j z^j \sin(j\varphi) = -\sum\limits_{j=1}^{\infty} E_{j-1} z^{j} \cos((j-1)\varphi),
\]
therefore
\[
E_{n+1} = -\dfrac{\cos(n\varphi)}{\sin ((n+1)\varphi)}\,E_n,
\]
and formula \eqref{eq:lemma3_main_eq} is proved. 
\end{proof}

\section{Analysis of equations \eqref{tilda_S_D_equations} and their solutions}
\label{appLemma1}

\begin{proposition}
\label{prop:I_derivative_pv}
Let 
\begin{equation}
\label{eq_I(t)}    
\mathcal{I}(t) := \frac{1}{\pi}\int\limits_0^\infty \theta'_0(s)\ln\dfrac{|s+t|}{|s-t|}\, ds.
\end{equation}
Then for all $t>0$
\[
\mathcal{I}'(t) = \frac{1}{\pi}\,P.V.\int\limits_0^\infty \theta'_0(s)\dfrac{2s}{s^2-t^2}\,ds.
\]
\end{proposition}
\begin{proof}
Let us consider $t\in[t_0, t_1]\subset \mathbb{R}_+$  and write
\[
J(t) = \lim\limits_{\varepsilon\to 0} \left( \int\limits_0^{t-\varepsilon} + \int\limits_{t+\varepsilon}^\infty\right) \theta'_0(s)\ln |s-t|\, ds  =: \lim\limits_{\varepsilon\to 0} J_\varepsilon(t).
\]
Due to Leibniz Integral rule we calculate
\[
\dfrac{\partial}{\partial t} \int\limits_0^{t-\varepsilon} \theta'_0(s)\ln (t-s)\, ds = \int\limits_0^{t-\varepsilon} \theta'_0(s)\dfrac{1}{t-s}\, ds + \theta'_0(t-\varepsilon)\ln\varepsilon,
\]
\[
\dfrac{\partial}{\partial t} \int\limits_{t+\varepsilon}^\infty \theta'_0(s)\ln(s-t)\, ds = \int\limits_{t+\varepsilon}^\infty \theta'_0(s)\dfrac{1}{t-s}\, ds - \theta'_0(t+\varepsilon)\ln\varepsilon.
\]
The sum of the last terms is estimated as
\[
|\theta'_0(t-\varepsilon)\ln\varepsilon - \theta'_0(t+\varepsilon)\ln\varepsilon| \leqslant 2\sup\limits_{[t_0-\varepsilon, t_1+\varepsilon]}|\theta''_0(t)|\cdot \varepsilon |\ln\varepsilon|.
\]
Additionally, we estimate 
\[
\left|P.V.\int\limits_{t-\varepsilon}^{t+\varepsilon} \theta'_0(s) \dfrac{1}{t-s}\, ds\right| \leqslant 2\sup\limits_{[t_0-\varepsilon, t_1+\varepsilon]}|\theta''_0(t)|\varepsilon.
\]
Therefore,
\[
\left| \dfrac{\partial}{\partial t} J_\varepsilon(t) - P.V.\int\limits_{0}^{\infty} \theta'_0(s) \dfrac{1}{t-s}\, ds \right| \leqslant 2\sup\limits_{[t_0-\varepsilon, t_1+\varepsilon]}|\theta''_0(t)|\cdot \varepsilon (1+|\ln\varepsilon|)
\]
is estimated uniformly and tends to zero as $\varepsilon\to 0$. Thus, we can pass to the limit and obtain
\[
J'(t) = P.V.\int\limits_{0}^{\infty} \theta'_0(s) \dfrac{1}{t-s}\, ds.
\]
Since
\[
\mathcal{I}'(t) = \frac{1}{\pi}\int\limits_0^\infty \theta'_0(s)\dfrac{1}{t+s}\, ds - J'(t),
\]
this concludes the proof.
\end{proof}

We recall that the function $h_0(t)$ in the kernel of the integral operator $\mathcal{A}$ (see \eqref{tilda_S_D_equations}) is defined in \eqref{h0_definition} and can be represented as 
\[
h_0(t) = \sin(\theta_0(t))\exp \big(-\mathcal{I}(t)\big),
\]
where $\mathcal{I}(t)$ is defined in \eqref{eq_I(t)}. Further,
\begin{equation}
    \label{h_0'}
t h'_0(t) = t\theta'_0(t)\cos(\theta_0(t)) \exp(-\mathcal{I}(t)) - \sin(\theta_0(t))t\mathcal{I}'(t)\exp(-\mathcal{I}(t)).    
\end{equation}

\subsection{The case $\alpha<1$}
\label{appLemma1_below_1}

\begin{lemma}
\label{lemma_h_0}
The function $h_0$ satisfies
\[
\|h_0\|_\infty:=\sup\limits_{\mathbb{R}_+}|h_0(t)|\leqslant C <\infty, \qquad 
\|t h_0'(t)\|_\infty:=\sup\limits_{\mathbb{R}_+}|t h_0'(t)|\leqslant C <\infty,
\] 
uniformly in $\alpha\in[\alpha_0,1)$ for any $\alpha_0\in(0,1)$. 
\end{lemma}

\begin{proof}
First, we investigate $\theta_0(t)$. Denote for simplicity 
\begin{equation}\label{eq:s_alpha_c_alpha_def}
\mathfrak{s}_\alpha = \left\vert\sin\left(\tfrac{\pi(1-\alpha)}{2}\right)\right\vert, \;\;
\mathfrak{c}_\alpha = (-1)^{\ell+1}\cos\left(\tfrac{\pi(1-\alpha)}{2}\right), \;\; \beta = 2\ell + 1 - \alpha. 
\end{equation}
Then from \eqref{theta_0_def} we have
\begin{equation}
\label{theta_0}
\aligned
\theta_0(t) &= (-1)^{\ell+1} \arccot \dfrac {v+\mathfrak{c}_\alpha}{\mathfrak{s}_\alpha}; &t\theta'_0(t)
&= (-1)^{\ell}\dfrac{\mathfrak{s}_\alpha\beta v}{\mathfrak{s}_\alpha^2 + (v+\mathfrak{c}_\alpha)^2}, 
\endaligned
\end{equation}
where $v=t^\beta$. So,
\begin{equation}
\aligned
\theta_0(t) = O(1) \quad\text{ as } t\to 0,& \qquad \theta_0(t) = O(t^{-\beta}) \quad\text{ as } t\to \infty,\\
\label{eq:theta_0_prime_asymp}
t\theta'_0(t) = O(t^{\beta}) \quad\text{ as } t\to 0, & \qquad t\theta'_0(t) = O(t^{-\beta}) \quad\text{ as } t\to \infty.
\endaligned
\end{equation}

Now let's look at $\mathcal{I}(t)$. It is easy to see that
\begin{equation}\label{eq:I_represented_via_g}
\mathcal{I}(t) = \frac{1}{\pi}\int\limits_0^\infty \Big((ts)\theta'_0(ts)\Big)g(s) \,ds, \qquad g(s)= \dfrac{1}{s}\ln\dfrac{|s+1|}{|s-1|}.
\end{equation}
Notice that function $g(s)$ is positive and integrable, since
\[
g(s) = \begin{cases}
    O(1) & \text{ as } s\to 0, \\
O(s^{-2}) & \text{ as }  s\to\infty, \\O(\ln|s-1|^{-1}) &  \text{ as } s\to 1, \end{cases} 
\]
while \eqref{eq:theta_0_prime_asymp} ensures boundedness of $t\theta'_0(t)$. 
By the Lebesgue Dominated Convergence theorem, $\mathcal{I}(t)$ is continuous and tends to zero as $t\to 0$ or  $t\to\infty$.  
Therefore, it is bounded. Moreover, its sign coincides with the sign of $t\theta'_0(t)$, that is, $\mathcal{I}(t)$ is negative for $\ell$ odd and positive for $\ell$ even. 

A simple analysis of the extrema shows
\[
\sup\limits_{\mathbb{R}_+} |t\theta'_0(t)| = \dfrac{\mathfrak{s}_\alpha\beta}{2(1+\mathfrak{c}_\alpha)}. 
\]
For  $\ell$ odd, we have $\max |t\theta'_0(t)|\leqslant \frac{\beta}{2}$. By \eqref{eq:I_represented_via_g}, $\mathcal{I}(t)$
is bounded uniformly in $\alpha\in(0,1)$, so is $h_0(t)$. 
Moreover, we can estimate
\[
|t\theta'_0(t)| \leqslant C \min\{t^{2\ell}, t^{-2\ell+1}\},
\]
where $C$ is uniform with respect to $\alpha\in(0,1)$. Therefore, $\mathcal{I}(t) = O(t^{2\ell})$ as $t\to 0$ uniformly in $\alpha$.

For $\ell$ even, the denominator $1+\mathfrak{c}_\alpha$ tends to zero as $\alpha\to 1$, therefore $\mathcal{I}(t)$ grows. However, in this case $\mathcal{I}(t) > 0$, therefore $\exp (-\mathcal{I}(t))\leqslant 1$ and $h_0(t)$ is still bounded uniformly in $\alpha$.

\medskip

To estimate derivatives we need a more refined analysis. Using Proposition~\ref{prop:I_derivative_pv} we write
\[
t\mathcal{I}'(t) = \frac{1}{\pi}P.V.\int\limits_0^\infty \theta'_0(s)\dfrac{2st}{s^2-t^2}\,ds = \frac{1}{\pi}P.V.\int\limits_0^\infty \dfrac{\mathfrak{s}_\alpha}{\mathfrak{s}_\alpha^2 + (u+\mathfrak{c}_\alpha)^2} \dfrac{2u^{\frac{1}{\beta}}v^{\frac{1}{\beta}}}{u^{\frac{2}{\beta}} - v^{\frac{2}{\beta}}}\, du,
\]
where $u=s^\beta$, $v = t^\beta$.

We claim that
\begin{equation}\label{eq:singularity_localized}
\dfrac{2u^{\frac{1}{\beta}}v^{\frac{1}{\beta}}}{u^{\frac{2}{\beta}} - v^{\frac{2}{\beta}}} = \dfrac{\beta v}{u - v} + O(1),
\end{equation}
where $O(1)$ is uniform with respect to 
$u$, $v$ and $\alpha$. Indeed,
\begin{equation}\label{eq:g-def}
\dfrac{2u^{\frac{1}{\beta}}v^{\frac{1}{\beta}}}{u^{\frac{2}{\beta}} - v^{\frac{2}{\beta}}} - \dfrac{\beta v}{u - v} =  \mathbf{g}(w):= \dfrac{2w^{\frac{1}{\beta}}}{w^{\frac{2}{\beta}} - 1} - \dfrac{\beta }{w - 1} ,
\end{equation}
where $w=u/v$. It is easy to see that
\[
\mathbf{g}(w) \to 0  \quad \text{as}\ \ w\to\infty, \qquad
\mathbf{g}(w) \to \beta, \quad \text{as}\ \ w\to0,
\]
and through the Taylor expansion as $w\to1$ we obtain
\[
\mathbf{g}(w) =
\dfrac{2w^{\frac{1}{\beta}}(w-1) - \beta (w^{\frac{2}{\beta}} - 1)}{(w^{\frac{2}{\beta}} - 1)(w-1)} = \dfrac{\frac{2(\beta-1)}{\beta}(w-1)^2 + o((w-1)^2)}{\frac{2}{\beta}(w-1)^2+ o((w-1)^2)}
\to \beta-1.
\]
Thus, $|\mathbf{g}(w)|$ is continuous and bounded on $\mathbb{R}_+$ with the upper bound depending only on $\beta$, and the claim \eqref{eq:singularity_localized} follows.
Therefore, we can write
\begin{align}
t\mathcal{I}'(t)= &\,\frac{1}{\pi}\, P.V.\int\limits_{-\infty}^\infty \dfrac{\mathfrak{s}_\alpha}{\mathfrak{s}_\alpha^2 + (u+\mathfrak{c}_\alpha)^2} \dfrac{\beta v}{u-v}\, du - \frac{1}{\pi}\!\int\limits_{-\infty}^0 \dfrac{\mathfrak{s}_\alpha}{\mathfrak{s}_\alpha^2 + (u+\mathfrak{c}_\alpha)^2} \dfrac{\beta v}{u-v}\, du\notag \\
+ & \,\frac{1}{\pi}\int\limits_{0}^\infty \dfrac{\mathfrak{s}_\alpha }{\mathfrak{s}_\alpha^2 + (u+\mathfrak{c}_\alpha)^2}\,\mathbf{g}(u/v)\, du=: I_1+I_2+I_3.\label{eq:tIprime_into_3_terms}
\end{align}
The estimates of the last two terms are evident:
\[
|I_2|\leqslant 
\frac{\beta}{\pi}\int\limits_{-\infty}^0 \dfrac{\mathfrak{s}_\alpha}{\mathfrak{s}_\alpha^2 + (u+\mathfrak{c}_\alpha)^2} \, du \leqslant \frac{\beta}{\pi} \int\limits_{-\infty}^\infty \dfrac{\mathfrak{s}_\alpha}{\mathfrak{s}_\alpha^2 + u^2}\, du = \beta;
\]
\[
|I_3|\leqslant 
\frac{C}{\pi}\int\limits_{0}^\infty\dfrac{\mathfrak{s}_\alpha}{\mathfrak{s}_\alpha^2 + (u+\mathfrak{c}_\alpha)^2} \, du \leqslant
\frac{C}{\pi} \int\limits_{-\infty}^\infty \dfrac{\mathfrak{s}_\alpha}{\mathfrak{s}_\alpha^2 + u^2}\, du = C.
\]
The main term is estimated using the exact formula 
(see \cite[Chapter XV, 15.1 (2), 15.1 (3) and 15.2 (11)]{Erdelyi}).
\begin{equation}\label{eq:I_1_estimate}
I_1=
\dfrac{\beta v}{\pi} P.V.\int\limits_{-\infty}^\infty \dfrac{\mathfrak{s}_\alpha}{\mathfrak{s}_\alpha^2 + (u+\mathfrak{c}_\alpha)^2} \dfrac{1}{u-v}\, du = -\dfrac{\beta v (v+\mathfrak{c}_\alpha)}{\mathfrak{s}_\alpha^2 + (v + \mathfrak{c}_\alpha)^2}.
\end{equation}
Summing all terms we arrive at

\begin{equation}
    \label{tI_'}
|t\mathcal{I}'(t)| \leqslant \dfrac{\beta t^\beta |t^\beta+\mathfrak{c}_\alpha|}{\mathfrak{s}_\alpha^2 + (t^\beta + \mathfrak{c}_\alpha)^2} + C.
\end{equation}

\paragraph{1. The case of $\ell$ odd.} In this case the first term in \eqref{h_0'} is uniformly bounded since $|t\theta'_0(t)|$ and $\mathcal{I}(t)$ are. To estimate the second term we recall that $\mathfrak{c}_\alpha$ is positive. Thus, \eqref{tI_'} gives
\[
|\sin(\theta_0(t)) t\mathcal{I}'(t) \exp(-\mathcal{I}(t))| \leqslant C \beta \dfrac{ t^\beta (t^{\beta}+\mathfrak{c}_\alpha)}{(t^\beta+\mathfrak{c}_\alpha)^2 } + C \leqslant C,
\]
and the statement of the lemma for odd $\ell$ follows.

\paragraph{2. The case of $\ell$ even.} Here, we need a more subtle estimate of $\mathcal{I}(t)$  from below.
Namely, we write
\[
\pi \mathcal{I}(t) = \int\limits_0^\infty \dfrac{\mathfrak{s}_\alpha\beta s^{\beta-1}}{\mathfrak{s}_\alpha^2 + (s^\beta+\mathfrak{c}_\alpha)^2}\ln\dfrac{|s+t|}{|s-t|}\, ds = \int\limits_0^\infty \dfrac{\mathfrak{s}_\alpha}{\mathfrak{s}_\alpha^2 + (u+\mathfrak{c}_\alpha)^2}\ln\dfrac{w^{\frac{1}{\beta}}+1}{|w^{\frac{1}{\beta}}-1|}\, du
\]
(we recall that $w=u/v$,  $u=s^\beta$, $v = t^\beta$). Since the function $w^{\frac{1}{\beta}}$ is concave,  
$\frac{|w^{\frac{1}{\beta}}-1|}{|w-1|}$ is  decreasing,
so we have
\[
\dfrac{|w^{\frac{1}{\beta}}-1|}{|w-1|}\leqslant 1 \quad\Longrightarrow\quad \dfrac{w^{\frac{1}{\beta}}+1}{|w^{\frac{1}{\beta}}-1|} \geqslant \frac{1}{|w-1|}=\dfrac{v}{|u-v|},\quad u, v >0.
\]
Thus,
\[
\pi \mathcal{I}(t) \geqslant 
\Big(\int\limits_{-\infty}^\infty - \int\limits_{-\infty}^{0}\Big) \dfrac{\mathfrak{s}_\alpha}{\mathfrak{s}_\alpha^2 + (u+\mathfrak{c}_\alpha)^2}\ln\dfrac{v}{|u-v|}\, du.
\]
For $u<0$ and $v>0$ we have $\ln\frac{v}{|u-v|}<0$. Therefore,
\begin{align*}
\pi \mathcal{I}(t) &\geqslant \int\limits_{-\infty}^\infty \dfrac{\mathfrak{s}_\alpha}{\mathfrak{s}_\alpha^2 + (u+\mathfrak{c}_\alpha)^2}\ln\dfrac{v}{|u-v|}\, du \\
{} & = \ln(v) \int\limits_{-\infty}^\infty \dfrac{\mathfrak{s}_\alpha}{\mathfrak{s}_\alpha^2 + (u+\mathfrak{c}_\alpha)^2}\, du - \int\limits_{-\infty}^\infty \dfrac{\mathfrak{s}_\alpha\ln|u-v|}{\mathfrak{s}_\alpha^2 + (u+\mathfrak{c}_\alpha)^2}\, du.
\end{align*}
The first integral here equals $\pi$. To evaluate the second one, we make the substitution $u+\mathfrak{c}_\alpha\mapsto u$ and split it to integrals over two semi-axes. This gives 
\begin{align*}
\pi \mathcal{I}(t) & \geqslant \pi \ln(v) - \int\limits_{-\infty}^0 \dfrac{\mathfrak{s}_\alpha\ln|u-v-\mathfrak{c}_\alpha|}{\mathfrak{s}_\alpha^2 + u^2}\, du - \int\limits_{0}^\infty \dfrac{\mathfrak{s}_\alpha\ln|u-v-\mathfrak{c}_\alpha|}{\mathfrak{s}_\alpha^2 + u^2}\, du \\
{} & = \pi \ln(v) - \int\limits_{0}^\infty \dfrac{\mathfrak{s}_\alpha\ln|u^2-(v+\mathfrak{c}_\alpha)^2|}{\mathfrak{s}_\alpha^2 + u^2}\, du.
\end{align*}
The last integral is evaluated explicitly using \cite[4.295.15]{Ryzhik} and we arrive at
\[
\mathcal{I}(t) \geqslant \ln(v) -\ln\sqrt{\mathfrak{s}_\alpha^2 +(v+\mathfrak{c}_\alpha)^2}.
\]
Therefore for even $\ell$ the following estimate holds:
\begin{equation}
\label{exp_I_t_lower_estimate}
\exp( - \mathcal{I}(t)) \leqslant \min\left(\dfrac{1}{t^\beta} \sqrt{\mathfrak{s}_\alpha^2 +(t^\beta+\mathfrak{c}_\alpha)^2}, 1\right).
\end{equation}

Now we can estimate terms in \eqref{h_0'} for even $\ell$. The first one is estimated via \eqref{theta_0} and \eqref{exp_I_t_lower_estimate}: 
\begin{align*}
|t\theta'_0(t)\cos(\theta_0(t)) \exp(-\mathcal{I}(t))| &\leqslant \dfrac{\mathfrak{s}_\alpha\beta t^\beta}{\mathfrak{s}_\alpha^2 + (t^\beta+\mathfrak{c}_\alpha)^2} \cdot \dfrac{\sqrt{\mathfrak{s}_\alpha^2 + (t^\beta+\mathfrak{c}_\alpha)^2}}{t^\beta} \\
{} &= \dfrac{ \mathfrak{s}_\alpha\beta}{\sqrt{\mathfrak{s}_\alpha^2 + (t^\beta+\mathfrak{c}_\alpha)^2}} \leqslant \beta.
\end{align*}

Further, from \eqref{exp_I_t_lower_estimate} and an elementary trigonometric identity
\begin{equation}
\label{eq:explicit_sin_theta_0}
|\sin(\theta_0(t))| = \dfrac{\mathfrak{s}_\alpha}{\sqrt{\mathfrak{s}_\alpha^2 + (t^\beta + \mathfrak{c}_\alpha)^2}},
\end{equation}
we obtain for even $\ell$
\[
|\sin(\theta_0(t)) \exp(-\mathcal{I}(t))| \leqslant \min\left(\dfrac{\mathfrak{s}_\alpha}{t^\beta}, 1\right)
\]
and estimate the second term in \eqref{h_0'} via \eqref{tI_'}:
\[
|\sin(\theta_0(t)) t\mathcal{I}'(t) \exp(-\mathcal{I}(t))| \leqslant \dfrac{\mathfrak{s}_\alpha}{t^\beta}\,  \dfrac{\beta t^\beta|t^\beta+\mathfrak{c}_\alpha|}{\mathfrak{s}_\alpha^2 + (t^\beta + \mathfrak{c}_\alpha)^2} + C \leqslant C,
\]
which completes the proof for the even $\ell$.
\end{proof}

\begin{proposition}[\cite{ChiganskyKleptsyna}, Lemma~5.6] 
\label{prop_lemma56}
For $\alpha<1$, the operator $\mathcal A$ in \eqref{tilda_S_D_equations} is a contraction on $L_2(\mathbb{R}_+)$ for $\nu$ large enough. More precisely,
for any $\alpha_0 \in (0, 1)$ there exist an $\varepsilon > 0$ and a constant $\nu'>0$, such that
$\|\mathcal A\| < 1-\varepsilon$
for all $\nu \geqslant \nu'$ and all $\alpha\in[\alpha_0, 1)$.
\end{proposition}
\begin{proof}
The operator $\mathcal A$ differs from the operator $A$ defined in \cite[(5.43)]{ChiganskyKleptsyna} only in the choice of the function $h_0$. All the properties of $h_0$ 
used in \cite[Lemma~5.6]{ChiganskyKleptsyna} are as follows:
\begin{enumerate}
    \item $|h_0(t)| \leqslant \widetilde{h}_0(t)$, where $\widetilde{h}_0(t)$ is continuous in the neighborhood of $t=0$ uniformly in $\alpha\in[\alpha_0,1)$;
    \item $\|h_0\|_\infty$ and $\|\widetilde{h}_0\|_\infty$ are bounded uniformly in $\alpha\in[\alpha_0,1)$;
    \item $|h_0(0)| = \widetilde{h}_0(0) = |\sin\theta_0(0+)| = \sin\big(\frac{\pi(1-\alpha)}{2}\big) \in (0,1)$.
\end{enumerate}
For our case, all three properties follow from the proof of Lemma~\ref{lemma_h_0}.
\end{proof}

Now we are ready to derive the asymptotics of $p_{j, \nu}$, $q_{j, \nu}$. We use the estimates obtained in Lemma \ref{lemma_h_0} and modify the approach introduced in \cite[Lemma 5.7]{ChiganskyKleptsyna}.

\begin{lemma}\label{lemma_p_q_asymp}
For any $\alpha \in (0, 1)$ there exist constants $\nu'$ and $C_j$, such that for all $\nu \geqslant \nu'$ and all $z\in\mathbb{C}\setminus\{0\}$ the following estimates hold:
\begin{align*}
&|(-1)^j p_{j, \nu}(-z) - z^j| \leqslant  \dfrac{C_j}{ \nu^{j+1}|z|}, \qquad |(-1)^j q_{j, \nu}(-z) - z^j| \leqslant  \dfrac{C_j}{\nu^{j+1}|z|}.
\end{align*}
Moreover, for any $\alpha_0 \in (0,1)$ the constants $\nu'$ and $C_j$ can be estimated uniformly on $[\alpha_0, 1)$.
\end{lemma}

\begin{proof}
We will prove the estimates for $p_{j,\nu}$, the proof for $q_{j,\nu}$ is the same. In this proof we denote by $C_j$ any constant that depends only on $j$ and $\alpha_0\in(0,1)$ and is independent of $\alpha\in[\alpha_0,1)$. 

Due to the definition \eqref{pqeq} and the linearity of $\mathcal A$ we can write
\[
p_{j, \nu}(t) - t^j = \mathcal{A}[p_{j, \nu}(t) - t^j](t) + \mathcal A [t^j] (t).
\]
Using Minkowski's inequality we directly estimate
\begin{equation}\label{eq:A_of_polynomials}
\begin{aligned}
\|\mathcal A[t^j]\|_2 &\leqslant \left(
  \int\limits_{0}^{\infty}
  \left(
    \int\limits_{0}^{\infty}
    \frac{1}{\pi}\frac{h_{0}(t)e^{-t\nu}}{t+\tau}\,t^j\,dt
  \right)^{2}d\tau
\right)^{\frac{1}{2}} \\
&\leq
\int\limits_{0}^{\infty}
\left(
  \int\limits_{0}^{\infty}
  \left(
    \frac{1}{\pi}\frac{h_{0}(t)e^{-t\nu}}{t+\tau}\,t^j
  \right)^{2}d\tau
\right)^{\frac{1}{2}}dt \\[6pt]
&\leq \frac{1}{\pi}\lVert h_{0}\rVert_{\infty}
\int\limits_{0}^{\infty}t^j e^{-t\nu}
\left(
  \int\limits_{0}^{\infty}\frac{1}{(t+\tau)^{2}}\,d\tau
\right)^{\frac{1}{2}}dt \\
&=
\frac{1}{\pi}\lVert h_{0}\rVert_{\infty}
\int\limits_{0}^{\infty}t^{j-\frac{1}{2}}\,e^{-t\nu}\,dt
\leq
\lVert h_{0}\rVert_{\infty}\dfrac{ \Gamma(j+\frac{1}{2})}{\pi \nu^{j+\frac{1}{2}}}.
\end{aligned}
\end{equation}
By Proposition~\ref{prop_lemma56}, we have $\|\mathcal{A}\|<1-\varepsilon$ for all $\nu \geqslant \nu'$ and all $\alpha\in[\alpha_0, 1)$, and thus we derive
\[
\|p_{j, \nu}(t) - t^j\|_2 \leqslant \varepsilon^{-1} \|h_0\|_\infty\dfrac{ \Gamma(j+\frac{1}{2})}{\pi \nu^{j+\frac{1}{2}}}.
\]
Similarly to \eqref{SDeq} we write
\begin{equation}
\label{eq:p_complex_def}
p_{j,\nu}(-z) = \dfrac{1}{\pi} \int\limits_0^\infty \dfrac{e^{-\nu s}h_0(s)}{s-z} \, p_{j,\nu}(s) \, ds + (-z)^j.
\end{equation}
Note that for $s\in\mathbb{R}_+$ and $z\in\mathbb{C}$ we have
\[
|s-z| \geqslant d_z := \dist (z, \mathbb{R}_+),
\]
therefore, from \eqref{eq:p_complex_def} and Lemma \ref{lemma_h_0} we estimate
\begin{align*}
|&(-1)^j p_{j, \nu}(-z) - z^j| = \left| \dfrac{1}{\pi} \int\limits_0^\infty \dfrac{e^{-\nu s}h_0(s)}{s-z} p_{j, \nu}(s) \, ds \right| \\
{} &\leqslant \dfrac{1}{\pi} \int\limits_0^\infty \dfrac{e^{-\nu s}|h_0(s)|}{|s-z|} |p_{j, \nu}(s)-s^j| \, ds + \dfrac{1}{\pi} \int\limits_0^\infty \dfrac{e^{-\nu s}|h_0(s)|}{|s-z|} s^j \, ds \\
{} &\leqslant \dfrac{\|h_0\|_\infty}{d_z\pi}\left(\int\limits_0^\infty e^{-2u\nu}\,du \right)^{\frac{1}{2}}\|p_{j, \nu}(t) - t^j\|_2 + \dfrac{\|h_0\|_\infty}{d_z\pi} \int\limits_0^\infty u^j e^{-u\nu}\,du \\
{} &\leqslant \dfrac{C_j}{\nu^{j+1}d_z}.
\end{align*}
It is clear that 
\begin{equation*}
\begin{aligned}
\Re(z) \leqslant  0 && \Longrightarrow &\ \ d_z \geqslant |z|,  \\
0<\Re(z) \leqslant  |\Im(z)|  && \Longrightarrow &\ \ 
d_z \geqslant |\Im (z)| \geqslant \dfrac{|z|}{\sqrt{2}}.
\end{aligned}
\end{equation*}
thus the statement of the lemma follows for such $z$.

Now let $|\Im(z)| < \Re(z)$. We write $z = \zeta + i\eta$ with $\zeta>0$ and $\eta\in\mathbb{R}$ and estimate
\begin{equation}
\label{eq:3int}
|(-1)^j p_{j, \nu}(-z) - z^j| \leqslant \bigg| \dfrac{1}{\pi} \bigg(\int\limits_0^{\frac{1}{2}\zeta} + \int\limits_{\frac{3}{2}\zeta}^\infty + \int\limits^{\frac{3}{2}\zeta}_{\frac{1}{2}\zeta} \bigg)\,\dfrac{e^{-\nu s}h_0(s)}{s-z}\, p_{j, \nu}(s) \, ds \bigg|.
\end{equation}
The first two integrals are estimated the same way as previously:
\[
\bigg| \dfrac{1}{\pi} \bigg(\int\limits_0^{\frac{1}{2}\zeta} + \int\limits_{\frac{3}{2}\zeta}^\infty \bigg)
\dfrac{e^{-\nu s}h_0(s)}{s-z}\, p_{j, \nu}(s) \, ds \bigg| \leqslant \dfrac{C_j}{\nu^{j+1}\dist(z,(0,\frac{1}{2}\zeta)\cup(\frac{3}{2}\zeta, \infty))} \leqslant \dfrac{2C_j}{\nu^{j+1}\zeta}.
\]
To estimate the last integral in \eqref{eq:3int} we denote $f(s) := e^{-\nu s}h_0(s)p_{j, \nu}(s)$, split the real and imaginary parts
\begin{align*}
&\int\limits^{\frac{3}{2}\zeta}_{\frac{1}{2}\zeta} \dfrac{e^{-\nu s}h_0(s)}{s-z}\, p_{j, \nu}(s) \, ds  = \int\limits^{\frac{3}{2}\zeta}_{\frac{1}{2}\zeta} \dfrac{f(s)(s-\zeta)}{(s-\zeta)^2 + \eta^2} \, ds + i\eta\int\limits^{\frac{3}{2}\zeta}_{\frac{1}{2}\zeta} \dfrac{f(s)}{(s-\zeta)^2 + \eta^2} \, ds 
\end{align*}
and estimate them separately:
\begin{equation*}
\bigg| \int\limits^{\frac{3}{2}\zeta}_{\frac{1}{2}\zeta} \dfrac{f(s)(s-\zeta)}{(s-\zeta)^2 + \eta^2} \, ds\bigg| = \bigg| \int\limits^{\frac{3}{2}\zeta}_{\frac{1}{2}\zeta} \dfrac{(f(s)-f(\zeta))(s-\zeta)}{(s-\zeta)^2 + \eta^2} \, ds\bigg| 
\leqslant \max\limits_{[\frac{1}{2}\zeta, \frac{3}{2}\zeta]}|f'|\cdot \zeta,
\end{equation*}
\begin{equation*}
\bigg| \eta\int\limits^{\frac{3}{2}\zeta}_{\frac{1}{2}\zeta} \dfrac{f(s)}{(s-\zeta)^2 + \eta^2} \, ds\bigg| \leqslant \max\limits_{[\frac{1}{2}\zeta, \frac{3}{2}\zeta]}|f| \cdot
\int\limits_{0}^{\infty} \dfrac{|\eta|}{(s-\zeta)^2 + \eta^2} \, ds=\dfrac{\pi}{2}\, \max\limits_{[\frac{1}{2}\zeta, \frac{3}{2}\zeta]}|f|. \end{equation*}

The estimate of $\max\limits_{[\frac{1}{2}\zeta, \frac{3}{2}\zeta]}|f|$ follows from the statement of the lemma for $\Re(z)\leqslant0$:
\[
\max\limits_{[\frac{1}{2}\zeta, \frac{3}{2}\zeta]}|p_{j,\nu}| \leqslant \big(\tfrac{3}{2}\zeta\big)^j + \dfrac{C_j}{\nu^{j+1}\zeta},
\]
so Lemma \ref{lemma_h_0} yields
\[
\max\limits_{[\frac{1}{2}\zeta, \frac{3}{2}\zeta]}|f| \leqslant e^{-\frac{\nu\zeta}{2}}\|h_0\|_{\infty}\Big( \big(\tfrac{3}{2}\zeta\big)^j + \dfrac{C_j}{\nu^{j+1}\zeta} \Big) \leqslant C_j e^{-\frac{\nu\zeta}{2}} \left(\zeta^{j} + \dfrac{1}{\nu^{j+1}\zeta}\right).
\]

To estimate the derivative of $f$ we differentiate \eqref{eq:p_complex_def}. This gives
\begin{align*}
|&(-1)^{j-1} p'_{j, \nu}(-z) - j z^{j-1}| = \bigg| \dfrac{1}{\pi} \int\limits_0^\infty \dfrac{e^{-\nu s}h_0(s)}{(s-z)^2}\, p_{j, \nu}(s) \, ds \bigg| \\
{} &\leqslant \dfrac{1}{\pi} \int\limits_0^\infty \dfrac{e^{-\nu s}|h_0(s)|}{|s-z|^2} \,|p_{j, \nu}(s)-s^j| \, ds + \dfrac{1}{\pi} \int\limits_0^\infty \dfrac{e^{-\nu s}|h_0(s)|}{|s-z|^2}\, s^j \, ds \\
{} &\leqslant \dfrac{\|h_0\|_\infty}{d^2_z\pi}\left(\int\limits_0^\infty e^{-2u\nu}\,du \right)^{\frac{1}{2}}\|p_{j, \nu}(t) - t^j\|_2 + \dfrac{\|h_0\|_\infty}{d^2_z\pi} \int\limits_0^\infty u^j e^{-u\nu}\,du \\
{} &\leqslant \dfrac{C_j}{\nu^{j+1}d_z^2},
\end{align*}
therefore
\[
\max\limits_{[\frac{1}{2}\zeta, \frac{3}{2}\zeta]}|p'_{j,\nu}| \leqslant j \big(\tfrac{3}{2}\zeta\big)^{j-1} + \dfrac{C_j}{\nu^{j+1}\zeta^2} \leqslant \dfrac{C_j}{\zeta} \left(\zeta^{j} + \dfrac{1}{\nu^{j+1}\zeta}\right).
\]
Since
\[
|f'(t)|\leqslant e^{-\nu t} \Big(\nu|h_0(t)p_{j,\nu}(t)|+|h_0'(t)p_{j,\nu}(t)|
+|h_0(t)p'_{j,\nu}(t)|\Big),
\]
we have
\[
\max\limits_{[\frac{1}{2}\zeta, \frac{3}{2}\zeta]}|f'| \leqslant C_j e^{-\frac{\nu\zeta}{2}}\Big(\nu\|h_0\|_{\infty} + \dfrac{1}{\zeta}\|th'_0(t)\|_{\infty} + \dfrac{1}{\zeta}\|h_0\|_{\infty}\Big)\left(\zeta^{j} + \dfrac{1}{\nu^{j+1}\zeta}\right).
\]
Collecting all terms we obtain
\begin{align*}
|(-1)^j p_{j, \nu}(-z) - z^j| & \leqslant C_j  \left( \dfrac{1}{\nu^{j+1}\zeta} + e^{-\frac{\nu\zeta}{2}} (\nu \zeta + 1)\Big(\zeta^j + \dfrac{1}{\nu^{j+1}\zeta} \Big) \right)\\
{} & \leqslant \dfrac{C_j}{\nu^{j+1}\zeta}  \Big[1 + e^{-\frac{\nu\zeta}{2}} (\nu \zeta + 1) \Big((\nu\zeta)^{j+1} + 1\Big) \Big].
\end{align*}
The function in the square brackets is bounded uniformly for each $j$, so we arrive at
\[
|(-1)^j p_{j, \nu}(-z) - z^j| \leqslant \dfrac{C_j}{\nu^{j+1}\zeta} \leqslant \dfrac{\sqrt{2}C_j}{\nu^{j+1}|z|},
\]
which completes the proof of the lemma.
\end{proof}

\subsection{The case $\alpha>1$}
\label{appLemma1_above_1}

In this case, in contrast to Lemma~\ref{lemma_h_0}, function $h_0$ is not bounded uniformly in $\alpha$ near $\alpha=1$. So, we prove solvability of the equations \eqref{tilda_S_D_equations} in a different space, see Definition \ref{def:W_1_2} and Lemma \ref{lemma_A_contraction} below. This calls for  
a finer estimate of $|h_0(t)|$ specific to this case.

\begin{lemma}
\label{lemma_h_0_1}
Let $\alpha>1$. The function $h_0$ defined in \eqref{h0_definition}  satisfies for small $\delta>0$ the relation
\[
|h_0(t)|\leqslant \dfrac{C_\delta t^\beta \mathfrak{s}_\alpha}{\mathfrak{s}_\alpha^2+(t^\beta+\mathfrak{c}_\alpha)^2}, \quad t\geqslant \delta,
\] 
where $\mathfrak{s}_\alpha$, $\mathfrak{c}_\alpha$ and $\beta$ are defined in \eqref{eq:s_alpha_c_alpha_def}, and $C_\delta$ is uniform in $\alpha\in(1,\alpha_0]$ for any $\alpha_0\in(1,2)$. 
\end{lemma}

\begin{proof}
In this case we have
\begin{equation}
\label{theta_0_1}
\aligned
\theta_0(t) &= (-1)^{\ell} \arccot \dfrac {v+\mathfrak{c}_\alpha}{\mathfrak{s}_\alpha}; &t\theta'_0(t)
&= (-1)^{\ell+1}\dfrac{\mathfrak{s}_\alpha\beta v}{\mathfrak{s}_\alpha^2 + (v+\mathfrak{c}_\alpha)^2},
\endaligned
\end{equation}
(recall that $v=t^\beta$). So, estimates \eqref{eq:theta_0_prime_asymp} hold.

Now let's look at $\mathcal{I}(t)$. It is easy to see that representation \eqref{eq:I_represented_via_g} holds and basic analysis is the same. In particular, the sign of $\mathcal{I}(t)$ coincides with the sign of $t\theta'_0(t)$, that is, $\mathcal{I}(t)$ is negative for $\ell$ even and positive for $\ell$ odd (which is reversed in comparison to the case $\alpha<1$).

For odd $\ell$ we have $\exp( - \mathcal{I}(t)) \leqslant 1$. Therefore, using \eqref{eq:explicit_sin_theta_0}, we obtain
\[
|h_0(t)| \leqslant \dfrac{\mathfrak{s}_\alpha}{\sqrt{\mathfrak{s}_\alpha^2 +(t^\beta+\mathfrak{c}_\alpha)^2}} \leqslant \dfrac{C_\delta t^\beta \mathfrak{s}_\alpha}{\mathfrak{s}_\alpha^2 +(t^\beta+\mathfrak{c}_\alpha)^2}, \qquad t\geqslant\delta.
\]

For $\ell$ even, we need an estimate of $|\mathcal{I}(t)|$ from above.
Namely, we write
\[
-\pi \mathcal{I}(t) = \int\limits_0^\infty \dfrac{\mathfrak{s}_\alpha\beta s^{\beta-1}}{\mathfrak{s}_\alpha^2 + (s^\beta+\mathfrak{c}_\alpha)^2}\ln\dfrac{|s+t|}{|s-t|}\, ds = \int\limits_0^\infty \dfrac{\mathfrak{s}_\alpha}{\mathfrak{s}_\alpha^2 + (u+\mathfrak{c}_\alpha)^2}\ln\dfrac{w^{\frac{1}{\beta}}+1}{|w^{\frac{1}{\beta}}-1|}\, du
\]
(we recall that $w=u/v$,  $u=s^\beta$, $v = t^\beta$). Since the function $w^{\frac{1}{\beta}}$ is concave,
$\frac{|w^{\frac{1}{\beta}}-1|}{|w-1|}$ is  decreasing,
so we have
\[
\dfrac{|w^{\frac{1}{\beta}}-1|}{|w-1|}\geqslant \dfrac{1}{\beta}, \quad w \leqslant 1 \quad\Longrightarrow\quad \dfrac{w^{\frac{1}{\beta}}+1}{|w^{\frac{1}{\beta}}-1|} \leqslant \frac{2\beta}{|w-1|}=\dfrac{2\beta v}{|u-v|},\quad 0<u<v.
\]
Similarly,
\[
\dfrac{|w^{-\frac{1}{\beta}}-1|}{|w^{-1}-1|}\geqslant \dfrac{1}{\beta}, \;\; w \geqslant 1 \quad\Longrightarrow\quad \dfrac{w^{\frac{1}{\beta}}+1}{|w^{\frac{1}{\beta}}-1|} \leqslant \frac{2\beta}{|w^{-1}-1|}=\dfrac{2 \beta u}{|u-v|},\;\; 0<v<u.
\]
Thus, 
\begin{align*}
-\pi \mathcal{I}(t) 
{} &\leqslant \int\limits_0^\infty \dfrac{\mathfrak{s}_\alpha}{\mathfrak{s}_\alpha^2 + (u+\mathfrak{c}_\alpha)^2}\ln\dfrac{2\beta \max\{u, v\}}{|u-v|}\, du \\
{} &\leqslant \ln (2\beta) \int\limits_0^\infty \dfrac{\mathfrak{s}_\alpha}{\mathfrak{s}_\alpha^2 + (u+\mathfrak{c}_\alpha)^2}\, du - \int\limits_0^\infty \dfrac{\mathfrak{s}_\alpha}{\mathfrak{s}_\alpha^2 + (u+\mathfrak{c}_\alpha)^2}\ln|u-v|\, du\\
{} &\quad+ \ln v\int\limits_0^v \dfrac{\mathfrak{s}_\alpha}{\mathfrak{s}_\alpha^2 + (u+\mathfrak{c}_\alpha)^2}\, du + \int\limits_v^\infty \dfrac{\mathfrak{s}_\alpha}{\mathfrak{s}_\alpha^2 + (u+\mathfrak{c}_\alpha)^2}\ln u\, du
\\
{} &\leqslant \ln(2\beta) \int\limits_{-\infty}^\infty \dfrac{\mathfrak{s}_\alpha}{\mathfrak{s}_\alpha^2 + (u+\mathfrak{c}_\alpha)^2}\, du - \int\limits_{-\infty}^\infty \dfrac{\mathfrak{s}_\alpha}{\mathfrak{s}_\alpha^2 + (u+\mathfrak{c}_\alpha)^2}\ln|u-v|\, du   \\
{} &\quad+ \ln v \int\limits_{-\infty}^\infty \dfrac{\mathfrak{s}_\alpha}{\mathfrak{s}_\alpha^2 + (u+\mathfrak{c}_\alpha)^2}\, du + \int\limits_{v}^\infty \dfrac{\mathfrak{s}_\alpha}{\mathfrak{s}_\alpha^2 + (u+\mathfrak{c}_\alpha)^2}(\ln u - \ln v)\, du \\
{} &\quad+ \int\limits_{-\infty}^0\dfrac{\mathfrak{s}_\alpha}{\mathfrak{s}_\alpha^2 + (u+\mathfrak{c}_\alpha)^2}(\ln|u-v| -\ln v)\, du. 
\end{align*}
The first and the third integrals evaluate to $\pi$. The second integral is calculated using \cite[4.295.15]{Ryzhik}, and we arrive at
\[
\aligned
-\pi \mathcal{I}(t) &\leqslant \pi \ln(2\beta v) - \pi\ln\sqrt{\mathfrak{s}_\alpha^2 + (v+\mathfrak{c}_\alpha)^2 } \\
{} &\quad+ \int\limits_{v}^\infty \dfrac{\mathfrak{s}_\alpha}{\mathfrak{s}_\alpha^2 + (u+\mathfrak{c}_\alpha)^2}\ln w\, du + \int\limits_{-\infty}^0 \dfrac{\mathfrak{s}_\alpha}{\mathfrak{s}_\alpha^2 + (u+\mathfrak{c}_\alpha)^2}\ln |1-w|\, du.
\endaligned
\]
We claim that
\[
\int\limits_{v}^\infty \dfrac{\mathfrak{s}_\alpha}{\mathfrak{s}_\alpha^2 + (u+\mathfrak{c}_\alpha)^2}\ln w\, du
+ \int\limits_{-\infty}^0 \dfrac{\mathfrak{s}_\alpha}{\mathfrak{s}_\alpha^2 + (u+\mathfrak{c}_\alpha)^2}\ln |1-w|\, du \leqslant C_\delta.
\]
Indeed, we write for $v\leqslant 2$ (for other $v$ the estimate is similar and even simpler):
\[
\aligned
\int\limits_{v}^\infty &\dfrac{\mathfrak{s}_\alpha}{\mathfrak{s}_\alpha^2 + (u+\mathfrak{c}_\alpha)^2}\ln w\, du
= \left(\int\limits_{v}^2+\int\limits_{2}^\infty\right) \dfrac{\mathfrak{s}_\alpha}{\mathfrak{s}_\alpha^2 + (u+\mathfrak{c}_\alpha)^2}\ln w\, du \\
{} &\leqslant \int\limits_{v}^2 \dfrac{\mathfrak{s}_\alpha}{\mathfrak{s}_\alpha^2 + (u+\mathfrak{c}_\alpha)^2}\ln \dfrac{2}{v}\, du + \int\limits_{2}^\infty \dfrac{\mathfrak{s}_\alpha}{\mathfrak{s}_\alpha^2 + (u+\mathfrak{c}_\alpha)^2}\ln \dfrac{u}{v}\, du.
\endaligned
\]
The first term here does not exceed $\pi \ln \frac{2}{v}$. Using the inequality
\[
\mathfrak{s}_\alpha^2 + (u+\mathfrak{c}_\alpha)^2 \geqslant (u-1)^2 \geqslant u^2/4, \qquad u\geqslant 2,
\]
the second term is estimated by
\[
\int\limits_2^\infty \dfrac{4 \ln \big(u/v\big)}{u^2}\, du = 2 \ln \dfrac{2}{v} + 2.
\]
Since $v=t^\beta\geqslant \delta^\beta$, we arrive at
\[
\int\limits_{v}^\infty \dfrac{\mathfrak{s}_\alpha}{\mathfrak{s}_\alpha^2 + (u+\mathfrak{c}_\alpha)^2}\ln w\, du \leqslant (\pi + 2) \ln \dfrac{2}{\delta^\beta} + 2.
\]
Similarly,
\[
\aligned
\int\limits_{-\infty}^0 \dfrac{\mathfrak{s}_\alpha}{\mathfrak{s}_\alpha^2 + (u+\mathfrak{c}_\alpha)^2}\ln |1-w|\, du  &= \int\limits_0^{\infty} \dfrac{\mathfrak{s}_\alpha}{\mathfrak{s}_\alpha^2 + (u-\mathfrak{c}_\alpha)^2}\ln (1+w)\, du\\
{} &\leqslant \int\limits_0^{\infty} \dfrac{1}{u^2+1}\ln \left(1+\dfrac{u}{\delta^\beta}\right)\, du \leqslant C_\delta,
 \endaligned
\]
and the claim follows.

Therefore for even $\ell$ the following estimate holds:
\begin{equation*}
\exp( - \mathcal{I}(t)) \leqslant \dfrac{C_\delta t^\beta }{\sqrt{\mathfrak{s}_\alpha^2 +(t^\beta+\mathfrak{c}_\alpha)^2}}.
\end{equation*}
Combining this with \eqref{eq:explicit_sin_theta_0}, completes the proof for even $\ell$.
\end{proof}

\begin{lemma}\label{lemma_h_0_derivative_1}
For every $\alpha_0\in(1,2)$ there exist $\delta>0$ and $\varepsilon>0$ such that
\[
|h_0(t)|
\leqslant 1-2\varepsilon,
\qquad t\in[0,\delta],
\]
uniformly with respect to $\alpha\in(1,\alpha_0]$.
\end{lemma}
\begin{proof}
Recall from \eqref{h_0'} that
\begin{equation}\label{eq:lemma_h_0_1_log_derivative}
\dfrac{th'_0(t)}{h_0(t)} = t\theta'_0(t)\cot(\theta_0(t)) - t\mathcal{I}'(t).
\end{equation}
Due to \eqref{theta_0_1}, the first term is
\[
t\theta'_0(t)\cot(\theta_0(t)) = -\dfrac{\beta v(v+\mathfrak{c}_\alpha)}{\mathfrak{s}_\alpha^2+(v+\mathfrak{c}_\alpha)^2}
\]
(recall $v=t^\beta$). So we can uniformly estimate it as
\[
|t\theta'_0(t)\cot(\theta_0(t))| \leqslant C v, \quad v\leqslant \frac12.
\]
To estimate the second term in \eqref{eq:lemma_h_0_1_log_derivative} we notice that the expansion \eqref{eq:tIprime_into_3_terms} applies in this case as well. Due to \eqref{eq:I_1_estimate}, the first integral in \eqref{eq:tIprime_into_3_terms} satisfies the same estimate
\[
|I_1(t)| = \dfrac{\beta v (v+\mathfrak{c}_\alpha)}{\mathfrak{s}_\alpha^2 + (v + \mathfrak{c}_\alpha)^2} \leqslant C v, \quad v\leqslant \frac12.
\]
We split the second integral in \eqref{eq:tIprime_into_3_terms} as follows:
\[
\aligned
I_2(t) &= -\frac{1}{\pi}\!\int\limits_{-\infty}^0 \dfrac{\mathfrak{s}_\alpha}{\mathfrak{s}_\alpha^2 + (u+\mathfrak{c}_\alpha)^2} \dfrac{\beta v}{u-v}\, du= I_{21}(t) + I_{22}(t) \\
{} &:= -\frac{1}{\pi}\!\left(\int\limits_{-\infty}^{-v^{\frac12}} + \int\limits_{-v^{\frac12}}^0 \right)\dfrac{\mathfrak{s}_\alpha}{\mathfrak{s}_\alpha^2 + (u+\mathfrak{c}_\alpha)^2} \dfrac{\beta v}{u-v}\, du.
\endaligned
\]
For $u\leqslant -v^{\frac12}$, we estimate $
\dfrac{\beta v}{|u-v|} \leqslant \beta v^{\frac12}
$,
so
\[
\left| I_{21}(t) \right| \leqslant \beta v^{\frac12}.
\]
For $u\geqslant -v^{\frac12}$, the interval has length $v^{\frac12}$ and the integrand is uniformly bounded for small $v$, so
\[
\left| I_{22}(t) \right| \leqslant C v^{\frac12}, \quad v\leqslant\frac12.
\]
Therefore, we arrive at the uniform estimate
\[
|I_2(t)| \leqslant C v^{\frac12}, \quad v\leqslant\frac12.
\]
Similarly, we split the last integral in \eqref{eq:tIprime_into_3_terms}: 
\[
\aligned
I_3(t) &= \frac{1}{\pi} \int\limits_{0}^\infty \dfrac{\mathfrak{s}_\alpha }{\mathfrak{s}_\alpha^2 + (u+\mathfrak{c}_\alpha)^2}\,\mathbf{g}(u/v)\, du = I_{31}(t) + I_{32}(t) + I_{33}(t)\\
{} &:= \frac{1}{\pi} \left(\int\limits_{0}^{v^{\frac1{\beta}}} + \int\limits_{v^{\frac1{\beta}}}^{2^{-\frac{1}{\beta}}} + \int\limits_{2^{-\frac{1}{\beta}}}^\infty\right)\dfrac{\mathfrak{s}_\alpha }{\mathfrak{s}_\alpha^2 + (u+\mathfrak{c}_\alpha)^2}\,\mathbf{g}(u/v)\, du,
\endaligned
\]
where the function $\mathbf{g}$ defined in \eqref{eq:g-def}
is uniformly bounded and $|\mathbf{g}(w)|\leqslant Cw^{-\frac1{\beta}}$ as $w\to\infty$. 

In $I_{31}(t)$ the integrand is uniformly bounded for small $v$, so
\[
|I_{31}(t)| \leqslant C v^{\frac1{\beta}}, \quad v\leqslant \frac 12.
\]
In $I_{32}(t)$ the fraction is uniformly bounded, and the argument of $\mathbf{g}$ is separated from zero, so
\[
|I_{32}(t)|\leqslant v^{\frac1{\beta}} \int\limits_{0}^{2^{-\frac{1}{\beta}}} Cu^{-\frac1{\beta}}\, du \leqslant Cv^{\frac1{\beta}}, \quad v\leqslant \frac 12.
\]
Finally, in $I_{33}(t)$ we have $|\mathbf{g}(u/v)|\leqslant Cv^{\frac1{\beta}}$, so
\[
|I_{33}(t)| \leqslant Cv^{\frac1{\beta}} \int\limits_{-\infty}^\infty \dfrac{\mathfrak{s}_\alpha }{\mathfrak{s}_\alpha^2 + (u+\mathfrak{c}_\alpha)^2}\,\, du \leqslant C v^{\frac1{\beta}}, \quad v\leqslant \frac 12.
\]
Combining all estimates we arrive at 
\[
|t\mathcal I'(t)| \leqslant C v^{\frac1{\beta}} = Ct, \quad v\leqslant \frac{1}{2},
\]
and \eqref{eq:lemma_h_0_1_log_derivative} gives
\begin{equation}\label{eq:h_0_derivative_estimate_1}
(\ln h_0(t))' \leqslant C, \quad t\leqslant 2^{-\frac1{\beta}}.
\end{equation}
Since $|h_0(0)|=\sin\left(\frac{\pi(\alpha-1)}{2}\right)<1$, the statement of the lemma follows.
\end{proof}

\begin{definition}
\label{def:W_1_2}
We denote by $\dot{W}^1_2(\mathbb{R}_+)$ the completion of the set of smooth functions on $\mathbb{R}_+$ with bounded supports with respect to the norm 
\[
\|f\|^2_{\dot{W}^1_2} = \int\limits_0^\infty s^2|f'(s)|^2\, ds.
\]
\end{definition}
By the Hardy inequality, $\dot{W}^1_2(\mathbb{R}_+)$ is embedded into $L_2(\mathbb{R}_+)$, and 
\begin{equation}
\label{eq:Hardy_inequality}
\|f\|_{L_2}\leqslant 2\|f\|_{\dot{W}^1_2}, \qquad f\in\dot{W}^1_2(\mathbb{R}_+).
\end{equation}
\begin{lemma}
\label{lemma_A_contraction}
For $\alpha>1$, the operator $\mathcal A$ in \eqref{tilda_S_D_equations} is a contraction on $\dot{W}^1_2(\mathbb{R}_+)$ for all $\nu$ large enough. More precisely,
for any $\alpha_0 \in (1, 2)$ there exist an $\varepsilon > 0$ and a constant $\nu'>0$, such that
$\|\mathcal A\|< 1-\varepsilon$
for all $\nu \geqslant \nu'$ and all $\alpha\in(1, \alpha_0]$.
\end{lemma}
\begin{proof}
Denote an auxiliary primitive function
\[
H_0(r,t) = \int\limits_r^\infty \dfrac{e^{-\nu s} h_0(s)}{s+t}\, ds.
\]
We estimate
\begin{equation}\label{eq:H_0_estimates}
|H_0(r,t)|\leqslant \dfrac{C_\delta e^{-\nu r}}{r+t}, \quad |\partial_t H_0(r,t)|\leqslant \dfrac{C_\delta e^{-\nu r}}{(r+t)^2}, \qquad r\geqslant \delta.
\end{equation}
Indeed, due to Lemma~\ref{lemma_h_0_1}, 
\[
\aligned
|H_0(r,t)| 
{} &\leqslant \dfrac{C_\delta e^{-\nu r}}{r+t}\int\limits_r^\infty \dfrac{s^{\beta}\mathfrak{s}_\alpha}{\mathfrak{s}_\alpha^2+(s^\beta+\mathfrak{c}_\alpha)^2}\, ds, \endaligned
\]
and similarly for the second estimate.
We claim that 
\begin{equation}
\label{eq:h0_integral_estimate}
\int\limits_r^\infty \dfrac{s^{\beta}\mathfrak{s}_\alpha}{\mathfrak{s}_\alpha^2+(s^\beta+\mathfrak{c}_\alpha)^2}\, ds \leqslant C,
\end{equation}
and both estimates \eqref{eq:H_0_estimates} follow.
To prove this claim, we write
\[
\aligned
\int\limits_r^\infty \dfrac{s^{\beta}\mathfrak{s}_\alpha}{\mathfrak{s}_\alpha^2+(s^\beta+\mathfrak{c}_\alpha)^2}\, ds &\leqslant \left(\int\limits_0^2 + \int\limits_2^\infty\right) \dfrac{s^{\beta}\mathfrak{s}_\alpha}{\mathfrak{s}_\alpha^2+(s^\beta+\mathfrak{c}_\alpha)^2}\, ds \\
{} &\leqslant \int\limits_{0}^\infty \dfrac{2s^{\beta-1}\mathfrak{s}_\alpha}{\mathfrak{s}_\alpha^2+(s^\beta+\mathfrak{c}_\alpha)^2}\, ds + \int\limits_2^\infty \dfrac{s^{\beta}\mathfrak{s}_\alpha}{\mathfrak{s}_\alpha^2+(s^\beta+\mathfrak{c}_\alpha)^2}\, ds \\
{} &\leqslant \dfrac2\beta\int\limits_{0}^\infty \dfrac{\mathfrak{s}_\alpha}{\mathfrak{s}_\alpha^2+(u+\mathfrak{c}_\alpha)^2}\, du + \int\limits_2^\infty \dfrac{4}{s^\beta}\, ds \leqslant \dfrac{2\pi}{\beta} + \dfrac{4}{(\beta-1)2^{\beta-1}}.
\endaligned
\]

Using this auxiliary primitive function we rewrite
\[
\aligned
\pi \mathcal{A}[f](t) &= \int\limits_0^\infty \dfrac{e^{-\nu s} h_0(s)}{s+t} f(s)\, ds = \int\limits_0^\delta \dfrac{e^{-\nu s} h_0(s)}{s+t} f(s)\, ds + \int\limits_\delta^\infty \partial_s H_0(s,t) f(s)\, ds \\
{} &= \int\limits_0^\delta \dfrac{e^{-\nu s} h_0(s)}{s+t} f(s)\, ds -H_0(\delta, t)f(\delta) - \int\limits_\delta^\infty H_0(s,t) f'(s)\, ds,
\endaligned
\]
and
\[
\aligned
\pi \partial_t \mathcal{A}[f](t) &= -\int\limits_0^\delta \dfrac{e^{-\nu s} h_0(s)}{(s+t)^2} f(s)\, ds - \partial_t H_0(\delta, t)f(\delta) - \int\limits_\delta^\infty \partial_t H_0(s,t) f'(s)\, ds \\
{} &=: J_1[f](t) + J_2[f](t) + J_3[f](t).
\endaligned
\]
Let us estimate the norm contribution of each term in turn. 

\medskip

For $J_1[f](t)$, due to Lemma~\ref{lemma_h_0_derivative_1}, it is possible to choose $\delta, \varepsilon>0$ (uniformly in $\alpha\in(1, \alpha_0]$) such that $|h_0(t)| < 1-2\varepsilon$ in $[0,\delta]$. Denote 
\begin{equation}\label{eq:g_def}
g(r):=r \int\limits_0^\delta \dfrac{e^{-\nu s} h_0(s)}{(s+r)^2} f(s)\, ds.
\end{equation}
Then
\[
\aligned
\int\limits_0^\infty g^2(r)&\, dr =  \int\limits_0^\infty r g(r) \int\limits_0^\delta \dfrac{e^{-\nu s} h_0(s)}{(s+r)^2} f(s)\, ds
\, dr \\
{} &\leqslant (1-2\varepsilon) \int\limits_0^\infty \int\limits_0^\delta \dfrac{r^{\frac{3}{4}} s^{-\frac{1}{4}}}{s+r} g(r) \cdot \dfrac{r^{\frac{1}{4}}s^{\frac{1}{4}}}{s+r}f(s) \, ds \, dr \\
{} &\leqslant (1-2\varepsilon) \left[\int\limits_0^\infty g^2(r) \int\limits_0^\delta \dfrac{r^{\frac{3}{2}} s^{-\frac{1}{2}}}{(s+r)^2}\, ds \, dr \right]^{\frac{1}{2}} \cdot \left[ \int\limits_0^\delta f^2(s) \int\limits_0^\infty\dfrac{r^{\frac{1}{2}}s^{\frac{1}{2}}}{(s+r)^2}  \, dr \, ds \right]^{\frac{1}{2}}.
\endaligned
\]
We have
\[
\int\limits_0^\delta \dfrac{r^{\frac{3}{2}} s^{-\frac{1}{2}}}{(s+r)^2}\, ds = \int\limits_0^{\delta/r} \dfrac{s^{-\frac{1}{2}}}{(s+1)^2}\, ds = 2 \int\limits_0^{\sqrt{\delta/r}} \dfrac{ds}{(s^2+1)^2} \leqslant 2 \int\limits_0^{\infty} \dfrac{ds}{(s^2+1)^2} = \dfrac{\pi}{2},
\]
\[
\int\limits_0^\infty\dfrac{r^{\frac{1}{2}}s^{\frac{1}{2}}}{(s+r)^2}  \, dr = \int\limits_0^\infty\dfrac{r^{\frac{1}{2}}dr}{(1+r)^2} = 2 \int\limits_0^\infty\dfrac{r^2 dr}{(1+r^2)^2} = \dfrac{\pi}{2}. 
\]
Therefore,
\[
\aligned
\int\limits_0^\infty g^2(r)&\, dr \leqslant \dfrac{\pi}{2}(1-2\varepsilon) \left[\int\limits_0^\infty g^2(r) \, dr \right]^{\frac{1}{2}} \cdot \left[ \int\limits_0^\delta f^2(s) \, ds \right]^{\frac{1}{2}}.
\endaligned
\]
Recall Hardy's inequality \eqref{eq:Hardy_inequality}:
\[
\int\limits_0^\infty f^2(s) \, ds \leqslant 4\|f\|^2_{\dot{W}^1_2},
\]
and we arrive at
\[
\int\limits_0^\infty r^2 J^2_1[f](r)\, dr = \int\limits_0^\infty g^2(r)\, dr \leqslant \pi^2(1-2\varepsilon)^2 \|f\|^2_{\dot{W}^1_2}.
\]
By the Cauchy--Bunyakovsky inequality, we can arrive at
\[
\int\limits_0^\infty r^2 |J_1[f](r)| |J_{2,3}[f](r)|\, dr \leqslant \pi(1-2\varepsilon) \|f\|_{\dot{W}^1_2} \left[ \int\limits_0^\infty r^2 J^2_{2,3}[f](r)\, dr \right]^{\frac{1}{2}}.
\]

\medskip

For $J_2[f](t)$ note that
\[
f^2(s) = \left|\int\limits_s^\infty f'(r) \, dr\right|^2 \leqslant \int\limits_s^\infty r^{-2} \, dr \int\limits_s^\infty r^2 |f'(r)|^2 \, dr \leqslant s^{-1}\|f\|^2_{\dot{W}^1_2}.
\]
Therefore,
\[
\aligned
\int\limits_0^\infty r^2 J_2[f]^2(r)
\, dr &= \int\limits_0^\infty r^2 |\partial_r H_0(\delta, r)|^2f^2(\delta)
\, dr \leqslant C^2_\delta e^{-2\nu\delta}f^2(\delta) \int\limits_0^\infty \dfrac{r^2 dr}{(r+\delta)^4} \\
{} &\leqslant C^2_\delta \delta^{-1} e^{-2\nu\delta}f^2(\delta)  \leqslant C^2_\delta \delta^{-2} e^{-2\nu\delta} \|f\|^2_{\dot{W}^1_2}.
\endaligned
\]

\medskip

For $J_3[f](t)$ we write the estimate
\[
\aligned
\int\limits_0^\infty r^2 \left|\int\limits_\delta^\infty \partial_r H_0(s,r) f'(s)\, ds\right|^2
\, dr &\leqslant 
\int\limits_0^\infty r^2 \int\limits_\delta^\infty s^{-2} \left|\partial_r  H_0(s,r)\right|^2\, ds \int\limits_\delta^\infty s^2 |f'(s)|^2\, ds
\, dr \\
{} &\leqslant \|f\|^2_{\dot{W}^1_2} \int\limits_0^\infty r^2 \int\limits_\delta^\infty s^{-2} \left|\partial_r  H_0(s,r)\right|^2\, ds \, dr \\
{} &\leqslant \|f\|^2_{\dot{W}^1_2} \int\limits_0^\infty r^2 \int\limits_\delta^\infty s^{-2} \left|\dfrac{C_\delta e^{-\nu s}}{(s+r)^2}\right|^2\, ds \, dr\\
{} &\leqslant C^2_\delta e^{-2\nu\delta} \|f\|^2_{\dot{W}^1_2} \int\limits_0^\infty r^2 \int\limits_\delta^\infty \dfrac{1}{s^2(s+r)^4}\, ds \, dr\\
{} &\leqslant C^2_\delta e^{-2\nu\delta} \|f\|^2_{\dot{W}^1_2} \int\limits_0^\infty \dfrac{r^2 dr}{(r+\delta)^4} \int\limits_\delta^\infty \dfrac{ds}{s^2}\\
{} &\leqslant C^2_\delta \delta^{-2} e^{-2\nu\delta} \|f\|^2_{\dot{W}^1_2}.
\endaligned
\]
Therefore,
\[
\aligned
\int\limits_0^\infty r^2 |\partial_r\mathcal{A}[f]&(r)|^2
\, dr = \int\limits_0^\infty r^2 \big(J_1[f](r)+J_2[f](r)+J_3[f](r)\big)^2
\, dr\\
{} &\leqslant \int\limits_0^\infty r^2 J^2_1[f](r)
\, dr + 2\int\limits_0^\infty r^2 |J_1[f](r)|\Big(|J_2[f](r)|+|J_3[f](r)|\Big)
\, dr \\
{} &\quad+ 2\int\limits_0^\infty r^2 J^2_2[f](r)
\, dr + 2\int\limits_0^\infty r^2 J^2_3[f](r)
\, dr \\
{} &\leqslant \Big(1-2\varepsilon + 2 C_\delta \delta^{-1} e^{-\nu\delta}\Big)^2 \|f\|^2_{\dot{W}^1_2}.
\endaligned
\]
By choosing $\nu$ large enough to make the last term in the brackets less than $\varepsilon$, we conclude the proof of the lemma.
\end{proof}

\begin{lemma}
\label{lemma_A_tj}
For every $\alpha_0\in(0,1)$, the norm estimate
\[
\|\mathcal A[t^j]\|^2_{\dot{W}_2^1} \leqslant C_j \nu^{-2j-1}
\]
holds uniformly in $\alpha\in(1, \alpha_0]$.
\end{lemma}
\begin{proof}
We use the notations of Lemma~\ref{lemma_A_contraction} with $f(s)=s^j$. For $J_1[f](t)$ we obtain
\[
\aligned
\int\limits_0^\infty g^2(r)&\, dr \leqslant \dfrac{\pi}{2}(1-\varepsilon) \left[\int\limits_0^\infty g^2(r) \, dr \right]^{\frac{1}{2}} \cdot \left[ \int\limits_0^\delta e^{-2\nu s} f^2(s) \, ds \right]^{\frac{1}{2}},
\endaligned
\]
where $g$ is defined in \eqref{eq:g_def} and $\delta$ depends only on $\alpha_0$.
This yields
\[
\int\limits_0^\infty r^2 J^2_1[f](r)\, dr = \int\limits_0^\infty g^2(r)\, dr \leqslant \dfrac{\pi^2(1-\varepsilon)^2\Gamma(2j+1)}{4(2\nu)^{2j+1}}.
\]
For $J_2[f](t)$, using \eqref{eq:H_0_estimates}, we have
\[
\aligned
\int\limits_0^\infty r^2 J_2[f]^2(r)
\, dr &= \int\limits_0^\infty r^2 |\partial_r H_0(\delta, r)|^2f^2(\delta)
\, dr \leqslant C^2_\delta e^{-2\nu\delta}f^2(\delta) \int\limits_0^\infty \dfrac{r^2 dr}{(r+\delta)^4} \\
{} &\leqslant C^2_\delta e^{-2\nu\delta}\delta^{2j-1}\leqslant \dfrac{C^2_\delta \delta^{-2}}{\nu^{2j+1}}\cdot \sup\limits_{\mathbb{R}_+}(e^{-2t}t^{2j+1}).
\endaligned
\]
For $J_3[f](t)$, using \eqref{eq:H_0_estimates}, we write 
\[
\aligned
\int\limits_0^\infty r^2 J_3[f]^2(r)
\, dr &\leqslant 
\int\limits_0^\infty r^2 \int\limits_\delta^\infty s^{-2} e^{2 \nu s}\left|\partial_r  H_0(s,r)\right|^2 ds \int\limits_\delta^\infty s^2 e^{-2\nu s} |f'(s)|^2\, ds
\, dr \\
{} &\leqslant \int\limits_0^\infty r^2 \int\limits_\delta^\infty s^{-2} \dfrac{C_\delta^2}{(s+r)^4}\, ds \int\limits_\delta^\infty j^2 s^{2j} e^{-2\nu s} \, ds \, dr\\
{} &\leqslant \dfrac{C_\delta^2 j^2 \Gamma(2j+1)}{(2\nu)^{2j+1}} \int\limits_\delta^\infty \int\limits_0^\infty \dfrac{r^2}{s^2(s+r)^4} \, dr \, ds\leqslant \dfrac{C_\delta^2 \delta^{-2} j^2 \Gamma(2j+1)}{(2\nu)^{2j+1}}.
\endaligned
\]
The sum of these estimates gives the statement.
\end{proof}

\begin{lemma}\label{lemma_p_q_asymp_1}
For any $\alpha \in (1, 2)$ there exist constants $\nu'$ and $C_j$, such that for all $\nu \geqslant \nu'$ and all $z\in\mathbb{C}\setminus\{0\}$ with $|\arg z| \geqslant \phi>0$ the following estimates hold:
\begin{align*}
&|(-1)^j p_{j, \nu}(-z) - z^j| \leqslant \dfrac{C_j}{ \nu^{j+1}|z|\sin(\phi) }, \quad |(-1)^j q_{j, \nu}(-z) - z^j| \leqslant \dfrac{C_j}{\nu^{j+1}|z|\sin(\phi) }.
\end{align*}
Moreover, for any $\alpha_0 \in (1,2)$ the constants $\nu'$ and $C_j$ can be estimated uniformly on $(1, \alpha_0]$.
\end{lemma}

\begin{proof}

We will prove the estimates for $p_{j,\nu}$, the proof for $q_{j,\nu}$ is the same. In this proof we denote by $C_j$ any constant that depends only on $j$ and $\alpha_0\in(1,2)$ and is independent of $\alpha\in(1, \alpha_0]$. 

Due to the definition \eqref{pqeq} and the linearity of $\mathcal A$ we can write
\[
p_{j, \nu}(t) - t^j = \mathcal{A}[p_{j, \nu}(t) - t^j](t) + \mathcal A [t^j] (t).
\]
We estimate, see Lemma~\ref{lemma_A_tj},
\[
\|\mathcal A[t^j]\|_{\dot{W}_2^1} \leqslant C_j \nu^{-j-\frac{1}{2}}.
\]
By Lemma~\ref{lemma_A_contraction}, we have $\|\mathcal{A}\|<1-\varepsilon$ for all $\nu \geqslant \nu'$ and $\alpha\in (1, \alpha_0]$, and thus we derive
\begin{equation}\label{eq:p_j_Sobolev_norm}
\|p_{j, \nu}(t) - t^j\|_{\dot{W}_2^1}  \leqslant \varepsilon^{-1} C_j \nu^{-j-\frac{1}{2}}
\end{equation}
(recall that $\varepsilon$ depends only on $\alpha_0$). Similarly to \eqref{SDeq} we write
\begin{equation}
\label{eq:p_complex_def_>1}
p_{j,\nu}(-z) = \dfrac{1}{\pi} \int\limits_0^\infty \dfrac{e^{-\nu s}h_0(s)}{s-z} \, p_{j,\nu}(s) \, ds + (-z)^j.
\end{equation}
Recall that for $s\in\mathbb{R}_+$ and $z\in\mathbb{C}$ we have
\[
|s-z| \geqslant d_z = \dist (z, \mathbb{R}_+),
\]
therefore, from \eqref{eq:p_complex_def_>1} we estimate
\begin{equation}
\label{eq:lemma_pj_estimate}
\aligned
|(-1)^{j}p_{j, \nu}(-z) - z^j| &= \left| \dfrac{1}{\pi} \int\limits_0^\infty \dfrac{e^{-\nu s}h_0(s)}{s-z} p_{j, \nu}(s) \, ds \right| \\
 {} & \leqslant  \dfrac{1}{\pi d_z} \left|\int\limits_0^\infty e^{-\nu s}h_0(s) p_{j, \nu}(s) \, ds \right|.
\endaligned
\end{equation}
For the last integral we write
\begin{align}
&\left|\int\limits_0^\infty e^{-\nu s}h_0(s) p_{j, \nu}(s) \, ds \right| \leqslant  \int\limits_0^\infty e^{-\nu s}|h_0(s)| |p_{j, \nu}(s)-s^j| \, ds +  \int\limits_0^\infty e^{-\nu s}|h_0(s)| s^j \, ds \notag\\
  {} & \qquad\qquad\leqslant \int\limits_{\frac{1}{2}}^{\frac{3}{2}} e^{-\nu s}|h_0(s)| |p_{j, \nu}(s)-s^j| \, ds + \int\limits_{\frac{1}{2}}^{\frac{3}{2}} e^{-\nu s}|h_0(s)| s^j \, ds \label{eq:lemma_pj_estimate_simple}\\
 {} & \qquad\qquad\quad+  \int\limits_{\mathbb{R}_+\setminus[\frac{1}{2}, \frac{3}{2}]}e^{-\nu s}|h_0(s)| |p_{j, \nu}(s)-s^j| \, ds + \int\limits_{\mathbb{R}_+\setminus[\frac{1}{2}, \frac{3}{2}]} e^{-\nu s}|h_0(s)| s^j \, ds. \notag
\end{align}
Using Hardy's inequality \eqref{eq:Hardy_inequality} and norm estimate \eqref{eq:p_j_Sobolev_norm}, the last two integrals in \eqref{eq:lemma_pj_estimate_simple} are estimated via
\begin{align*}
{} & \sup\limits_{s\not\in[\frac{1}{2},\frac{3}{2}]}|h_0(s)|\left[\left(\int\limits_0^\infty e^{-2u\nu}\,du \right)^{\frac{1}{2}}\|p_{j, \nu}(t) - t^j\|_2 + \int\limits_0^\infty u^j e^{-u\nu}\,du\right] \\
{} &\leqslant \sup\limits_{s\not\in[\frac{1}{2},\frac{3}{2}]}|h_0(s)|\left[\left(\int\limits_0^\infty e^{-2u\nu}\,du \right)^{\frac{1}{2}}2\|p_{j, \nu}(t) - t^j\|_{\dot{W}_2^1} + \int\limits_0^\infty u^j e^{-u\nu}\,du\right] \leqslant \dfrac{C_j}{\nu^{j+1}}.
\end{align*}
Here $\sup\limits_{[0,\frac12]}|h_0(s)|$ is uniformly bounded due to the derivative estimate \eqref{eq:h_0_derivative_estimate_1}, and $\sup\limits_{[\frac32, \infty)}|h_0(s)|$ is uniformly bounded due to Lemma~\ref{lemma_h_0_1} if we substitute $\frac32$ in place of $\delta$.

The first integral in \eqref{eq:lemma_pj_estimate_simple} is estimated using Lemma~\ref{lemma_h_0_1} and \eqref{eq:h0_integral_estimate}:
\begin{align*}
\int\limits_{\frac{1}{2}}^{\frac{3}{2}} e^{-\nu s}|h_0(s)| |p_{j, \nu}(s)-s^j| \, ds \leqslant C e^{-\frac{1}{2}\nu}  \sup\limits_{t\in[\frac{1}{2},\frac{3}{2}]} |p_{j, \nu}(t)-t^j|.
\end{align*}
Similarly, the second integral in \eqref{eq:lemma_pj_estimate_simple} does not exceed
\begin{align*}
\int\limits_{\frac{1}{2}}^{\frac{3}{2}} e^{-\nu s}|h_0(s)| s^j \, ds \leqslant C_j e^{-\frac{1}{2}\nu}.
\end{align*}
Thus, \eqref{eq:lemma_pj_estimate} transforms into
\begin{equation}
\label{eq:lemma_pj_almost_there}
|(-1)^{j}p_{j, \nu}(-z) - z^j| \leqslant \dfrac{C e^{-\frac{1}{2}\nu}}{d_z}  \sup\limits_{t\in[\frac{1}{2},\frac{3}{2}]} |p_{j, \nu}(t)-t^j|+\dfrac{C_j e^{-\frac{1}{2}\nu}}{d_z} +  \dfrac{C_j}{\nu^{j+1} d_z}.
\end{equation}
Substituting $z=-t$, with $t\in[\frac{1}{2},\frac{3}{2}]$, we obtain
\[
\sup\limits_{t\in[\frac{1}{2},\frac{3}{2}]} |p_{j, \nu}(t) - t^j| \leqslant C e^{-\frac{1}{2}\nu}  \sup\limits_{t\in[\frac{1}{2},\frac{3}{2}]} |p_{j, \nu}(t)-t^j| + C_j e^{-\frac{1}{2}\nu} + \dfrac{C_j}{\nu^{j+1}}.
\]
Therefore, for $\nu$ sufficiently large
\[
\sup\limits_{t\in[\frac{1}{2},\frac{3}{2}]} |p_{j, \nu}(t)-t^j| \leqslant \dfrac{C_j}{\nu^{j+1}}.
\]
Note that by substituting all obtained estimates into  \eqref{eq:lemma_pj_estimate_simple} we can therefore arrive at
\begin{equation}
\label{eq:lemma_pj_estimate_final}
\left|\int\limits_0^\infty e^{-\nu s}h_0(s) p_{j, \nu}(s) \, ds \right| \leqslant \dfrac{C_j}{\nu^{j+1}}.
\end{equation}
Substituting this into \eqref{eq:lemma_pj_estimate}, we arrive at
\[
|(-1)^{j}p_{j, \nu}(-z) - z^j| \leqslant \dfrac{C_j}{\nu^{j+1} d_z}.
\]
It is clear that 
\begin{equation*}
\begin{aligned}
\Re(z) \leqslant  0 && \Longrightarrow &\ \ d_z \geqslant |z|,  \\
0<\Re(z) \leqslant  \cot(\phi) |\Im(z)|  && \Longrightarrow &\ \ 
d_z \geqslant |\Im (z)| \geqslant \sin(\phi)|z|.
\end{aligned}
\end{equation*}
thus the statement of the lemma follows for such $z$.
\end{proof}

\end{appendices}

\subsection*{Use of AI tools}

The authors used several AI-assisted
``deep research'' tools for literature discovery. In particular, these tools found Krattenthaler's determinant
calculus works \cite{Krat90,Krat01} and outlined a scheme to apply \cite[Lemma~3]{Krat90} in the proof of Lemma~\ref{lemma_odd_D_nonzero}.
The authors subsequently consulted the original sources, checked the proposed scheme, and verified its adaptation to the arguments presented
in this paper. The authors wrote, reviewed and approved the final proof and take full responsibility for its content.

\subsection*{Acknowledgements}

P.C. was supported by the Israel Science Foundation grant 2821/25.

A.N. and N.R. were supported by the Ministry of Science and Higher Education of the Russian Federation (agreement 075-15-2025-344 dated 29/04/2025 for Saint Petersburg Leonhard Euler International Mathematical Institute at PDMI RAS).

Part of the research by A.N. and N.R. was carried out during a research-group stay at the IMC Sirius (1--14 June 2026). They thank IMC Sirius for the hospitality and Prof. Darya Apushkinskaya (RUDN University, Moscow) for useful advice and discussions.

\bigskip
\bigskip

\begin{enbibliography}{99}
\addcontentsline{toc}{section}{References}

\bibitem{BS70}
M.Sh. Birman and M.Z. Solomyak. Asymptotic behavior of the spectrum of weakly polar integral operators. Izvestiya Akademii Nauk USSR. Seriya Matematicheskaya, 34(5):1142--1158, 1970. [Russian]. English transl.: Math.
USSR-Izv., 4(5):1151--1168, 1970.

\bibitem{BS74}
M.Sh. Birman and M.Z. Solomyak. Quantitative analysis in Sobolev imbedding theorems and applications to spectral theory. In Proceedings of X Summer Mathematical School. Yu.A. Mitropol’skiy and A.F. Shestopal (Eds),
pages 5--189, 1974. [Russian]. English transl.: AMS Translations, Series 2,
114, Providence, R.I., 1980.

\bibitem{ChiganskyKleptsyna}
P.Yu. Chigansky, M.L. Kleptsyna. Exact Asymptotics in Eigenproblems for Fractional Brownian Covariance Operators. Stoch. Proc. Appl., 128(6):2007--2059, 2018.

\bibitem{ChiKlM1}
P.Yu. Chigansky, M.L. Kleptsyna, and D.A. Marushkevych. Mixed fractional
Brownian motion: A spectral take. Journal of Mathematical Analysis and
Applications, 482(2):123558, 2020.

\bibitem{ChiKlM2}
P.Yu. Chigansky, M.L. Kleptsyna, and D.A. Marushkevych. On the eigenproblem for Gaussian bridges. Bernoulli, 26(3):1706--1726, 2020.

\bibitem{DunSwa}
N. Dunford and J.T. Schwartz. Linear Operators. Part III: Spectral Operators. Wiley, New York. With the assistance of William G. Bade and Robert G. Bartle, 1971.

\bibitem{Erdelyi}
A. Erd\'{e}lyi, W. Magnus, F. Oberhettinger, and F.G. Tricomi. Tables of integral transforms. Volume II. McGraw-Hill Book Company, Inc., New York, Toronto, London, 1954. 

\bibitem{Ryzhik}
I.S. Gradshteyn and I.M. Ryzhik. Tables of integrals, sums, series and
products, 5th ed. Moscow, Nauka, 1971. [Russian]. English transl. of the 4th ed.: Table of integrals, series, and products. Corr. and enl. ed. by Alan Jeffrey. New York -- London -- Toronto: Academic Press, 1980.

\bibitem{Kato}
T. Kato. Perturbation theory for linear operators. Classics in Mathematics. Springer-Verlag, Berlin,  1995. Reprint of the 1980 edition.

\bibitem{ChiKlM3}
M.L. Kleptsyna, D.A. Marushkevych, and P.Yu. Chigansky. Asymptotic accuracy in estimation of a fractional signal in a small white noise. Automation and Remote Control, 81(3):411--429, 2020.

\bibitem{Krat90}
C. Krattenthaler. Generating functions for plane partitions of a given shape. Manuscripta Mathematica, 69(1):173--201, 1990.

\bibitem{Krat01}
C. Krattenthaler. Advanced determinant calculus. In The Andrews Festschrift: Seventeen Papers on Classical Number Theory and Combinatorics, pages~349--426. Berlin, Heidelberg: Springer, 2001.

\bibitem{MacDonald}
I.G. Macdonald. Symmetric functions and Hall polynomials. 2nd ed., Oxford Science Publications, Clarendon Press, Oxford, 1998.

\bibitem{Naimark} 
M.A. Naimark. Linear differential operators, 2nd ed., Nauka, Moscow 1969, 526 pp. [Russian]. English transl. of the 1st ed., vols. I, II, Frederick Ungar, New York 1967, 1968, xiii+144 pp., xv+352 pp.

\bibitem{Naz20}
A.I. Nazarov. Spectral asymptotics for a class of integro-differential equations arising in the theory of fractional Gaussian processes. Communications in Contemporary Mathematics, 23(06):2050049, 2021.

\bibitem{NazNik}
A.I. Nazarov and Ya.Yu. Nikitin. Exact $L_2$-small ball behavior of integrated
Gaussian processes and spectral asymptotics of boundary value problems. Probability Theory and Related Fields, 129(4):469--494, 2004.

\bibitem{NazPet}
A.I. Nazarov and Yu.P. Petrova. $L_2$-small ball asymptotics for Gaussian 
random functions: a survey. Probability Surveys, 20, 608--663, 2023. 

\bibitem{Pal}
B.V. Pal’tsev. The asymptotics of the spectrum and eigenfunctions of convolution operators on a finite interval with a kernel with a homogeneous Fourier
transform. Doklady Akademii Nauk SSSR, 218(1):28--31, 1974. [Russian].

\bibitem{Pal1}
B.V. Pal’tsev. Asymptotic behaviour of the spectra of integral convolution
operators on a finite interval with homogeneous polar kernels. Izvestiya RAN. Ser. Matem., 67(4):67--154, 2003. [Russian].  English transl.: Izvestiya:
Mathematics, 67(4):695--779, 2003.

\bibitem{Rabin}
Yu.L. Rabinovi\v{c}. On the continuous dependence upon a parameter of the spectrum 
of a symmetric  linear integral operator. Mathematics. Vol. IV,
Uchenye Zapiski Moskovskogo Gos. Universiteta, 148:181--191, 1951. [Russian].

\bibitem{Shkalikov}
A.A. Shkalikov. Boundary problems for ordinary differential equations with parameter in the boundary conditions. In Trudy Sem. Petrovskogo, vol. 9, Moscow Univ., Moscow, pages 190--229, 1983. [Russian]. English transl. in J. Soviet Math. 33(6):1311--1342, 1986.

\bibitem{Ukai}
S. Ukai. Asymptotic distribution of eigenvalues of the kernel in the
Kirkwood--Riseman integral equation. Journal of Mathematical Physics,
12(1):83--92, 1971.

\bibitem{Dyachenko2005}
P.L.~Ulyanov et~al. Real analysis in problems: a textbook. Fizmatlit, Moscow, 2005. [Russian].

\end{enbibliography}

\end{document}